\documentclass[11pt,reqno]{amsart}
\usepackage[T1]{fontenc}
\usepackage[utf8]{inputenc}
\usepackage{lmodern,amsmath,amssymb,amsthm,mathtools,mathrsfs}
\usepackage[margin=1.08in]{geometry}
\usepackage{microtype,enumitem,graphicx}
\usepackage[hidelinks,bookmarksnumbered]{hyperref}
\allowdisplaybreaks[2]
\numberwithin{equation}{section}
\newtheorem{theorem}{Theorem}[section]
\newtheorem{proposition}[theorem]{Proposition}
\newtheorem{lemma}[theorem]{Lemma}
\newtheorem{corollary}[theorem]{Corollary}
\theoremstyle{definition}
\newtheorem{definition}[theorem]{Definition}
\newtheorem{problem}[theorem]{Problem}
\newtheorem{example}[theorem]{Example}
\theoremstyle{remark}
\newtheorem{remark}[theorem]{Remark}
\newcommand{\C}{\mathbb C}
\newcommand{\R}{\mathbb R}

\newcommand{\Sh}{\mathcal K}
\newcommand{\AllSh}{\mathcal S}
\newcommand{\FixSh}{\mathcal K^{\mathrm{fix}}}
\newcommand{\dd}{\,\mathrm d}
\newcommand{\eps}{\varepsilon}
\newcommand{\Ree}{\operatorname{Re}}
\newcommand{\Imm}{\operatorname{Im}}
\newcommand{\supp}{\operatorname{supp}}
\newcommand{\conv}{\operatorname{conv}}
\newcommand{\dist}{\operatorname{dist}}
\newcommand{\divz}{\operatorname{div}_0}
\newcommand{\Area}{\operatorname{Area}}
\newcommand{\Haus}{\mathcal H}
\newcommand{\centroid}{\bar a}
\newcommand{\Blev}{\mathcal B}
\newcommand{\rootmu}{\mu^{\mathrm{root}}}
\newcommand{\rootC}{\mathscr C}

\newcommand{\LogDer}{\Lambda}
\newcommand{\Fib}{\mathscr A}
\DeclareMathOperator{\Conn}{Conn}
\DeclareMathOperator{\Ai}{Ai}
\hypersetup{pdftitle={The full shadow of a polynomial IV. Caustics, envelopes, and the boundary of the limiting core},
 pdfauthor={Christian Hagg and Boris Shapiro},
 pdfkeywords={polynomial derivatives, caustics, envelopes, full boundary, saddle selection, curvature, Airy asymptotics}}
\title[The full shadow of a polynomial IV]{The full shadow of a polynomial IV. Caustics, envelopes, and the boundary of the limiting core}
\author{Christian H\"agg}
\address{Department of Mathematics, Stockholm University, SE--106 91 Stockholm, Sweden}
\email{hagg@math.su.se}
\author{Boris Shapiro}
\address{Department of Mathematics, Stockholm University, SE--106 91 Stockholm, Sweden}
\email{shapiro@math.su.se}
\date{September 21, 2026}
\begin{document}
\begin{abstract}
For a polynomial $P$ of degree $d$, the zeros of $(P^n)^{(m)}$,
taken over $0\le m<dn$, converge in Hausdorff distance to the
limiting core. For every cubic with at least two distinct roots, the
core boundary lies on the essential caustic traced by saddle collisions.
In degree four, an open set of polynomials has boundary arcs in a
disk free of collisions. For a quartic without reflection symmetry
we compute a Jordan boundary on which three caustic arcs alternate
with three envelopes of fixed-ratio supports. Two junction abscissas
have algebraic degree~$1784$.

In every degree, logarithmic-barrier selection labels the faces and
edges of a finite semialgebraic graph. For algebraic coefficients a
terminating algorithm returns all boundary arcs with their endpoints.
The same rule selects hole boundaries and straight filaments.
Away from finitely many points, each planar boundary arc has a
supporting simple collision or is an exposed balance fold. We
compute the curvature of these folds and give density and Airy
asymptotics at selected caustic endpoints.
\end{abstract}
\maketitle
\setcounter{tocdepth}{1}
\begingroup\small\tableofcontents\endgroup
\newpage

\section{Introduction}\label{sec:intro}
At a fixed derivative ratio, a limiting zero curve of the derivatives
of $P^n$ can end where two saddles collide. As the ratio varies, the
collisions trace the caustic. Must it contain the boundary of the set
swept out by the limiting zeros?

\begin{figure}[b]
\centering
\includegraphics[width=.96\linewidth]{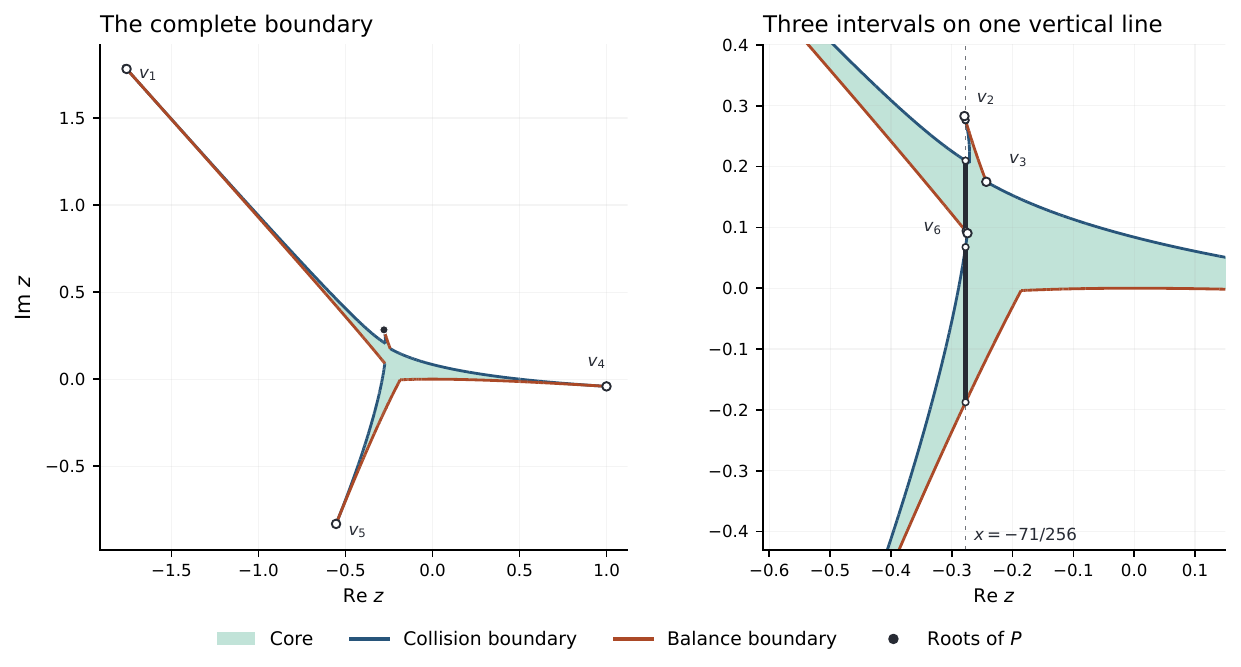}
\caption{The limiting core of the quartic in Example~\ref{ex:asymmetric-envelope}
is a topological disk. Its boundary alternates between
caustic arcs and envelopes of fixed-ratio supports, with changes at
$v_1,\ldots,v_6$ in cyclic order. The enlargement shows the three
intervals cut out by $x=-71/256$.}
\label{fig:asymmetric-quartic-core}
\end{figure}

For cubics the answer is yes. In degree four an envelope of zero curves
can form part of the boundary in a disk free of collisions.
Figure~\ref{fig:asymmetric-quartic-core} shows both mechanisms on a
single boundary. A support at one ratio can also cover a collision or
an envelope selected at another. We must therefore determine whether
each candidate arc is in the core and which sides of it the pooled
supports occupy.

\subsection{Polynomial shadows and their caustics}\label{bd:two-boundaries}
Let
\begin{equation}\label{eq:root-data}
 P(z)=\prod_{j=1}^s(z-a_j)^{r_j},\qquad
 d=\sum_{j=1}^s r_j,\qquad p_j=r_j/d,
\end{equation}
where the $a_j$ are distinct and the $r_j$ are positive integers.
Multiplication of $P$ by a nonzero scalar does not affect any of the
zero sets below, so we take $P$ to be monic. Write $Z(R)$ for the set
of distinct zeros of a nonzero polynomial $R$, and
$\divz R=\sum_{a\in Z(R)}\operatorname{ord}_a(R)\delta_a$ for its zero
divisor. The \emph{descendants} of $P$ are
\[
 R_{m,n}=(P^n)^{(m)},\qquad n\ge1,\quad 0\le m<dn,
\]
where the derivative ratio is $m/n$. Define
\[
 \mathcal Z_{P,n}=\bigcup_{0\le m<dn}Z(R_{m,n}),\qquad
 \AllSh_P=\overline{\bigcup_{n\ge1}\mathcal Z_{P,n}}.
\]
The set $\AllSh_P$ is the \emph{full polynomial shadow}.

For each $0<\alpha<d$, the probability measures
$(dn-m)^{-1}\divz R_{m,n}$ have a limit $\mu_{\alpha,P}$ whenever
$m/n\to\alpha$ \cite{HS1}. Put
\begin{equation}\label{eq:core-definition}
 \FixSh_{\alpha,P}=\supp\mu_{\alpha,P},\qquad
 \rho_P=\frac2{d^2}\int_0^d(d-\alpha)\mu_{\alpha,P}\dd\alpha,
 \qquad \Sh_P=\supp\rho_P.
\end{equation}
We call $\FixSh_{\alpha,P}$ the \emph{fixed-ratio support}, $\rho_P$
the \emph{pooled measure}, and $\Sh_P$ the \emph{limiting core}.
In fact $\mathcal Z_{P,n}\to\Sh_P$ in Hausdorff distance. The remaining
points
\[
 T_P=\AllSh_P\setminus\Sh_P
\]
are isolated finite-level zeros, called \emph{transient zeros}. In
particular,
\begin{equation}\label{bd:boundary-split}
 \partial\AllSh_P=\partial\Sh_P\,\dot\cup\,T_P.
\end{equation}
These convergence and decomposition results are proved in \cite{HS1}.

The rational map governing the saddle equation is
\begin{equation}\label{eq:shadow-map-intro}
 h_P=\frac{P}{P'},\qquad F_{P,\alpha}(w)=w-\alpha h_P(w),
\end{equation}
with all rational quotients reduced. For $s\ge2$, define the
\emph{essential caustic} by the planar closure
\begin{equation}\label{eq:essential-caustic-intro}
 \mathcal E_P=
 \overline{\left\{w-\frac{h_P(w)}{h_P'(w)}:
       P(w)P'(w)\ne0,\quad \frac1{h_P'(w)}\in(0,d)\right\}}.
\end{equation}
The expressions are evaluated where they are defined, and membership
in $(0,d)$ means that the displayed ratio is real and lies in that
interval. Thus the ordinary points of the caustic are images of
critical points of $F_{P,\alpha}$. The closure includes the limiting
values at both endpoint ratios and at removable points of the reduced
maps. If $s=1$, both shadows consist of the single root; henceforth
we assume $s\ge2$.

Equivalently, at an ordinary saddle $w$ the generalized polar
$\alpha P(w)+(z-w)P'(w)$ vanishes. A multiple ordinary zero is a
collision, and its image is a critical value of $F_{P,\alpha}$.

\subsection{An exact description of the whole boundary}
\label{subsec:intro-full-boundary}

The second algebraic mechanism is a \emph{balanced pair} of distinct
ordinary saddles with the same image at the same interior ratio:
\begin{equation}\label{eq:intro-balanced-boundary}
 \begin{gathered}
 F_{P,\alpha}(w_1)=F_{P,\alpha}(w_2)=z,\qquad w_1\ne w_2,\\
 |P(w_1)|=|P(w_2)|,\qquad |P'(w_1)|=|P'(w_2)|.
 \end{gathered}
\end{equation}
As the ratio varies, these equations give candidates for an envelope
of fixed-ratio supports. Write
$\mathscr G_P^{\mathrm{bal}}$ for their spatial image without
selection, and put $K_P=\conv Z(P)$. Part~III \cite{HS3} established
semialgebraicity of the core in each degree and gave the finite candidate graph
\[
 \mathscr G_P=\partial K_P\ \cup\
   \bigl(K_P\cap(\mathcal E_P\cup
                         \overline{\mathscr G_P^{\mathrm{bal}}})\bigr)
\]
containing the whole boundary. Decompose it into open edges and
vertices, taking the roots, the critical points and the centroid
$\centroid_P=\sum_j p_j a_j$ as vertices. Its complementary
components are called faces.

\begin{theorem}[Full boundary from selected cells]
\label{thm:full-boundary-summary}
For every $P$ with at least two distinct roots, membership in the
core is constant on each open face and edge of $\mathscr G_P$.
These memberships are specified directly by the logarithmic-barrier
test \eqref{eq:contour-membership-bit}, evaluated at one point per
cell. An included edge belongs to the boundary exactly when at
least one of its two local adjacent faces is excluded. Consequently,
\[
 \partial\Sh_P=
 \bigcup\{\overline e:e\text{ is an included edge with
 an excluded adjacent face}\}.
\]
The union is finite and includes every boundary vertex. Edges with
one included face bound the planar body; included edges with neither
face included are straight reflection-axis filaments. The same rule
gives outer boundaries and every hole boundary, with no genericity
or saddle-nondegeneracy assumptions.
\end{theorem}

A fixed-ratio support at a rational ratio can witness inclusion of
a face. To certify exclusion, it suffices to show that the face sample
has a unique simple connecting saddle at each ratio. Section~\ref{sec:effective-boundary} gives finite
certificates for both tests.

\begin{theorem}[Effective boundary from polynomial data]
\label{thm:effective-boundary-summary}
Given a nonzero polynomial whose coefficients have algebraic real
and imaginary parts, an algorithm computes quantifier-free
semialgebraic formulas for $\Sh_P$ and $\partial\Sh_P$ and terminates
on every input.
The output also specifies the selected algebraic arcs, their endpoints,
side labels, and a finite checkable certificate. No supporting ratios or
selection labels are supplied separately. For each degree, a terminating uniform construction also produces
rational-coefficient formulas in the polynomial coefficients and
the observation point, valid for all complex coefficient values.
\end{theorem}

The stopping rule is proved in Theorem~\ref{thm:effective-boundary}
and the uniform construction in Theorem~\ref{thm:uniform-effective-boundary}.
The implementation for Example~\ref{ex:asymmetric-envelope} verifies
supplied face witnesses. Problem~\ref{prob:exposure} asks for bounds
on the cost of finding such witnesses from the coefficients.

\subsection{The degree threshold}
\begin{theorem}[The cubic--quartic threshold]\label{thm:p4-threshold-summary}
Every cubic polynomial with at least two distinct roots satisfies
\[
                     \partial\Sh_P\subseteq\mathcal E_P.
\]
There is no simplicity assumption on its roots or critical points.
In degree four, this containment fails on an open set of coefficients.
More precisely, for
\[
 P_*(w)=w^4+\tfrac12w^3-\tfrac{15}{32}w^2+\tfrac12w+1,
\]
the origin belongs to $\partial\Sh_{P_*}$, and a punctured neighborhood
of the origin in that boundary consists of two real-analytic arcs.
The disk $|z|<2^{-14}$ contains no finite critical value of the reduced
rational map $F_{P_*,\alpha}$ for any $\alpha\in[0,4]$.
Boundary arcs disjoint from all these critical values persist under
small coefficient perturbations.
\end{theorem}

Call $P$ \emph{strongly generic} if $P$ and $P'$ have simple roots.
B\o gvad, H\"agg and Shapiro conjectured caustic containment for
strongly generic polynomials of degree at least three whose roots
all lie on the boundary of their convex hull and do not form a
regular polygon \cite[Conjecture~7.2(ii)]{BHS}. The roots of $P_*$
are even in \emph{strictly convex position} (each is a hull vertex).
This quartic disproves the proposed containment for both the limiting
core and the full shadow. The cubic proof uses a reflection identity
(Section~\ref{rev:caustic-rigidity}). For $P_*$ a modulus inequality
selects the saddles, and a discriminant estimate excludes collisions
throughout the disk (Section~\ref{sec:quartic-geometry}).
By \eqref{bd:boundary-split} the cubic full shadow also satisfies
$\partial\AllSh_P\subseteq\mathcal E_P\cup T_P$.

Example~\ref{ex:asymmetric-envelope} determines the arcs and junctions
in Figure~\ref{fig:asymmetric-quartic-core}. In
Example~\ref{ex:rectangular-quartic-core} the core of $w^4+w^2+1$
has two planar regions joined by a straight segment.

\subsection{Geometry of the selected arcs}
Section~\ref{sec:exhaustive-envelopes} describes the local core by
comparing selected saddle heights. One consequence is an open family
of strongly generic quartics with roots in strictly convex position and a
critical point of $P$ in the interior of the core
(Theorem~\ref{thm:interior-critical-quartics}).
Sections~\ref{sec:support-fibers} and~\ref{sec:boundary} bound the
number of supporting ratios and use fold curvature and normal directions
to decide exposure. The resulting classification of boundary arcs is
Theorem~\ref{thm:complete-boundary-arcs}.

A caustic arc marked by the derivative ratio determines $P$ up to a
constant factor (Section~\ref{sec:caustic-geometry}). At a selected
endpoint, Sections~\ref{bd:soft-edge} and~\ref{subsec:boundary-airy}
describe the limiting density and the location of individual descendant
zeros on the Airy scale. We use the contour and convergence results of
\cite{HS1} and the support geometry of \cite{HS3}. Related results
include support strips and holes for varying root masses \cite{HS2},
contour selection for general exponential integrals,
and the geometry of rational critical values \cite{HSS}.

\section{Logarithmic barriers and limiting supports}\label{sec:preliminaries}
We use the ratio $\alpha=m/n$. The total-degree normalization is
$\vartheta=m/(dn)=\alpha/d$; for a general degree-$N$ array it is
$m/N$. The symbols $\dd A$, $\Area$, and $\Haus^1$ denote planar
Lebesgue measure, planar area, and arclength measure. We write
$\Longrightarrow$ for weak convergence and $d_{\mathrm H}$ for
Hausdorff distance. Complex numbers are identified with vectors in
$\R^2$, with scalar product $\Ree(\bar u v)$.

\subsection{The reduced saddle equation and the barrier}
The root measure, root hull, and centroid are
\[
 \rootmu_P=\sum_{j=1}^s p_j\delta_{a_j},\qquad
 K_P=\conv Z(P),\qquad \centroid_P=\sum_{j=1}^s p_j a_j.
\]
Define the coprime polynomials
\begin{equation}\label{eq:reduced-root-data}
 Q_P(w)=\prod_{j=1}^s(w-a_j),\qquad
 N_P(w)=\sum_{j=1}^s r_j\prod_{k\ne j}(w-a_k).
\end{equation}
Then
\[
 \deg Q_P=s,\qquad \deg N_P=s-1,\qquad
 \LogDer_P:=\frac{P'}P=\frac{N_P}{Q_P},\qquad
 h_P=\frac{Q_P}{N_P},\qquad \rootC_P=\frac{P'}{dP}.
\]
Coprimality follows from
$N_P(a_j)=r_j\prod_{k\ne j}(a_j-a_k)\ne0$.
When $P$ is fixed we write $h=h_P$ and $F_\alpha=F_{P,\alpha}$.

For $z\notin Z(P)$ and $0<\alpha<d$, set
\begin{equation}\label{eq:phase-definition}
 \Phi_{P,z,\alpha}(w)=\log P(w)-\alpha\log(w-z),\qquad
 \mathcal L_{P,z,\alpha}(w)=\log|P(w)|-\alpha\log|w-z|.
\end{equation}
The logarithms in $\Phi$ are chosen locally; its real part
$\mathcal L$ is single-valued. An \emph{ordinary saddle} is a point
$w$ with $P(w)P'(w)(w-z)\ne0$ at which $\partial_w\Phi=0$.
Equivalently,
\begin{equation}\label{eq:ordinary-saddle}
 F_{P,\alpha}(w)=z,
 \qquad (w-z)N_P(w)-\alpha Q_P(w)=0.
\end{equation}
It is \emph{simple} if $F_{P,\alpha}'(w)\ne0$.
Its \emph{phase order} is the integer $\ell\ge2$ such that
$\partial_w\Phi=\cdots=\partial_w^{\ell-1}\Phi=0$ and
$\partial_w^\ell\Phi\ne0$. A simple saddle has $\ell=2$.

The real phase tends to $+\infty$ at $z$ and at infinity. Let
$\mathscr J_z$ be the positively oriented piecewise smooth Jordan
curves avoiding $Z(P)\cup\{z\}$ and winding once around $z$.
The \emph{logarithmic barrier} is
\begin{equation}\label{eq:barrier-definition}
 \Blev_P(z,\alpha)=\inf_{\gamma\in\mathscr J_z}
                     \max_{w\in\gamma}\mathcal L_{P,z,\alpha}(w).
\end{equation}
Equivalently, it is the level at which the superlevel components
attached to $z$ and infinity first meet as the level decreases.
At this level the strict superlevel set has two components,
$\Omega_z$ and $\Omega_\infty$, containing the respective positive
ends. A saddle is \emph{connecting}, or \emph{selected}, if it belongs
to $\overline{\Omega_z}\cap\overline{\Omega_\infty}$.
This definition specifies which saddles contribute to the barrier.

\subsection{Potentials, complete limits, and support incidence}
For a finite measure $\nu$, our conventions are
\[
 U_\nu(z)=\int\log|z-\xi|\dd\nu(\xi),\qquad
 C_\nu(z)=\int\frac{\dd\nu(\xi)}{z-\xi},\qquad
 \Delta U_\nu=2\pi\nu.
\]
The following support and convergence results are proved in
\cite{HS1}; the closed-incidence formulation also appears in
\cite{HS3}.

\begin{proposition}[Fixed-ratio and complete zero limits]
\label{prop:complete-limits}
The measure $\mu_{\alpha,P}$ is supported in $K_P$, and, away from
$Z(P)$,
\begin{equation}\label{eq:barrier-potential}
 U_{\mu_{\alpha,P}}(z)
  =\frac{\Blev_P(z,\alpha)-\mathfrak e_d(\alpha)}{d-\alpha},\qquad
 \mathfrak e_d(\alpha)
  =d\log d-\alpha\log\alpha-(d-\alpha)\log(d-\alpha).
\end{equation}
The potential extends subharmonically across the roots. The measures
are weakly continuous and their supports are Hausdorff-continuous,
jointly in the monic degree-$d$ coefficients and $\alpha\in(0,d)$.
Whenever $m/n\to\alpha\in(0,d)$, the complete zero sets
$Z(R_{m,n})$ converge to $\FixSh_{\alpha,P}$.

The endpoint support limits are
\begin{equation}\label{eq:endpoint-supports-local}
 \FixSh_{\alpha,P}\longrightarrow Z(P)\cup Z(P')
       \quad(\alpha\downarrow0),\qquad
 \FixSh_{\alpha,P}\longrightarrow\{\centroid_P\}
       \quad(\alpha\uparrow d).
\end{equation}
For descendant zeros $z_n\in Z(R_{m_n,n})$ with $z_n\to z$, the corresponding
endpoint implications are
\[
 m_n/n\to0\ \Longrightarrow\ z\in Z(P)\cup Z(P'),\qquad
 m_n/n\to d\ \Longrightarrow\ z=\centroid_P.
\]
These exclusions are uniform on compact spatial sets avoiding the
indicated endpoint sets, also under small fixed-degree coefficient
perturbations.

Moreover,
\begin{equation}\label{eq:core-union-local}
 \Sh_P=\overline{\bigcup_{0<\alpha<d}\FixSh_{\alpha,P}},\qquad
 \mathscr D_P:=Z(P)\cup Z(P')\cup\{\centroid_P\}\subseteq\Sh_P.
\end{equation}
If $P_n\to P$ in fixed degree, then
$\mathcal Z_{P_n,n}\to\Sh_P$ in Hausdorff distance. Both $\Sh_P$
and $\AllSh_P$ depend Hausdorff-continuously on $P$, including at
root collisions; convergence of $\mathcal Z_{P,n}$ is uniform on
compact coefficient sets.

Every point of $T_P$ is isolated in $\AllSh_P$, occurs at only finitely
many power levels, and is a descendant zero. The set $T_P$ is
countable and locally finite in $\C\setminus\Sh_P$. The two shadows
have the same interior and area and satisfy
\eqref{bd:boundary-split}. For $s\ge2$, the core is connected and
perfect, and the derived set of $\AllSh_P$, consisting of limits of
spatially distinct points, is $\Sh_P$.
\end{proposition}

For $b\in\Sh_P$, define its \emph{support fiber}, or set of
\emph{supporting ratios}, by
\begin{equation}\label{eq:support-fiber-definition}
 \Fib_P(b)=\{\alpha\in(0,d):b\in\FixSh_{\alpha,P}\}.
\end{equation}
The support incidence
\[
 \{(z,\alpha):z\notin Z(P),\ 0<\alpha<d,
                    \ z\in\FixSh_{\alpha,P}\}
\]
is relatively closed in $(\C\setminus Z(P))\times(0,d)$.
Together with \eqref{eq:endpoint-supports-local}, this shows that
$\Fib_P(b)$ is a nonempty compact subset of $(0,d)$ whenever
$b\in\Sh_P\setminus\mathscr D_P$.

We shall also use the following geometric consequences of \cite{HS3}.
\begin{proposition}[Geometry and symmetry of the core]
\label{prop:core-geometry}
The core is semialgebraic: it is a finite Boolean combination of real
polynomial equalities and inequalities. The shadows and their measures
are covariant under complex affine changes of variable and under
reflection. In particular, every reflection preserving the root
multiset, including multiplicities, preserves both shadows.

If all roots are collinear, both shadows are the segment joining
the extreme roots. For $P(w)=w^d-1$, both shadows are the union of
the $d$ closed segments joining zero to the $d$th roots of unity.
\end{proposition}

\subsection{Barrier contours and simple-saddle neighborhoods}
A \emph{barrier contour} is a curve in $\mathscr J_z$ passing once
through each connecting saddle, with real phase strictly below the
barrier elsewhere. The following statements give the contour and
variation results of \cite{HS1} in the form used here.

\begin{proposition}[Contours and first variation]\label{prop:contour-variation}
The connecting set at $(P,b,\alpha)$ is nonempty and finite.
Write its points as $w_1,\ldots,w_k$, with phase orders
$\ell_1,\ldots,\ell_k$. There is a barrier contour.
Near $w_j$ one can choose a holomorphic coordinate $v_j$, with
$v_j(w_j)=0$ and $v_j'(w_j)\ne0$, such that
\[
 \Phi_{P,b,\alpha}(w)=\Phi_{P,b,\alpha}(w_j)-v_j(w)^{\ell_j}.
\]
The contour enters and leaves along two distinct rays
$v_j=\zeta_j^-r$ and $v_j=\zeta_j^+r$, $r\ge0$, with
$(\zeta_j^\pm)^{\ell_j}=1$. These are the \emph{decreasing rays}.
Outside small saddle neighborhoods the contour has a uniform strict
height gap below the barrier.

Set $\ell_*:=\max_j\ell_j$ and $\chi_*:=1/(\ell_*-1)$.
For a polynomial increment $\dot P$ of degree at most $d-1$, a complex
increment $\zeta$, and a real increment $\eta$, put
$\delta=\|\dot P\|+|\zeta|+|\eta|$. Then
\begin{align}\label{eq:barrier-first-variation-local}
 &\Blev_{P+\dot P}(b+\zeta,\alpha+\eta)-\Blev_P(b,\alpha)\notag\\
 &\quad=\max_j\left\{
   \Ree\left(\frac{\dot P(w_j)}{P(w_j)}
                      +\frac{\alpha\zeta}{w_j-b}\right)
       -\eta\log|w_j-b|\right\}
       +O(\delta^{1+\chi_*}).
\end{align}
Here $\sum_j(\ell_j-1)\le s$, so $\chi_*\ge1/s$.
The estimate is uniform in the direction of the increments.
\end{proposition}

\begin{proposition}[Simple selected branches and zero exclusion]
\label{prop:simple-selection}
Suppose all connecting saddles at $(P,b,\alpha)$ are simple, and
label them $w_1,\ldots,w_k$. Their continuations are holomorphic in
$z$ and real-analytic in the ratio and coefficients. With
\[
 \Psi_j(z,\beta)=\Phi_{P,z,\beta}(w_j(z,\beta)),\qquad
 \psi_j=\Ree\Psi_j,
\]
the barrier on a parameter neighborhood is exactly
\begin{equation}\label{eq:selected-maximum-local}
                 \Blev_P(z,\beta)=\max_{1\le j\le k}\psi_j(z,\beta).
\end{equation}
This representation persists under coefficient perturbations.

If there is exactly one connecting saddle and it is simple, there
is a nonvanishing analytic amplitude $a_{\mathrm G}$ such that, at the
exact ratio $\beta=m/n$,
\begin{equation}\label{eq:gaussian-local}
 \frac{R_{m,n}(z)}{m!}
  =\frac{e^{n\Psi_1(z,\beta)}}{\sqrt n}
       \bigl(a_{\mathrm G}(z,\beta)+O(n^{-1})\bigr).
\end{equation}
The expansion is uniform on smaller compact parameter neighborhoods,
including coefficient perturbations, and gives zero exclusion there
for all sufficiently large $n$.
A root-free observation disk has harmonic fixed-ratio potential
exactly when it has no fixed-ratio support; at each such observation
point the connecting saddle is unique and simple.
\end{proposition}

\subsection{Switching charts and balanced pairs}\label{subsec:switching-definitions}
\begin{definition}[Regular switching chart]\label{def:switching-chart}
A regular switching chart consists of an open set
$V\subset(\C\setminus Z(P))\times(0,d)$ and two distinct ordinary
saddle branches $w_1,w_2$, holomorphic in $z$ and real-analytic in
$\alpha$, such that
\[
 F_{P,\alpha}(w_j)=z,\qquad F_{P,\alpha}'(w_j)\ne0,
 \qquad \Blev_P(z,\alpha)=\max\{\psi_1(z,\alpha),\psi_2(z,\alpha)\}
 \quad\hbox{on }V.
\]
Here $\Psi_j=\Phi_{P,z,\alpha}(w_j)$ and $\psi_j=\Ree\Psi_j$,
with local logarithms chosen as above, and both strict inequalities
between the two heights occur. Write
\[
 g=\psi_1-\psi_2,\qquad \Sigma=\{(z,\alpha)\in V:g(z,\alpha)=0\}.
\]
The set $\Sigma$ is the \emph{switching sheet}; its fixed-ratio
sections are the local \emph{tie curves}.
A \emph{nondegenerate balance fold} is a point of this sheet where
$g_\alpha=0$ and $g_{\alpha\alpha}\ne0$.
The spatial image of a locus of nondegenerate balance folds is called
a \emph{balance-fold arc}. A projected arc is \emph{exposed} if it is
a local boundary arc of $\Sh_P$.
\end{definition}

At an ordinary saddle, differentiation of the critical phase gives
\begin{equation}\label{eq:critical-phase-derivatives}
 (\Psi_j)_z=\frac{\alpha}{w_j-z}=\frac1{h(w_j)},\qquad
 (\Psi_j)_\alpha=-\log(w_j-z).
\end{equation}
For real-valued $g$, $\nabla_zg$ denotes the real spatial gradient;
complex differentiation is applied to the holomorphic phases.
Consequently,
\begin{align}\label{eq:switching-derivatives}
 |\nabla_zg|
 &=\left|\frac1{h(w_1)}-\frac1{h(w_2)}\right|>0,\notag\\
 g_\alpha&=\log\frac{|w_2-z|}{|w_1-z|},\\
 g_{\alpha\alpha}
 &=\Ree\left(\frac{h'(w_2)}{1-\alpha h'(w_2)}
             -\frac{h'(w_1)}{1-\alpha h'(w_1)}\right).\notag
\end{align}
Thus the spatial nondegeneracy in a balance fold is automatic.
The local fixed-ratio support is precisely $g=0$.

Two distinct ordinary saddles with a common image at a real ratio
$0<\alpha<d$ form a \emph{balanced pair} if
\begin{equation}\label{bd:balance-recall}
 |P(w_1)|=|P(w_2)|,\qquad |P'(w_1)|=|P'(w_2)|.
\end{equation}
On a switching chart this is equivalent to $g=g_\alpha=0$.
Let $\mathscr G_P^{\mathrm{bal}}$ be the set of all common images of
such pairs, without imposing selection. An \emph{ordinary collision}
is an incidence satisfying
\begin{equation}\label{bd:collision}
 z=w-\alpha h(w),\qquad 1-\alpha h'(w)=0,
 \qquad 0<\alpha<d,\quad P(w)P'(w)\ne0.
\end{equation}

The jump formula and the boundary alternative below are proved in
\cite{HS3}.
\begin{proposition}[Measure on a switching chart]\label{prop:switching-density}
On a regular switching chart, with $V_\alpha=\{z:(z,\alpha)\in V\}$,
\begin{equation}\label{eq:local-jump-density}
 \mu_{\alpha,P}\!\restriction V_\alpha
  =\frac{|\nabla_zg|}{2\pi(d-\alpha)}
        \Haus^1\!\restriction\{z\in V_\alpha:g(z,\alpha)=0\}.
\end{equation}
At spatial points whose contributing preimages in a relatively compact
subchart all satisfy $g_\alpha\ne0$, the pooled contribution has
planar density
\begin{equation}\label{eq:local-projection-density}
 \frac1{\pi d^2}\sum_{\alpha:g(z,\alpha)=0}
       \frac{|\nabla_zg(z,\alpha)|^2}{|g_\alpha(z,\alpha)|},
\end{equation}
with the sum restricted to that subchart.
\end{proposition}

\begin{proposition}[The global boundary alternative]
\label{prop:boundary-alternative}
Every $b\in\partial\Sh_P\setminus\mathscr D_P$ has a supporting
ratio at which either an ordinary connecting saddle is multiple,
or two distinct simple connecting saddles form a balanced pair.
At any supporting ratio for which all connecting saddles are simple,
there are at least two, and all have the same distance from $b$.
In particular,
\begin{equation}\label{eq:uncompleted-boundary-alternative}
 \partial\Sh_P\subseteq\mathscr D_P\cup
  \{z:(z,w,\alpha)\text{ satisfies \eqref{bd:collision}}
                         \text{ for some }w,\alpha\}
  \cup\mathscr G_P^{\mathrm{bal}}.
\end{equation}
\end{proposition}

\begin{figure}[!htb]
\centering
\includegraphics[width=454bp]{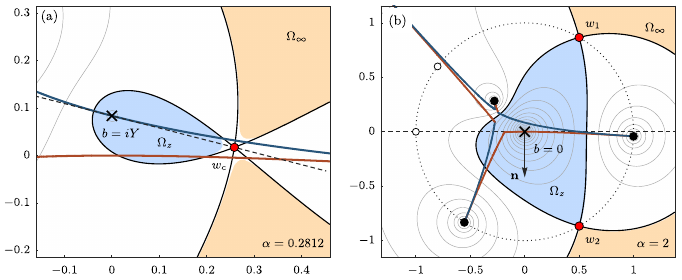}
\caption{The two alternatives of Proposition~\ref{prop:boundary-alternative}
at boundary points $b$ of the quartic of Example~\ref{ex:asymmetric-envelope},
in the landscape $\mathcal L_{P,b,\alpha}$ at a supporting ratio. Blue and
orange: the components $\Omega_z$ and $\Omega_\infty$ for $z=b$; black: the
barrier level; grey: other levels. Red: the connecting saddles; white: the
other saddles. The blue and rust curves are the collision and balance arcs of
$\partial\Sh_P$.
(a)~At $b=iY$, the upper end of the core on the imaginary axis
($Y=0.0839029\ldots$), and $\alpha=0.2812180\ldots$, the connecting saddle
$w_c$ is a collision: six arms of the barrier level meet there. The boundary
tangent at $b$ (dashed) passes through $w_c$, as in
Theorem~\ref{bd:reconstruction}.
(b)~At $b=0$ and $\alpha=2$ the connecting saddles $w_{1,2}=e^{\pm i\pi/3}$
form a balanced pair. They lie on the circle $|w-b|=1$ and are mirror images
in the boundary tangent, the real axis; $\mathbf n$ is the vacant normal of
Section~\ref{sec:boundary}.}
\label{fig:saddle-geometry}
\end{figure}

Figure~\ref{fig:saddle-geometry} shows both alternatives at two boundary
points of the quartic of Figure~\ref{fig:asymmetric-quartic-core}.

\paragraph{A matrix form of the saddle equation.}
The rank-one companion formula of \cite[Theorem~1.1]{CheungNg}
gives a matrix form of the reduced saddle equation. Put
\[
 \begin{gathered}
 D=\operatorname{diag}(a_1,\ldots,a_s),\qquad
 v=(\sqrt{r_1},\ldots,\sqrt{r_s})^T,\\
 L_{P,\alpha}(z)=D-\frac{(D-zI)vv^*}{d-\alpha},
 \quad 0<\alpha<d.
 \end{gathered}
\]
Here $*$ denotes the Hermitian adjoint.
The determinant lemma, using $v^*v=d$ and
$v^*(wI-D)^{-1}v=N_P(w)/Q_P(w)$, gives
\[
 \det(wI-L_{P,\alpha}(z))
       =\frac{(w-z)N_P(w)-\alpha Q_P(w)}{d-\alpha}.
\]
For $z\notin Z(P)$ all eigenvalues are ordinary saddles. At any
ordinary saddle, the right-hand numerator is also the numerator of
$\partial_w\Phi_{P,z,\alpha}$, whose denominator $(w-z)Q_P(w)$
is nonzero. A phase of order $\ell$ therefore gives an eigenvalue
of algebraic multiplicity $\ell-1$. Its eigenspace is one-dimensional:
\[
 (wI-D)x=-\frac{(D-zI)v(v^*x)}{d-\alpha}
\]
determines $x$ up to a scalar, since $wI-D$ is invertible and
$v^*x$ cannot vanish. Hence it has one Jordan block of size
$\ell-1$. Ordinary collisions are consequently defective repeated
eigenvalues, whereas the saddles of a balanced pair in a regular
switching chart correspond to distinct simple eigenvalues. The
variable $w$ is the eigenvalue and $z$ an external parameter. The
matrix discriminant gives only collision candidates; connecting-saddle
selection and spatial exposure still require the barrier.

\section{Selecting the boundary edges of the candidate graph}
\label{sec:full-boundary}

\begin{figure}[!htb]
\centering
\includegraphics[width=416bp]{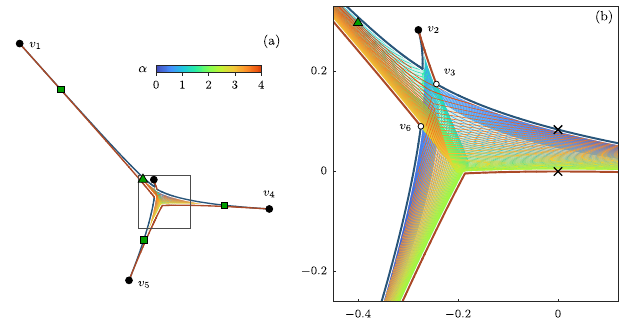}
\caption{The fixed-ratio supports $\FixSh_{\alpha,P}$ of the quartic of
Example~\ref{ex:asymmetric-envelope}, coloured by $\alpha$, sweep out its core
(shaded). Blue and rust: the collision and balance arcs of the certified
boundary, which change at $v_1,\ldots,v_6$ as in
Figure~\ref{fig:asymmetric-quartic-core}. Black disks are the roots, green
squares the critical points, and the green triangle the centroid.
(b)~The supports end on the collision arcs, at their selected collisions,
and touch the balance arcs, which are their envelopes. The crosses are the
points $b$ of Figure~\ref{fig:saddle-geometry}.}
\label{fig:support-sweep}
\end{figure}

There are two different projections in this problem. The rational map
$F_{P,\alpha}$ projects saddle locations to observation points at one
ratio. Its critical values give the ordinary caustic. The projection
$(z,\alpha)\mapsto z$ of the \emph{selected support incidence} then
pools all ratios. Critical values of this second projection include
envelopes of moving tie curves, even when every participating saddle
of the first projection is simple. Neither critical-value set by
itself specifies which spatial arcs are exposed.
In Figure~\ref{fig:support-sweep} the supports of the quartic of
Figure~\ref{fig:asymmetric-quartic-core} end on its collision arcs and
are tangent to its balance arcs.

The graph and its whole-edge property come from \cite{HS3}. To
determine which of its edges are exposed, we first give a contour
test for membership in the core.

\subsection{A support test using only the logarithmic landscape}
\label{subsec:landscape-support-test}

For $z\notin Z(P)$ and $0<\alpha<d$, denote by
\[
 \Conn_P(z,\alpha)
 =\overline{\Omega_z}\cap\overline{\Omega_\infty}
\]
the finite nonempty set of connecting saddles at the barrier. The
components in this formula are the two strict-superlevel components
of $\{\mathcal L_{P,z,\alpha}>\Blev_P(z,\alpha)\}$, with their
positive ends understood. Thus $\Conn_P$ is specified by a level-set
connectivity problem, not by taking the largest height of all saddle
solutions.

Define a Boolean function, for $z\notin\mathscr D_P$, by
\begin{equation}\label{eq:contour-membership-bit}
 \epsilon_P(z)=1
 \quad\Longleftrightarrow\quad
 \exists\alpha\in(0,d):
 \left\{\begin{array}{l}
  \#\Conn_P(z,\alpha)\ge2,\quad\hbox{or}\\
  F_{P,\alpha}'(w)=0\text{ for some }w\in\Conn_P(z,\alpha).
 \end{array}\right.
\end{equation}
\begin{proposition}[Exact support and core tests]
\label{prop:exact-selection-test}
For a non-root observation point,
\begin{equation}\label{eq:exact-fixed-support-test}
 z\notin\FixSh_{\alpha,P}
 \quad\Longleftrightarrow\quad
 \Conn_P(z,\alpha)\text{ consists of one simple saddle}.
\end{equation}
Consequently
\begin{equation}\label{eq:exact-core-selection-test}
 \Sh_P=\mathscr D_P\cup
       \{z\in\C\setminus\mathscr D_P:\epsilon_P(z)=1\}.
\end{equation}
In particular, a point outside $\mathscr D_P$ is outside the core
exactly when there is one simple connecting saddle at \emph{every}
interior ratio. This condition imposes no restriction on unselected
saddles, which can collide or have equal heights there.
\end{proposition}
\begin{proof}
One simple connecting saddle persists on a joint neighborhood and
makes the barrier harmonic in $z$, by
Proposition~\ref{prop:simple-selection}. Conversely, a point outside
the fixed-ratio support has a root-free neighborhood on which the
potential, and hence the barrier, is harmonic. The harmonic-barrier
assertion of that proposition gives one simple connecting saddle.
This proves \eqref{eq:exact-fixed-support-test}, including the case
of a unique multiple connecting saddle.

If $z\in\Sh_P\setminus\mathscr D_P$, compactness in the ratio,
the endpoint exclusions, and closedness of support incidence give
an interior ratio with $z\in\FixSh_{\alpha,P}$. Conversely every
fixed-ratio support is in the core. Apply the first equivalence and
use $\mathscr D_P\subseteq\Sh_P$.
\end{proof}

The test is finite in the saddle variable: all the saddles are roots
of the degree-$s$ equation
\[
 S_P(w;z,\alpha):=(w-z)N_P(w)-\alpha Q_P(w)=0.
\]
For the stated non-root observation points and interior ratios every
root of this reduced equation is ordinary. The barrier is one of
its finitely many critical heights. Ordering those heights and
checking connectivity of the positive ends determines the barrier
and then its connecting saddles. Equal height alone does not perform
the last step.

For completeness, the compact incidence space is
\begin{equation}\label{eq:full-selected-incidence}
 \mathcal I_P=
 \overline{\{(z,\alpha):0<\alpha<d,\ z\in\FixSh_{\alpha,P}\}}
 \subset K_P\times[0,d].
\end{equation}
Its endpoint fibers are $(Z(P)\cup Z(P'))\times\{0\}$ and
$\{\centroid_P\}\times\{d\}$, and its projection is $\Sh_P$.
The incidence is definable in the real exponential field and has
dimension at most two \cite{HS2,HS3}. On a stratification with
constant projection rank, \emph{every} preimage of a boundary point
has rank less than two: a rank-two preimage maps onto a spatial
neighborhood. The converse is false. Several rank-deficient sheets
can together cover a neighborhood; Theorem~\ref{thm:boundary-normal-test}
gives an explicit instance with opposite vacant normals.

\subsection{Explicit collision and secant equations}
\label{subsec:explicit-boundary-candidates}

Set
\[
 A_P(w)=Q_P'(w)N_P(w)-Q_P(w)N_P'(w),\qquad
 D_P(w,\alpha)=N_P(w)^2-\alpha A_P(w).
\]
On $Q_PN_P\ne0$, $D_P/N_P^2=F_{P,\alpha}'$. Thus the
ordinary collision candidates are exactly the projections of
\begin{equation}\label{eq:polynomial-collision-system}
 S_P(w;z,\alpha)=D_P(w,\alpha)=0,\qquad
 Q_P(w)N_P(w)\ne0,\qquad 0<\alpha<d.
\end{equation}
Their spatial set is denoted by $\mathscr G_P^{\mathrm{col}}$.
Equivalently, eliminate $\alpha$ to obtain
\[
 \alpha=\frac1{h'(w)},\qquad
 z=w-\frac{h(w)}{h'(w)},\qquad \alpha\in(0,d).
\]
The compactification of this image is
$\mathcal E_P$; Proposition~\ref{nb:prop:compact-caustic} accounts
for the roots, critical points, and centroid without unreduced
discriminant artifacts.

The other candidate family has an equally explicit parametrization.
For $w_1\ne w_2$ put
\begin{align}
 \alpha_{\mathrm{sec}}(w_1,w_2)
  &=\frac{w_1-w_2}{h(w_1)-h(w_2)},\label{eq:explicit-secant-ratio}\\
 z_{\mathrm{sec}}(w_1,w_2)
  &=\frac{w_2h(w_1)-w_1h(w_2)}{h(w_1)-h(w_2)}.
                                                    \label{eq:explicit-secant-image}
\end{align}
Retain precisely the pairs satisfying
\begin{equation}\label{eq:explicit-balanced-system}
 \begin{gathered}
 P(w_j)P'(w_j)\ne0\ (j=1,2),\qquad h(w_1)\ne h(w_2),\\
 \alpha_{\mathrm{sec}}\in\R,\qquad 0<\alpha_{\mathrm{sec}}<d,\\
 |P(w_1)|^2=|P(w_2)|^2,\qquad
 |P'(w_1)|^2=|P'(w_2)|^2.
 \end{gathered}
\end{equation}
Then $\mathscr G_P^{\mathrm{bal}}$ is exactly their
$z_{\mathrm{sec}}$-image. The denominator cannot vanish for distinct
ordinary saddles with a common image at a finite ratio. These
formulas are just the two equations
$w_j-\alpha h(w_j)=z$ solved for $\alpha,z$.

Both candidate systems are real algebraic equalities and inequalities
after the real and imaginary parts are separated and denominators
are cleared \emph{with their nonvanishing conditions retained}.
For instance, if
$\Delta_{12}=Q_P(w_1)N_P(w_2)-Q_P(w_2)N_P(w_1)$, then
\[
 \alpha_{\mathrm{sec}}
 =\frac{(w_1-w_2)N_P(w_1)N_P(w_2)}{\Delta_{12}},\qquad
 z_{\mathrm{sec}}
 =\frac{w_2Q_P(w_1)N_P(w_2)-w_1Q_P(w_2)N_P(w_1)}{\Delta_{12}}.
\]
Neither system imposes contour selection or spatial exposure.

\subsection{The finite candidate graph}
\label{subsec:finite-boundary-graph}

Use the following compact graph, with planar closure at fixed $P$:
\begin{equation}\label{eq:full-candidate-graph}
 \mathscr G_P=\partial K_P\ \cup\ \mathscr D_P\ \cup\
 \left(K_P\cap\overline{\mathscr G_P^{\mathrm{col}}
                              \cup\mathscr G_P^{\mathrm{bal}}}\right).
\end{equation}
Equivalently, its last two terms may be replaced by
$K_P\cap(\mathcal E_P\cup\overline{\mathscr G_P^{\mathrm{bal}}})$.
The hull boundary is a bookkeeping addition; it is not automatically
a shadow boundary.

\begin{proposition}[Algebraic graph containing the whole boundary]
\label{prop:full-candidate-graph}
The set $\mathscr G_P$ is compact and semialgebraic, has dimension
at most one, and contains $\partial\Sh_P$. It has a finite
decomposition into vertices and open embedded real-analytic
semialgebraic edges. The vertices can include $\mathscr D_P$ and
all endpoints, singularities, and intersections. The graph lies in
a real algebraic curve of degree bounded in terms of $d$ alone.
\end{proposition}
\begin{proof}
These are the candidate-graph assertions of \cite{HS3}. We recall
why balanced pairs do not create a two-dimensional candidate image.
Away from collisions choose two simple inverse branches, whether
selected or not. Their balanced incidence satisfies
$g=g_\alpha=0$ and $\nabla_zg\ne0$ for the difference $g$ of their
real critical heights. A two-dimensional stratum of that incidence
has tangent space $\ker Dg$, which contains the vertical ratio
direction. Spatial projection therefore has rank one. Lower-dimensional
strata also have image dimension at most one, and pairs involving a
multiple saddle already project into the collision set. The latter
has dimension at most one because there are finitely many critical
values at each fixed ratio. Semialgebraic projection and closure
preserve these dimension bounds. The boundary containment is
Proposition~\ref{prop:boundary-alternative}.

Finite semialgebraic decomposition gives the edges and vertices.
Real quantifier elimination applied to the fixed-degree polynomial
systems gives a uniform finite list of defining polynomials. On a
one-dimensional fiber, at least one nonzero specialized polynomial
vanishes at every point; their product contains the graph and has
degree bounded in terms of $d$. This is the degree argument of
\cite{HS3}.
\end{proof}

Call the connected components of $\C\setminus\mathscr G_P$ its
\emph{faces}. Every face is either wholly in $\Sh_P$ or wholly
outside it, since the boundary is in the graph. An edge has two
local adjacent faces $F_e^+,F_e^-$; these are allowed to be the same
global face, as happens for a nonseparating segment.

\begin{lemma}[Whole-edge selection]\label{lem:full-whole-edge}
Every open edge of the above decomposition is either wholly in
$\Sh_P$ or disjoint from it.
\end{lemma}
\begin{proof}
This is the continuation lemma of \cite{HS3}. Its proof explains
why one sample per edge suffices. Take a small root-free Jordan disk
$D$ in which the graph is one crossing arc. Each side is either
included or excluded. An included side includes the whole intervening
arc by closedness. If both sides are excluded but some point of the
arc is missing from the core, the gap connects the two sides, so
$D\setminus\Sh_P$ is connected.

The conservation identity of \cite{HS3} is
\begin{equation}\label{eq:boundary-conservation}
 C_{\rho_P}'(z)=-\rootC_P(z)^2\qquad(z\notin\Sh_P).
\end{equation}
On $D$ choose a holomorphic primitive $J$ of $-\rootC_P^2$.
On the connected complement just described,
$C_{\rho_P}=J+c$ for one constant $c$. The arc has area zero,
so this equality holds almost everywhere on $D$. Applying the
distributional identity $\partial_{\bar z}C_{\rho_P}=\pi\rho_P$
shows that $\rho_P(D)=0$. Thus no point of that local arc is in
the core. It follows that membership on an edge is relatively open
as well as relatively closed, proving the claim.
\end{proof}

For every face $F$ and open edge $e$, choose sample points
$q_F\in F$ and $q_e\in e$ and set
\begin{equation}\label{eq:cell-labels}
 \epsilon_F=\epsilon_P(q_F),\qquad
 \epsilon_e=\epsilon_P(q_e),
\end{equation}
using the landscape test \eqref{eq:contour-membership-bit}.
None of these samples is in $\mathscr D_P$. The labels are
independent of the samples. The unbounded face has label zero.

\begin{theorem}[Exact reconstruction of the full limiting boundary]
\label{thm:full-boundary-graph}
Let $P$ have at least two distinct roots. With the graph, faces,
edges, and contour labels just defined,
\begin{equation}\label{eq:exact-boundary-edges}
 \boxed{\displaystyle
 \partial\Sh_P=
 \bigcup_{\substack{e:\ \epsilon_e=1\\
                  \epsilon_{F_e^+}\epsilon_{F_e^-}=0}}
                  \overline e .}
\end{equation}
The union is finite. The core itself is
\begin{equation}\label{eq:exact-core-cells}
 \Sh_P=
 \bigcup_{F:\epsilon_F=1}\overline F
 \ \cup\
 \bigcup_{\substack{e:\epsilon_e=1\\
                   \epsilon_{F_e^+}=\epsilon_{F_e^-}=0}}
                   \overline e .
\end{equation}
Thus an included edge is a boundary edge exactly when at least one
local side is excluded. More explicitly,
\[
\begin{array}{c|c|l}
(\epsilon_{F_e^+},\epsilon_{F_e^-})&\epsilon_e&
                         \text{local role of }e\\ \hline
(1,1)&1&\text{interior candidate arc; not boundary}\\
(1,0)\text{ or }(0,1)&1&\text{boundary of the planar body}\\
(0,0)&1&\text{filament; both local sides are outside}\\
(0,0)&0&\text{discarded candidate arc}.
\end{array}
\]
The first three rows list all possible included edges. All boundary
vertices are supplied by taking edge closures; there are no additional
isolated boundary points. No simplicity, convex-position, nondegenerate-fold,
or finite-support-fiber hypothesis is required.
\end{theorem}
\begin{proof}
Proposition~\ref{prop:exact-selection-test}, whole-face selection,
and Lemma~\ref{lem:full-whole-edge} identify the labels with actual
membership. Closedness forces $\epsilon_e=1$ whenever an adjacent
face is included. A disk at an open edge is the union of its crossing
arc and its two sides. If both sides are included, the disk is in
the core. If at least one is excluded and the edge is included,
every point of the edge is on the boundary. If both sides and the
edge are excluded, the disk misses the core. This proves the table
and \eqref{eq:exact-boundary-edges} away from the vertices.

A boundary vertex not in the closure of any boundary edge would be
an isolated boundary point, since there are finitely many graph
cells. A sufficiently small punctured disk about such a point has
no boundary and is connected. It is therefore either wholly in the
interior of the core or wholly in its complement. In the first case
closedness makes the whole disk part of the core, contradicting that
the center is a boundary point. In the second case the center is an
isolated point of the core, contradicting its perfectness. This
proves the boundary formula at every vertex.

Every included edge adjacent to an included face already lies in
the closure of that face. Any included vertex not incident to an
included face or edge would similarly be isolated in the core.
The remaining included edges are exactly the second union in
\eqref{eq:exact-core-cells}, proving that formula as well.
\end{proof}

\begin{figure}[!htb]
\centering
\includegraphics[width=393bp]{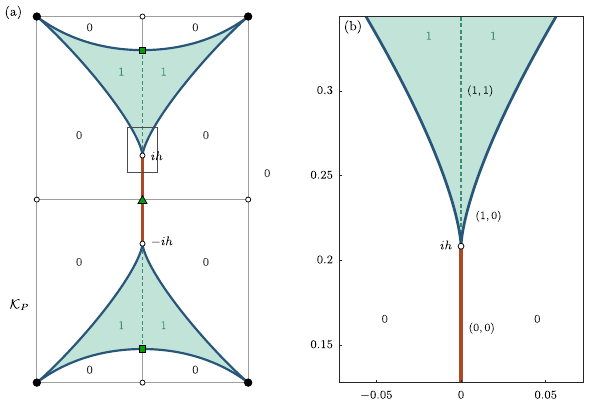}
\caption{The candidate graph $\mathscr G_P$ of $P(w)=w^4+w^2+1$
(Example~\ref{ex:rectangular-quartic-core}) and its cell labels.
(a)~Included faces are shaded; the bits are the face labels
$\epsilon_F$, checked numerically with the barrier test
\eqref{eq:contour-membership-bit} at one sample point per face.
Blue edges bound the planar body; they are collision arcs. The rust
filament $i[-h,h]$ is an included edge with two excluded sides.
Dashed edges are interior candidate arcs. Grey edges are discarded;
among them are $\partial K_P$ and the real segment, which carries
balanced pairs. Roots are black, critical points green squares, and
the centroid, also a critical point, a green triangle.
(b)~The enlargement at $ih$ shows three rows
$(\epsilon_{F_e^+},\epsilon_{F_e^-})$ of the table in
Theorem~\ref{thm:full-boundary-graph}.}
\label{fig:candidate-graph}
\end{figure}

Figure~\ref{fig:candidate-graph} shows the graph and its labels for
the quartic $w^4+w^2+1$ of Example~\ref{ex:rectangular-quartic-core}.
All four rows of the table occur.

\subsection{Filaments, holes, and endpoint completion}
\label{subsec:all-boundary-pieces}

Write
\[
 \mathcal B_P^{\mathrm{pl}}=\overline{\operatorname{int}\Sh_P},
 \qquad
 \mathcal L_P=\overline{\Sh_P\setminus\mathcal B_P^{\mathrm{pl}}}.
\]
The body-and-segments theorem of \cite{HS3} says that
$\mathcal L_P$ is empty or a finite union of closed nondegenerate
straight segments on reflection axes of the root multiset, and
that $\mathcal L_P\cap\mathcal B_P^{\mathrm{pl}}$ is finite.
Since adjoining finitely many segments creates no new interior,
\begin{equation}\label{eq:entire-body-boundary}
 \boxed{\quad
 \partial\Sh_P=\partial\mathcal B_P^{\mathrm{pl}}\cup\mathcal L_P,
 \qquad
 \partial\AllSh_P=\partial\mathcal B_P^{\mathrm{pl}}
                          \cup\mathcal L_P\cup T_P.\quad}
\end{equation}
These identities include the case of an empty planar body. When an
edge has two excluded sides, only a straight reflection-axis edge
needs a separate membership test. The edge table and the
body-and-segments theorem now give Theorem~\ref{thm:full-boundary-summary}.

Joining excluded faces through excluded edges recovers the components
of the complement, including every hole. An excluded vertex has a
whole neighborhood in the complement. For a distinguished point of
$\mathscr D_P$, membership in the boundary is decided by the incident
edges, just as it is for a cusp, a corner, or a filament attachment.

\section{A terminating boundary algorithm from \texorpdfstring{$P$}{P} alone}
\label{sec:effective-boundary}

Inclusion of an open cell neighborhood can be witnessed at one
rational ratio. To certify exclusion we cover the ratio interval by
one-saddle contours and two endpoint intervals. The contour height
comparison uses only the two rational endpoint exponents. The
polynomial tests follow the moving saddle over the entire interval.

\subsection{Input, output, and algebraic operations}
\label{subsec:algorithm-input}\label{subsec:boundary-prescription}

An input is a nonzero polynomial. The real and imaginary parts of its
coefficients are specified by integer polynomials and rational isolating
intervals. We take the core of a nonzero constant to be empty.
In positive degree we normalize $P$ to be monic. An exact
output is a Boolean combination of polynomial sign conditions in
$(x,y)=(\Ree z,\Imm z)$ with specified real algebraic coefficients,
or a finite semialgebraic decomposition with endpoints and incidences.

\begin{theorem}[Terminating boundary computation]
\label{thm:effective-boundary}
There is an algorithm which, given an algebraic polynomial $P$ alone,
terminates and outputs exact semialgebraic formulas for both $\Sh_P$
and $\partial\Sh_P$, together with a finite selected-arc decomposition,
algebraically encoded endpoints, and adjacent-side labels. A finite certificate can be verified by real-algebraic computations
without repeating the search. Theorem~\ref{thm:uniform-effective-boundary}
gives the corresponding uniform formulas for arbitrary complex coefficients.
\end{theorem}

We use effective real quantifier elimination, root isolation,
semialgebraic connected components, and decomposition \cite{BPR}.
For a rational ratio $r=p_0/q_0\in(0,d)$, with positive integers
$p_0,q_0$, the barrier superlevel sets have the polynomial description
\begin{equation}\label{eq:rational-boundary-selection}
 |P(w)|^{2q_0}\ge\lambda|w-z|^{2p_0},\qquad\lambda>0,
\end{equation}
with the positive ends adjoined. At algebraic observation points the
exponentiated critical heights are algebraic. Connectivity at those
levels determines the selected saddles. The rational-ratio support
algorithm of \cite[Appendix on algebraic selection at rational ratios]{HS3}
computes the entire support, so for any given semialgebraic $U$
over the real algebraic numbers one can decide
\begin{equation}\label{eq:effective-positive-witness}
                         U\cap\FixSh_{r,P}\ne\varnothing .
\end{equation}

\subsection{Polynomial certificates for an interval of ratios}
\label{subsec:interval-certificates}

For a positive rational number $r=p/q$, define the polynomial
comparison
\begin{equation}\label{eq:endpoint-height-comparison}
 \mathsf H_r(u,w;z):=
 |P(w)|^{2q}|u-z|^{2p}
       -|P(u)|^{2q}|w-z|^{2p}.
\end{equation}
At points avoiding $Z(P)\cup\{z\}$, its positivity is equivalent to
$\mathcal L_{P,z,r}(u)<\mathcal L_{P,z,r}(w)$.
For fixed $u,w,z$ the difference of these two heights is affine in
the ratio. Hence
\begin{equation}\label{eq:two-endpoint-control}
 \mathsf H_a(u,w;z)>0,\quad\mathsf H_b(u,w;z)>0
 \quad\Longrightarrow\quad
 \mathcal L_{P,z,\beta}(u)<\mathcal L_{P,z,\beta}(w)
 \quad(a\le\beta\le b).
\end{equation}
Here $a,b$ are rational. The points $u$ and $w$ may themselves depend
on $\beta$: the implication is applied at their actual values.

We first record why a contour with the asserted shape certifies
selection, rather than just an upper bound for the barrier.

\begin{lemma}[One-maximum certificate]
\label{lem:one-maximum-certificate}
Let $z\notin Z(P)$ and $0<\beta<d$. Suppose a root-free Jordan curve
surrounding $z$ passes through an ordinary simple saddle $w$, has
real phase strictly below $\mathcal L_{P,z,\beta}(w)$ everywhere else,
and passes through $w$ in a strictly descending quadratic direction.
Then $\Conn_P(z,\beta)=\{w\}$, and $z\notin\FixSh_{\beta,P}$.
\end{lemma}
\begin{proof}
Put $c=\mathcal L_{P,z,\beta}(w)$. Every component of the strict
superlevel set $\{\mathcal L_{P,z,\beta}>c\}$ is attached to a positive end.
Indeed, a component containing neither $z$ nor infinity is relatively
compact away from the positive ends and the roots, and would give
an interior maximum of a nonconstant harmonic function. There are
therefore at most two such components.

The Jordan curve separates the component attached to $z$ from the
one attached to infinity. The two strictly higher sectors at the
simple saddle lie on opposite local sides of the descending passage,
so $w$ is in the closures of both components. Their closures can
meet nowhere else: any meeting point must lie on the Jordan curve,
whose other points have height strictly less than $c$. Thus $c$ is
the connecting level and $w$ its only connecting saddle. The exact
fixed-support test \eqref{eq:exact-fixed-support-test} proves the last
assertion.
\end{proof}

Fix an algebraic observation point $z\notin\mathscr D_P$. All the
auxiliary data in the following definition are rational; a rational
complex number has rational real and imaginary parts. Write
\begin{equation}\label{eq:certificate-hessian}
 \mathsf T_{z,\beta}(u)=
 \left(\frac{P'}P\right)'(u)+\frac{\beta}{(u-z)^2}
                         =\partial_w^2\Phi_{P,z,\beta}(u).
\end{equation}

\begin{definition}[Interval contour certificate]
\label{def:interval-contour-certificate}
A certificate consists of rational numbers $0<a<b<d$, a closed disk
$B$ with rational center and radius, a nonzero rational complex
number $v$, positive rationals $\delta,\kappa$, and a finite list of
rational complex vertices $u_1,\ldots,u_m$. It is accepted if all the
following conditions hold for every $\beta\in[a,b]$.
\begin{enumerate}[label=\textup{(\roman*)},leftmargin=2.2em]
\item The reduced equation $S_P(w;z,\beta)=0$ has exactly one zero
in $B$, this zero is in the interior of $B$, and it is ordinary and
simple. Denote it by $w(\beta)$.
\item The central segment
$[w(\beta)-\delta v,w(\beta)+\delta v]$, followed by the polygonal
chain
\[
 w(\beta)+\delta v,\ u_1,\ldots,u_m,\ w(\beta)-\delta v,
\]
forms a Jordan curve avoiding $Z(P)\cup\{z\}$ and surrounding $z$.
Denote the complementary polygonal chain, including its endpoints,
by $C_\beta$.
\item Throughout the central segment,
\begin{equation}\label{eq:certificate-central-concavity}
 \Ree\bigl(v^2\mathsf T_{z,\beta}(w(\beta)+tv)\bigr)
                      \le-\kappa\qquad(-\delta\le t\le\delta).
\end{equation}
\item For every $u\in C_\beta$, both
\begin{equation}\label{eq:certificate-chain-gap}
 \mathsf H_a(u,w(\beta);z)>0,
 \qquad \mathsf H_b(u,w(\beta);z)>0
\end{equation}
 hold.
\end{enumerate}
The interval certified by these data is $[a,b]$.
\end{definition}

\begin{lemma}[Decidable verification and completeness]
\label{lem:effective-interval-certificates}
Acceptance of an interval contour certificate is decidable by real
quantifier elimination. Every accepted certificate proves
\[
             z\notin\FixSh_{\beta,P}\qquad(a\le\beta\le b).
\]
Conversely, if $z\notin\FixSh_{\alpha,P}$ for an interior ratio
$\alpha$, an accepted certificate exists with $a<\alpha<b$.
Thus enumeration of the accepted intervals gives an open cover,
by their interiors, of all ratios at which $z$ is off support.
\end{lemma}
\begin{proof}
There is no function symbol for $w(\beta)$ in a verification query.
Quantify a complex variable $w$ satisfying the saddle equation and
lying in $B$; condition (i) makes it unique. Existence, uniqueness,
ordinariness, and simplicity are polynomial conditions after real
and imaginary parts are separated. Segment membership is
parametrized by a real variable in $[0,1]$. Embeddedness of a finite
polygon is checked by segment-intersection tests. Which component
of its complement contains $z$ is a semialgebraic connectivity test;
equivalently, one computes its winding number by exact ray
intersections. These tests can be performed with the parameters
present. In (iii), all denominators are nonzero by (ii), and
multiplication by their squared absolute values makes the inequality
polynomial without changing its sign. Condition (iv) is already
polynomial. Quantifier elimination therefore decides the entire
certificate, including its universal quantifier over $\beta$.

Uniqueness in the fixed isolating disk and the implicit-function
theorem make $w(\beta)$ continuous and locally analytic on $[a,b]$.
The derivative of the real phase on the central segment vanishes
at $t=0$. Twice integrating (iii) gives
\[
 \mathcal L_{P,z,\beta}(w(\beta)+tv)
 \le \mathcal L_{P,z,\beta}(w(\beta))-\tfrac12\kappa t^2.
\]
On $C_\beta$, implication \eqref{eq:two-endpoint-control} gives the
strict gap at the actual ratio $\beta$. The entire Jordan curve
therefore has its unique nondegenerate maximum at the saddle.
Lemma~\ref{lem:one-maximum-certificate} proves soundness.

For completeness, the exact fixed-support test and
Proposition~\ref{prop:contour-variation} give a one-simple-saddle
barrier contour at $(z,\alpha)$. Choose a rational direction $v$
in its descending cone. For sufficiently small rational $\delta$
the straight passage $w(\alpha)+tv$ satisfies (iii), with a strict
margin and some rational $\kappa>0$. In the local Morse coordinate,
its two ends are in the same two descending sectors as the original
passage. They can therefore be attached to the rest of the contour
inside the strict sublevel set. Approximate that compact remaining
arc by a simple polygon with rational intermediate vertices,
keeping its endpoints $w(\alpha)\pm\delta v$. The approximation can
be chosen root-free, with the same winding, and with a positive
height gap on its whole complementary chain.

Choose a rational isolating disk for the simple saddle. For ratios
sufficiently near $\alpha$, the saddle stays isolated, the polygon
stays embedded with the same winding, and the central inequality
and the complementary-chain gap persist. The comparison
\[
 (\beta,r,u)\longmapsto
 \mathcal L_{P,z,r}(u)-\mathcal L_{P,z,r}(w(\beta))
\]
is continuous on the compact chain family, including when its
vertices move with $\beta$. Shrinking the neighborhood once more,
both endpoint comparisons hold for rational $a<\alpha<b$ in that
neighborhood and every $\beta\in[a,b]$. This produces an accepted
certificate. This existence argument requires no effective choice
of the original contour: the rational certificate is eventually
found by exhaustive enumeration, and its acceptance is decidable.
\end{proof}

Notice that the certificate does not require all saddle roots to be
simple or to have distinct heights. Only the root in its isolating
disk is constrained. Unselected collisions and accidental equal
heights consequently do not obstruct the exclusion search.

\subsection{Effective treatment of both endpoint ratios}
\label{subsec:effective-endpoints}

Covering a compact interior ratio interval is not enough by itself.
We now compute endpoint intervals rather than appeal to an unknown
rate in \eqref{eq:endpoint-supports-local}.

\begin{lemma}[Quantitative algebraic small-ratio certificate]
\label{lem:effective-small-ratio}
Let $R$ be an algebraic polynomial of positive degree $D$ with
$R(0)R'(0)\ne0$, and put $b=R'(0)/R(0)$. Choose positive rational
numbers $\varrho,b_0,M$, with $M\ge1$, such that
\begin{equation}\label{eq:small-ratio-analytic-bounds}
 \begin{gathered}
 R(u)\ne0\quad (|u|\le2\varrho),\\
 |b|\ge b_0,\qquad
 \left|\left(\frac{R'}R\right)'(u)\right|\le M
                      \quad (|u|\le2\varrho).
 \end{gathered}
\end{equation}
Then the explicit rational number
\begin{equation}\label{eq:explicit-small-ratio-cap}
 \boxed{\quad
 \eta=\min\left\{\frac D4,\frac{b_0\varrho}{4},
                                  \frac{b_0^2}{32M}\right\}>0
 \quad}
\end{equation}
is an endpoint exclusion certificate: for every $0<\beta\le\eta$,
the landscape $\log|R(u)|-\beta\log|u|$ has one simple connecting
saddle. The bounds in \eqref{eq:small-ratio-analytic-bounds} are
real-algebraically verifiable. They can also be obtained directly
from coefficient majorants as in
Corollary~\ref{cor:coefficient-endpoint-cap}, without a quantified
search over small ratios.
\end{lemma}
\begin{proof}
Let
\[
 A(u)=\log\frac{R(u)}{R(0)}=\sum_{j\ge1}c_j u^j,
 \qquad A(0)=0,\qquad A'(0)=b.
\]
This holomorphic logarithm exists on a neighborhood of the closed
disk in the hypothesis. On $|u|=2\beta/b_0\le\varrho/2$,
\[
 |uA'(u)-bu|\le M|u|^2\le\beta/8,
 \qquad |bu-\beta|\ge\beta.
\]
Rouch\'e's theorem gives exactly one zero, counted with multiplicity,
of $uA'(u)-\beta$ in that circle. Denote it by $u_*$. It is simple,
nonzero, and satisfies $|u_*|<2\beta/b_0$; also
$u_*R'(u_*)=\beta R(u_*)$, so it is an ordinary saddle.

On the circle $u=u_*e^{i\theta}$ the phase difference is
\begin{align*}
 A(u_*e^{i\theta})-A(u_*)-i\beta\theta
 ={}&\beta(e^{i\theta}-1-i\theta)\\
 &+\sum_{j\ge2}c_j u_*^j
       \{e^{ij\theta}-1-j(e^{i\theta}-1)\}.
\end{align*}
For $|x|=1$, elementary telescoping gives
\[
 |x^j-1-j(x-1)|\le j(j-1)(1-\Ree x).
\]
Cauchy's coefficient bound for $A''$ on $|u|\le2\varrho$ yields
\[
 \sum_{j\ge2}j(j-1)|c_j||u_*|^j
 \le\frac{M|u_*|^2}{1-|u_*|/(2\varrho)}
 \le2M|u_*|^2
 \le\frac{8M\beta^2}{b_0^2}\le\beta/4.
\]
The real phase difference is therefore at most
$-\tfrac12\beta(1-\cos\theta)$, strictly negative except at the
saddle. Its angular second derivative there equals
$-\Ree\{\beta+u_*^2A''(u_*)\}<0$, since
$|u_*^2A''(u_*)|\le\beta/8$. The circle is root-free and surrounds
zero. Lemma~\ref{lem:one-maximum-certificate} proves the assertion.

Nonvanishing and the displayed derivative bound on a closed disk
are polynomial conditions after denominators are cleared with their
squared absolute values. Thus the proposed bounds and their endpoint
conclusion have a finite real-algebraic verification. Existence of
such bounds follows from $R(0)R'(0)\ne0$; the next corollary gives
an explicit construction.
\end{proof}

\begin{corollary}[Endpoint caps from coefficient majorants]
\label{cor:coefficient-endpoint-cap}
Write
\[
 \frac{R(u)}{R(0)}=1+\sum_{j=1}^{D}a_j u^j.
\]
Choose rational $A_j\ge|a_j|$, with $A_j\ge0$, and a positive
rational $b_0\le|a_1|$. Set
\begin{equation}\label{eq:endpoint-coefficient-majorants}
 \begin{gathered}
 B_0=\sum_{j=1}^{D}A_j,\qquad
 B_1=\sum_{j=1}^{D}jA_j,\qquad
 B_2=\sum_{j=1}^{D}j(j-1)A_j,\\
 \varrho=\min\left\{\frac12,\frac1{4B_0}\right\},\qquad
 M=\max\{1,\,2B_2+4B_1^2\}.
 \end{gathered}
\end{equation}
These numbers satisfy \eqref{eq:small-ratio-analytic-bounds}; hence
\eqref{eq:explicit-small-ratio-cap} computes a certified positive
endpoint cap using coefficient arithmetic and algebraic comparisons.
\end{corollary}
\begin{proof}
Since $a_1\ne0$, we have $B_0>0$. For $|u|\le2\varrho\le1$,
put $E(u)=R(u)/R(0)$. Then
\[
 |E(u)-1|\le2\varrho B_0\le\tfrac12,
 \qquad |E'(u)|\le B_1,\qquad |E''(u)|\le B_2.
\]
Thus $|E(u)|\ge1/2$, and
\[
 \left|\left(\frac{R'}R\right)'(u)\right|
 =\left|\frac{E''(u)}{E(u)}-
                          \left(\frac{E'(u)}{E(u)}\right)^2\right|
 \le2B_2+4B_1^2\le M.
\]
Rational upper bounds $A_j$ and a positive lower bound $b_0$ are
computable from the algebraic coefficients; their validity is checked
by $A_j^2\ge|a_j|^2$ and $0<b_0^2\le|a_1|^2$. This proves both the
bounds and the stated computation. Sharper disk bounds may replace
these majorants when they yield larger caps, but are not required for
termination.
\end{proof}

For our observation point $z\notin\mathscr D_P$, apply the lemma to
\begin{equation}\label{eq:two-endpoint-polynomials}
 R_0(u)=P(z+u),\qquad
 R_\infty(u)=u^dP(z+u^{-1}).
\end{equation}
The latter expression is expanded as a polynomial. Both polynomials
have degree $d$, since $P(z)\ne0$, and
\[
 R_0(0)R_0'(0)=P(z)P'(z)\ne0,\qquad
 R_\infty(0)=1,\qquad R_\infty'(0)=d(z-\centroid_P)\ne0.
\]
The inversion identity
\begin{equation}\label{eq:inverted-endpoint-landscape}
 \mathcal L_{P,z,\alpha}(z+u^{-1})
     =\log|R_\infty(u)|-(d-\alpha)\log|u|
\end{equation}
interchanges the two positive ends and preserves their connecting
saddles and simplicity. The computed numbers $\eta_0,\eta_\infty$,
chosen less than $d/3$, therefore prove
\begin{equation}\label{eq:certified-endpoint-exclusion}
 z\notin\FixSh_{\alpha,P}
 \quad\text{for }0<\alpha\le\eta_0
       \text{ or }d-\eta_\infty\le\alpha<d.
\end{equation}
This endpoint subroutine terminates for every algebraic
$z\notin\mathscr D_P$, whether or not $z$ is in the core.

\begin{proposition}[Searchable certificate of core exclusion]
\label{prop:effective-core-exclusion}
For algebraic $P$ and algebraic $z\notin\mathscr D_P$ there is a
procedure $\mathsf{Exclude}(P,z)$ which halts exactly when
$z\notin\Sh_P$. On halting it returns a finite certificate, every
part of which is checked by real-algebraic computations.
\end{proposition}
\begin{proof}
First compute \eqref{eq:certified-endpoint-exclusion}. Enumerate all
rational certificate descriptions from
Definition~\ref{def:interval-contour-certificate}, deciding each one
and retaining its interval when it is accepted. After each acceptance,
check whether the retained intervals cover
\[
                         [\eta_0,d-\eta_\infty].
\]
This is a finite computation with rational interval endpoints.
If they cover, return the endpoint certificates and this finite list.
Soundness of the certificates and
Proposition~\ref{prop:exact-selection-test} imply $z\notin\Sh_P$.
Conversely, when $z\notin\Sh_P$, it is outside every fixed-ratio
support. By Lemma~\ref{lem:effective-interval-certificates}, the
interiors of the accepted intervals cover the displayed compact
interval. A finite subcover exists. Its finitely many rational
descriptions all occur in the enumeration, so the procedure halts.
No upper bound for their description lengths is needed.
\end{proof}

\subsection{Rational witnesses and the stopping rule}
\label{subsec:effective-cell-labels}

The positive search uses the identity
\begin{equation}\label{eq:rational-support-dense-core}
 \Sh_P=\overline{\bigcup_{r\in\mathbb Q\cap(0,d)}\FixSh_{r,P}}.
\end{equation}
Indeed, every interior-ratio support is the Hausdorff limit of supports
at rational ratios by Proposition~\ref{prop:complete-limits}; then
use \eqref{eq:core-union-local}. In particular, any open set meeting
the core meets a support at some rational ratio.

Construct $\mathscr G_P$ and its faces, edges, and vertices by the
polynomial systems of Section~\ref{sec:full-boundary}. Choose algebraic
samples $q_F$ in every face and $q_e$ in every open edge. The
vertices include $\mathscr D_P$, so none of these samples is in that
set. For each edge choose a positive rational radius $r_e$ such that
\begin{equation}\label{eq:effective-edge-disk}
 D_e=\{z:|z-q_e|<r_e\}
\end{equation}
is a graph neighborhood: it meets no vertices and no other edges,
and its two sides belong to the local adjacent faces of $e$.
Such radii exist at regular open-edge points and can be found by
semialgebraic decomposition and quantifier elimination. Equivalently,
search shrinking rational disks and verify the local graph and face
incidences. These disks need not be supplied by the input.

\begin{lemma}[Face labels forced by marked points]
\label{lem:marked-face-labels}
Let $G$ be a finite closed semialgebraic graph containing
$\partial\Sh_P$, and let its faces be the components of $\C\setminus G$.
Every point $b$ of the planar body
$\mathcal B_P^{\mathrm{pl}}=\overline{\operatorname{int}\Sh_P}$
is in the closure of an included face. Thus, if all but one of the
faces incident to $b$ have been excluded, the remaining face is
included. In particular, every point of $\mathscr D_P$ off the
reflection axes of the root multiset can be used as such a mark.
If there is no reflection axis, every point of $\mathscr D_P$ can
be used.
\end{lemma}
\begin{proof}
The graph has empty interior. Hence $b$ is a limit of points of
$\operatorname{int}\Sh_P\setminus G$. There are finitely many faces,
so some face contains a subsequence tending to $b$. Its membership
is constant because $\partial\Sh_P\subseteq G$. The assertion for
$\mathscr D_P$ follows from \eqref{eq:core-union-local} and the
body-and-segments theorem recalled in
Section~\ref{subsec:all-boundary-pieces}: every point of the core
outside its planar body lies on a reflection axis.
\end{proof}

A face meeting $\C\setminus K_P$ is excluded by Gauss--Lucas.
In a vertical decomposition of $G$, one may propagate a known label
between cells by exhibiting a path in $\C\setminus G$ joining them.
For a rational horizontal segment and a polynomial vanishing on $G$,
absence of a real zero on the segment certifies such a path by
univariate root isolation. These tests and the incidence test in
Lemma~\ref{lem:marked-face-labels} give finite certificates for the
labels they determine. A mark on a possible filament requires an
independent reason for membership in the planar body.

For example, suppose $\Sh_P=\mathcal B_P^{\mathrm{pl}}$ and each
bounded face of $G$ is the unique bounded face incident to some
eligible mark. Then $\Sh_P$ is the union of the closures of all
bounded faces. Indeed, the lemma includes every bounded face, and
the graph has empty interior, so their closures exhaust the planar
body. In this case every face label is determined before the
contour search begins.

\begin{lemma}[A face witness from the endpoint saddles]
\label{lem:endpoint-saddle-witness}
Fix $b\notin\mathscr D_P$ and follow the simple saddle issuing from
$w=b$ at $\alpha=0$. Either of the following certifies $b\in\Sh_P$.
\begin{enumerate}[label=\textup{(\roman*)},leftmargin=2.5em]
\item The branch stays simple up to some $\beta\in(0,d)$, where a
different saddle is connecting.
\item The branch stays simple throughout $(0,d)$ and bounded as
$\alpha\uparrow d$.
\end{enumerate}
\end{lemma}
\begin{proof}
The small-ratio contour in Lemma~\ref{lem:effective-small-ratio}
selects the branch tending to $b$. If $b$ were outside the core,
Propositions~\ref{prop:exact-selection-test} and~\ref{prop:simple-selection}
would force the unique simple connecting saddle to follow this branch
for as long as the continuation remains simple. This excludes (i).
After inversion $u=1/(w-b)$ the small-ratio lemma selects a saddle
tending to infinity as $\alpha\uparrow d$, since $b\ne\centroid_P$.
This excludes (ii).
\end{proof}

A chain of isolating disks reaching a finite simple root at $d$ gives
a certificate for algebraic input. On a rational ratio interval bound the constant and
higher Taylor coefficients of the saddle equation on a proposed disk.
If the linear term dominates their sum on the circle throughout the
interval, Rouch\'e's theorem gives one simple root there. A smaller
disk at each common endpoint identifies the roots in consecutive
disks. This witness uses only the one branch it follows.

\begin{corollary}[Circular tests for a face sample]
\label{cor:circular-face-tests}
Let $b\notin\mathscr D_P$. If $|P|$ on $|w-b|=R$ has a unique
nondegenerate angular maximum at $w_R$, put
$\beta_R=(w_R-b)P'(w_R)/P(w_R)$. This number is real. If
$0<\beta_R<d$, then $w_R$ is the unique simple connecting saddle
at that ratio, and can be used in Lemma~\ref{lem:endpoint-saddle-witness}(i).
If every $R>0$ has such a maximum, then $b\notin\Sh_P$.
\end{corollary}
\begin{proof}
Write $H(v,\theta)=\log|P(b+e^{v+i\theta})|$, where $v=\log R$.
At the maximum, $H_\theta=-\Imm\beta_R=0$. At ratio $\beta_R$ the
radial derivative of the phase also vanishes. The circle has a strict
quadratic maximum there, so Lemma~\ref{lem:one-maximum-certificate}
applies. Any zeros on the circle can be bypassed by small detours
strictly below that maximum.

If the hypothesis holds at all radii, the maximizing angle varies
smoothly locally. For $M(v)=\max_\theta H(v,\theta)$, harmonicity
at the maximum gives
\[
 M'=\beta_R,\qquad
 M''=H_{vv}-H_{v\theta}^2/H_{\theta\theta}
     =-H_{\theta\theta}-H_{v\theta}^2/H_{\theta\theta}>0 .
\]
Since $P(b)\ne0$ and $P$ has degree $d$, $\beta_R$ tends to $0$ as
$R\downarrow0$ and to $d$ as $R\to\infty$. Thus the circles give a
unique simple connecting saddle at every interior ratio. Apply
Proposition~\ref{prop:exact-selection-test}.
\end{proof}

For algebraic data, uniqueness of the maximum and negativity of its
second angular derivative are polynomial tests on $|P|^2$ on the
real circle. The all-radii test adds a quantifier $R>0$.

\begin{proposition}[Axial gaps forced by connectedness]
\label{prop:forced-filament-gaps}
Suppose $P$ has at least two distinct roots. Once the face labels
are known, let $B$ be the union of the closures of the included
faces and put $M=B\cup Z(P)\cup\{\centroid_P\}$.
Give each connected component of $M$ one vertex. On each reflection
axis $L$, take the bounded components $J$ of $L\setminus M$
whose entire open interval lies in $\mathscr G_P$. For each such gap
join the vertices containing its two endpoints by an edge. Loops and
parallel edges are allowed.

Every gap is either wholly included or wholly excluded. A gap
containing a critical point of $P$ is included. The included gaps
form a connected spanning subgraph, so every bridge is included.
In particular, if the resulting multigraph is a tree, the face labels
determine the entire core and its boundary.
\end{proposition}
\begin{proof}
The graph $\mathscr G_P$ has empty interior, so
$B=\overline{\operatorname{int}\Sh_P}$ by Lemma~\ref{lem:marked-face-labels}.
The body-and-segments theorem of \cite{HS3} places all remaining
points on closed axial segments with endpoints in $M$.
Distinct axes meet only at $\centroid_P\in M$. Thus membership
is constant on each open gap of $L\setminus M$. An included gap is
bounded by compactness and lies in $\partial\Sh_P\subseteq\mathscr G_P$.
The critical-point test follows from $Z(P')\subseteq\Sh_P$.
All the pieces are semialgebraic and there are finitely many of them.
The core is the union of $M$ and the included gaps. Since every
component of $M$ is present and $\Sh_P$ is connected, contracting
those components gives a connected graph on all the stated vertices.
Every connected spanning subgraph contains each bridge of the
candidate multigraph.
\end{proof}

\begin{lemma}[Positive certificates for cells]
\label{lem:effective-cell-inclusion}
For a face $F$,
\begin{equation}\label{eq:face-rational-witness}
 \epsilon_F=1\quad\Longleftrightarrow\quad
 \exists r\in\mathbb Q\cap(0,d):F\cap\FixSh_{r,P}\ne\varnothing.
\end{equation}
Once both adjacent faces of an edge $e$ are known to be excluded,
\begin{equation}\label{eq:edge-rational-witness}
 \epsilon_e=1\quad\Longleftrightarrow\quad
 \exists r\in\mathbb Q\cap(0,d):D_e\cap\FixSh_{r,P}\ne\varnothing.
\end{equation}
Both right-hand sides have exhaustive searches with decidable tests.
\end{lemma}
\begin{proof}
Whole-face membership and \eqref{eq:rational-support-dense-core}
prove the first equivalence. For the second, the excluded-side
hypothesis and the graph-neighborhood construction imply
$D_e\cap\Sh_P\subset e$. If $e$ is included, this open disk meets
the core and hence a rational-ratio support. Conversely, such a
support supplies a core point on $e$, which includes the whole edge
by Lemma~\ref{lem:full-whole-edge}. Each intersection test is
\eqref{eq:effective-positive-witness}.
\end{proof}

Here is the complete algorithm. A \emph{parallel search} below means
ordinary effective interleaving: neither search is awaited to the
exclusion of the other. For example, at stage $n$ one may compute
the support at the $n$th rational ratio and test the $n$th rational
contour description for every unresolved sample. Every individual
support computation and certificate-verification query terminates.

\begin{enumerate}[label=\textbf{Step \arabic*.},leftmargin=4.5em]
\item \textbf{Normalize and construct the graph.}
Handle a nonzero constant by returning the empty set. If $P$ has
one distinct root, return that singleton as both core and boundary.
For collinear roots return the segment joining the extreme roots,
again as both core and boundary, by
Proposition~\ref{prop:core-geometry}. In all other cases construct
$\mathscr G_P$, its finite cell decomposition, its adjacency data,
the samples, and the disks \eqref{eq:effective-edge-disk}.

\item \textbf{Decide every face.}
Label the unbounded face by $0$. One may first exclude faces meeting
the exterior of the root hull and apply
Lemma~\ref{lem:marked-face-labels} at the eligible marks.
The continuation and circle tests of Lemma~\ref{lem:endpoint-saddle-witness}
and Corollary~\ref{cor:circular-face-tests} can decide further samples.
Interleave any open-ended search for a continuation certificate with
the following searches.
For each unresolved face $F$, run the positive search
\eqref{eq:face-rational-witness} in parallel with
$\mathsf{Exclude}(P,q_F)$. Label $F$ by $1$ when a positive witness
is found, and by $0$ when an exclusion certificate is found.

\item \textbf{Decide the remaining edges.}
An edge with an included adjacent face has label $1$ by closedness.
For edges with both adjacent faces labeled $0$, one may first
construct the axial gaps of Proposition~\ref{prop:forced-filament-gaps}.
All such edges outside the candidate gaps are excluded. Label every
edge of a bridge gap or of a gap containing a critical point by $1$.
One regular edge sample suffices for each unresolved gap.
After excluding a gap, one may delete it and include any newly
created bridges. For each remaining sample run
\eqref{eq:edge-rational-witness} in parallel with
$\mathsf{Exclude}(P,q_e)$ and assign its label according to the
first successful certificate. The individual edge searches also
give a terminating procedure without the gap construction.

\item \textbf{Return the exact sets.}
Return \eqref{eq:exact-core-cells} for the core and
\begin{equation}\label{eq:algorithm-boundary-output}
 \bigcup_{\substack{e:\ \epsilon_e=1\\
             \epsilon_{F_e^+}\epsilon_{F_e^-}=0}}\overline e
\end{equation}
for its boundary. Compute closures and finite unions by quantifier
elimination to obtain quantifier-free formulas. Retain the selected
edge and endpoint descriptions, their side data, and the finite
certificates found during the searches, as detailed in
Section~\ref{subsec:exact-boundary-encoding}.
\end{enumerate}

\begin{proof}[Proof of Theorem~\ref{thm:effective-boundary} for algebraic input]
Step 1 is effective real algebraic geometry. For an included face,
Lemma~\ref{lem:effective-cell-inclusion} makes its positive search
halt. For an excluded face, its sample is outside the core, so
Proposition~\ref{prop:effective-core-exclusion} makes its negative
search halt. Neither search can give an incorrect label. Since there
are finitely many faces, Step 2 finishes.

For an edge with both sides excluded, the same argument applies
using its disk for the positive search and its sample for the
negative search. This proves termination of Step 3, including when
the entire core has empty interior. Step 4 is finite, and
Theorem~\ref{thm:full-boundary-graph} proves that its outputs are
exactly the core and its full boundary, including the vertices.
\end{proof}

\begin{remark}[Why irrational supporting ratios are not missed]
\label{rem:irrational-ratio-algorithm}
A spatial point can have a single irrational supporting ratio. For
an included face the positive test uses the open face, and for an
edge between two excluded faces it uses the disk $D_e$.
Equation~\eqref{eq:rational-support-dense-core} supplies a witness
somewhere in that open set. The exclusion certificates cover every
real ratio.
\end{remark}

\subsection{Exact arc encodings and their verification}
\label{subsec:exact-boundary-encoding}

Factor the curve polynomials and refine the decomposition at
vertical tangencies and singularities. Each nonvertical boundary
arc then has a representation
\begin{equation}\label{eq:boundary-thom-arc}
 \{(x,y):u<x<v,\ f(x,y)=0,\
          \operatorname{Thom}_y(f;x,y)=\sigma\},
\end{equation}
together with the additional sign conditions of the decomposition.
The endpoints $u,v$ and the coefficients of $f$ are real algebraic.
The signs of the successive $y$-derivatives specify one root of $f$.
Vertical arcs are intervals on algebraic vertical lines. Root
encodings identify coincident endpoints exactly. The selected branch
also determines its local germ and any desired finite Puiseux expansion.

Equivalently, on a vertical slab where the leading ordinate coefficients,
discriminants and pairwise resultants of the distinct nonvertical curve factors
are nonzero, each real root keeps its rank in increasing ordinate order.
One can record the selected ranks for each factor. Consecutive slabs
with identical rank lists may share a table row. All exceptional
abscissas are omitted before taking the planar closures of the selected
graphs. This retains both one-sided limits when roots merge.

Side labels identify filaments, and the bounded components of the
complement identify holes. For instance, the segment for $w^2-1$
and the three radial segments for $w^3-1$ have two excluded sides
on every open edge (Proposition~\ref{prop:core-geometry}).

\begin{proposition}[A finite verifier for the returned boundary]
\label{prop:finite-boundary-verifier}
The algorithm can return a finite proof record consisting of the
candidate-cell decomposition and adjacencies, the face and edge
labels, the witnesses or forcing rules used to justify them, and the algebraic
arc encodings. A terminating verifier checks this record from $P$
without repeating any exhaustive search.
\end{proposition}
\begin{proof}
Recompute the candidate graph, or check equality of its proposed
formula with the defining polynomial projection by quantifier
elimination. Cell incidences, distinguished vertices, and graph
neighborhoods are semialgebraically checkable. For a label forced
by Lemma~\ref{lem:marked-face-labels}, verify the eligibility of the
mark, its face incidences, and the recorded exclusions of the other
incident faces. For a label obtained from the positive search, the
witness consists of its rational ratio and an algebraic point of the indicated
intersection with the complete fixed-ratio support; such a point
exists whenever that nonempty semialgebraic intersection exists.
Verify it using the rational-ratio support computation. For the optional
continuation test, check the isolating disk chain and its finite endpoint
or its separation from the certified circle maximum at the same ratio.
For an all-radii exclusion, check the real-circle conditions of
Corollary~\ref{cor:circular-face-tests}. A certificate from
$\mathsf{Exclude}$ consists of two endpoint caps and a finite collection
of accepted interval contour certificates covering the remaining
compact interval. Their checks are
Lemma~\ref{lem:effective-small-ratio} and
Lemma~\ref{lem:effective-interval-certificates}, followed by rational
interval coverage. Labels forced by an included adjacent face use
closedness. For the optional axial-gap labels, verify the components
of $M$, the endpoints and candidate containment of the gaps, and
the critical-point or edge-deletion test for each forced gap.
Verify that every label is accounted for, then
check the core and boundary formulas against the finite union rule
\eqref{eq:algorithm-boundary-output} and
\eqref{eq:exact-core-cells}. Arc equations, isolating conditions,
endpoints, and side data can finally be checked against those formulas.
Each verification is finite; no new witness is sought.
\end{proof}

\subsection{A reusable computation schedule}
\label{subsec:reusable-search-schedule}

Compute the support at each rational ratio once for all unresolved
cells. An open algebraic disk inside a face suffices for its positive
test by \eqref{eq:rational-support-dense-core}. A disk $D_e$ about
an edge can use the same support computations once both adjacent
faces are known to be excluded.

An interval certificate can also be checked with the observation
point quantified over a closed rational rectangle $X$ disjoint from
$\mathscr D_P$. Use the same isolating disk, polygonal vertices,
direction, and constants, and require all four conditions of
Definition~\ref{def:interval-contour-certificate} for every
$(z,\beta)\in X\times[a,b]$. These remain polynomial queries;
the two-endpoint implication is applied at the actual $z,u,w$.
An accepted certificate then excludes $X$ at every ratio in the
interval and can be reused for all samples it contains. Completeness
is unchanged: at an off-support pair the strict contour construction
persists on a small observation neighborhood, and decreasing the
central concavity constant supplies a strict margin. Endpoint caps
can be made uniform on the same rectangle by bounding the normalized
coefficients and their nonzero linear term there. For a fair search, enumerate ratios by height and contour
certificates by encoding length. Numerical saddle approximations
can suggest certificates for immediate exact verification.
Problem~\ref{prob:exposure} asks for a bound on the search cost.

\paragraph{Meetings of ratio-parametrized arcs.}
Suppose a candidate family has a polynomial equation $D(Z,t)=0$,
with constant nonzero leading coefficient in the spatial variable
$Z$. To test for a common spatial point at distinct real ratios
$t,u$, put $s=t+u$, $p=tu$. Reduction in a fresh variable $T$ gives
\begin{equation}\label{eq:unordered-ratio-remainder}
 D(Z,T)\equiv A(Z,s,p)T+B(Z,s,p)\pmod{T^2-sT+p}.
\end{equation}
For $s^2>4p$ the two evaluations vanish exactly when $A=B=0$ at
that spatial point. The admissible ratios are the two roots of the
quadratic, so their interval restrictions can be imposed directly.
For complex coefficients the real and imaginary parts of
$\operatorname{Res}_Z(B,A)$ give two equations in $s,p$. For a real
family, a common nonreal spatial root also forces its conjugate to
be common. Hence both coefficients of any linear subresultant of
$B,A$ must vanish. This latter test can retain a pair with two real
common spatial roots.

In either case, if the two equations have a nonzero resultant in
$p$, isolate its real roots $s$. A subresultant linear in $p$ with
nonzero leading coefficient then recovers the product. At a rational exceptional sum one
may instead specialize and take the gcd. More general exceptional
fibers can be treated by real algebraic decomposition. The strict
discriminant test removes equal ratios. To split a closed family
at all meetings, include pairs involving either endpoint. This
calculation is used in Example~\ref{ex:rectangular-quartic-core}.

\subsection{Uniform symbolic output for arbitrary coefficients}
\label{subsec:uniform-symbolic-boundary}

Write
\[
 P_{\mathbf c}(w)=w^d+\sum_{j=0}^{d-1}(c_j+i\widetilde c_j)w^j,
 \qquad
 \mathbf c=(c_0,\widetilde c_0,\ldots,c_{d-1},\widetilde c_{d-1})
                                                        \in\R^{2d}.
\]

\begin{theorem}[Uniform effective coefficient formulas]
\label{thm:uniform-effective-boundary}
Given $d\ge1$, a terminating algorithm constructs quantifier-free
formulas $\mathsf K_d(\mathbf c,x,y)$ and
$\mathsf B_d(\mathbf c,x,y)$, with rational polynomial coefficients,
such that for every $\mathbf c\in\R^{2d}$,
\[
 \mathsf K_d(\mathbf c,x,y)\ \Longleftrightarrow\
                   x+iy\in\Sh_{P_{\mathbf c}},\qquad
 \mathsf B_d(\mathbf c,x,y)\ \Longleftrightarrow\
                   x+iy\in\partial\Sh_{P_{\mathbf c}}.
\]
Specialization gives an exact boundary formula even at
transcendental coefficient values.
\end{theorem}
\begin{proof}
Construct the family of candidate graphs and distinguished sets by
real polynomial formulas, taking closure \emph{fiberwise} in
$\mathbf c$. One can use the unreduced ordinary saddle equations
with all nonvanishing conditions retained, or first partition by
root multiplicities and use the reduced equations. Both are effective
real-algebraic constructions.

The compatible ambient trivialization used in the proof of
semialgebraicity in \cite{HS3}, based on Hardt's theorem
\cite{Hardt}, partitions coefficient space into finitely many
connected semialgebraic pieces $A_i$. Over each piece there is a
semialgebraic homeomorphism
\[
 H_i:A_i\times\C\longrightarrow A_i\times\C
\]
preserving the coefficient coordinate and identifying the candidate
graph and distinguished set of a sample fiber with those of every
fiber. Choose algebraic sample coefficients $\mathbf c_i\in A_i$
and normalize the trivialization so that
$H_i(\mathbf c_i,z)=(\mathbf c_i,z)$. Such normalization is obtained
by composing with the inverse of its sample-fiber map. All this data
can be computed over the real algebraic numbers. For
clarity, no complexity theorem for computing a trivialization is
needed here: one may enumerate finite semialgebraic descriptions
of the pieces, algebraic sample points, and graphs of candidate
homeomorphisms. Partition, semialgebraic connectedness, compatibility, sample-fiber
normalization, bijectivity, and continuity in both directions are
decidable by real-algebraic methods. Continuity has its usual first-order $\varepsilon$--$\delta$
formulation. Compatible semialgebraic triviality over the real
algebraic field guarantees that an accepted finite description exists.
Its extension to the real field satisfies the same conditions.
This enumeration therefore terminates.

Transport a finite graph decomposition from the sample fiber.
Whole-face and whole-edge membership, together with Hausdorff
continuity of the core, imply that every transported cell label is
constant on the connected piece $A_i$. We recall the argument to
specify exactly what information the trivialization must preserve.
At a face point a small disk avoids the graph, also for nearby
parameters after transport. Upper Hausdorff continuity makes
exclusion open. If the face is included, lower Hausdorff continuity
supplies a nearby core point in that disk, and whole-face membership
makes inclusion open. Thus its label is locally constant. An edge
adjacent to an included face is forced. When both sides are excluded,
a small graph neighborhood contains core points only on that edge;
the same two Hausdorff-continuity arguments make its label locally
constant. A remaining vertex is treated by an isolated local
neighborhood. This is precisely the continuation argument of
\cite{HS3}; it needs no knowledge of a core formula in advance.

For each of the finitely many algebraic sample polynomials, the
algorithm already proved computes its core. Transport this finite
semialgebraic set by $H_i$ and take the union over $i$. Quantifier
elimination gives a formula for the entire coefficient--core family.
Replace any auxiliary algebraic constants by their defining and
isolating conditions and eliminate them as well; the resulting
formula $\mathsf K_d$ has rational coefficients.

The boundary must be taken in each spatial fiber, not in the total
coefficient--space product. Since each core is closed, its formula is
\begin{equation}\label{eq:effective-fiber-boundary}
 \begin{split}
 \mathsf B_d(\mathbf c,x,y)\ \Longleftrightarrow\quad&
 \mathsf K_d(\mathbf c,x,y)\ \wedge\\
 &\forall r>0\ \exists u,v:\
 (u-x)^2+(v-y)^2<r^2\ \wedge\
                  \neg\mathsf K_d(\mathbf c,u,v).
 \end{split}
\end{equation}
A final quantifier elimination gives the required quantifier-free
$\mathsf B_d$. Every construction has finitely many stages with the
termination proofs just given.
\end{proof}

\begin{remark}[Exact coefficients versus numerical approximations]
The direct algorithm takes finite algebraic encodings. The uniform
formula can be specialized formally at arbitrary coefficients.
Evaluating its sign conditions at specified coefficients and spatial
coordinates requires their exact polynomial signs, supplied for
instance by an exact-real sign oracle. Finite-precision approximations
alone leave exact degeneracies undecided.
\end{remark}

\section{Exhaustive local selection and envelopes}
\label{sec:exhaustive-envelopes}

The finite graph treats every degeneracy, but it is useful to have
local formulas that exhibit the moving-support mechanism directly.
We give one for any compact family of simple selected saddles,
allowing more than two branches, higher stationary orders, and even
an infinite support fiber. The nondegenerate-fold formulas of
Section~\ref{sec:boundary} are its analytic special case.

\subsection{Localizing all supporting ratios}

\begin{lemma}[Exhaustion of the supporting fiber]
\label{lem:exhaust-support-fiber}
Let $b\in\Sh_P\setminus\mathscr D_P$. If an open subset
$J\subset(0,d)$ contains the whole compact fiber $\Fib_P(b)$,
then some neighborhood $U$ of $b$ meets no fixed-ratio support at
any ratio in $(0,d)\setminus J$.
\end{lemma}
\begin{proof}
Otherwise choose $z_n\to b$ and support ratios $\alpha_n\notin J$.
After taking a subsequence, the ratios have a limit in $[0,d]$.
The endpoint support limits exclude $0,d$. Closedness of support
incidence puts the interior limit in $\Fib_P(b)$, whereas the
complement of $J$ is relatively closed. This is a contradiction.
\end{proof}

\begin{theorem}[Strict-dominance formula for the entire local core]
\label{thm:strict-dominance-boundary}
Let $b\in\Sh_P\setminus\mathscr D_P$, and suppose that all
connecting saddles are simple at every ratio in $\Fib_P(b)$.
There exist a neighborhood $U$ of $b$, finitely many compact ratio
intervals $I_\nu\Subset(0,d)$, and simple ordinary saddle branches
with real critical heights $\psi_{\nu1},\ldots,\psi_{\nu k_\nu}$
such that
\begin{equation}\label{eq:exhaustive-simple-maxima}
 \Blev_P(z,\alpha)=\max_{1\le j\le k_\nu}
       \psi_{\nu j}(z,\alpha)
 \quad ((z,\alpha)\in U\times I_\nu).
\end{equation}
The interiors of the intervals cover $\Fib_P(b)$, and no other
ratio contributes in $U$. The intervals need not be disjoint.
Set
\begin{equation}\label{eq:strict-dominance-margins}
 M_{\nu j}(z)=
 \min_{\alpha\in I_\nu}\ \min_{k\ne j}
       \bigl(\psi_{\nu j}(z,\alpha)-\psi_{\nu k}(z,\alpha)\bigr).
\end{equation}
Then the exact local exterior is the open set
\begin{equation}\label{eq:strict-dominance-exterior}
 \boxed{\displaystyle
 U\setminus\Sh_P=
 \bigcap_\nu\ \bigcup_{j=1}^{k_\nu}
       \{z\in U:M_{\nu j}(z)>0\}.}
\end{equation}
In particular, $b$ is on the full core boundary if and only if these
strict-dominance conditions have simultaneous solutions arbitrarily
close to $b$. The hypothesis concerns selected saddles only;
collisions of other saddles are irrelevant to the formula.
\end{theorem}
\begin{proof}
At each ratio in $\Fib_P(b)$,
Proposition~\ref{prop:simple-selection} gives the required local
maximum over the simple connecting branches. Compactness supplies
finitely many smaller closed intervals whose interiors cover the
fiber. Intersect their spatial neighborhoods and apply
Lemma~\ref{lem:exhaust-support-fiber} to exclude all other ratios.
The intervals can be taken with centers in the support fiber, so
$k_\nu\ge2$.

At a fixed $(z,\alpha)$ in one chart, the potential is harmonic
near $z$ if the maximizing index is unique. If two different
indices attain the maximum, their spatial gradients are distinct.
Harmonicity would make the nonnegative harmonic difference between
the maximum and each touching branch vanish identically, which is
impossible. Thus a support point occurs exactly at a nonunique
maximum.

If no support occurs at $z$ for any $\alpha\in I_\nu$, the unique
maximizing index is locally constant in $\alpha$ and therefore
constant on the connected interval. Compactness makes its smallest
gap from every other branch strictly positive. This is precisely
$M_{\nu j}(z)>0$ for that index. Conversely, a positive margin
excludes every support in the interval. Intersecting these conditions
over the exhausted cover proves \eqref{eq:strict-dominance-exterior}.
The margins are continuous by compact minimization, so this also
describes the local open complement.
\end{proof}

This theorem includes simple multi-height junctions and stationary
families; it does not presuppose that $\Fib_P(b)$ is finite.
At selected collisions use the global graph rule instead. In
particular, the boundary characterization does not depend on an
unproved assertion that all boundary points are two-saddle folds.

\subsection{Two branches: exact envelopes and higher stationary orders}

On a two-saddle chart with a compact ratio interval $I$, write
$g=\psi_1-\psi_2$ and
\[
 m_I(z)=\min_{\alpha\in I}g(z,\alpha),\qquad
 M_I(z)=\max_{\alpha\in I}g(z,\alpha).
\]
The projected support contributed by this interval is exactly
\begin{equation}\label{eq:two-branch-minmax}
 \{z:m_I(z)\le0\le M_I(z)\}.
\end{equation}
Indeed, $g(z,\alpha)$ has a zero in the connected interval if and
only if its minimum and maximum straddle zero. The two strict
alternatives $m_I>0$ and $M_I<0$ are its local exterior, not
necessarily the exterior of the \emph{full} core.

\begin{proposition}[Stationary order and projection]
\label{prop:all-stationary-orders}
Suppose $g(b,\alpha_*)=0$ at an interior ratio and
\[
 g(b,\alpha_*+t)=c t^q+O(t^{q+1}),\qquad c\ne0.
\]
If $q$ is odd, the projected support contains a neighborhood of $b$;
in particular $b\notin\partial\Sh_P$. If $q$ is even, interchange
labels to make $c>0$ and take a sufficiently small interval $I$
about $\alpha_*$. Near $b$ the projected support is exactly
\begin{equation}\label{eq:higher-even-envelope}
 \left\{z:\min_{\alpha\in I}g(z,\alpha)\le0\right\}.
\end{equation}
For $q=2$ the minimum is attained at a unique analytic ratio
$\beta(z)$ and equals the analytic function $H(z)=g(z,\beta(z))$.
For $q\ge4$ the minimum formula remains exact, but an analytic
minimizer or a nondegenerate fold is not asserted.
\end{proposition}
\begin{proof}
For odd $q$, the values at two sufficiently close fixed ratios on
opposite sides of $\alpha_*$ have opposite signs. These strict
signs persist for all nearby observation points, and the
intermediate-value theorem fills a neighborhood. For even $q$
with $c>0$, both endpoint values are positive and remain so nearby.
Formula~\eqref{eq:two-branch-minmax} reduces to
\eqref{eq:higher-even-envelope}. When $q=2$, strict positivity of
$g_{\alpha\alpha}$ and the implicit-function theorem give the
unique minimizing ratio and its analyticity.
\end{proof}

If $g(b,\alpha)$ is identically zero on a ratio interval, there is
no finite stationary order at that point. The min--max formula and
Theorem~\ref{thm:strict-dominance-boundary} still apply. A genuinely
stationary sheet, locally of the form $\Gamma\times I$, has
rank-one spatial projection; the reflection and filament results of
\cite{HS3} describe the exposed curve pieces of this kind.

Finally, on a regular switching sheet the critical-point equations
for projection to $z$ are
\begin{equation}\label{eq:full-envelope-equations}
 g=0,\qquad g_\alpha=0.
\end{equation}
They are \emph{not} the critical-point equation $F_{P,\alpha}'=0$.
Using \eqref{eq:critical-phase-derivatives}, they become
\[
 |w_1-z|=|w_2-z|,\qquad |P(w_1)|=|P(w_2)|,
\]
and the saddle equations give equality of $|P'|$ as well.
Conversely those two modulus equalities for $P,P'$ imply
\eqref{eq:full-envelope-equations}. Thus
\eqref{eq:explicit-secant-ratio}--\eqref{eq:explicit-balanced-system}
are the algebraic envelope equations. Contour selection identifies
the actual tie sheet, while the strict-dominance formula or the
edge table decides whether its projected envelope is exposed.

\subsection{A critical point in the interior of the core}
A single selected tie transverse to the ratio direction can put a
distinguished observation point in the interior.

\begin{theorem}[Quartics with an interior critical point]
\label{thm:interior-critical-quartics}
There is a nonempty open set of monic quartics with simple roots in
strictly convex position and simple critical points for which one critical
point lies in $\operatorname{int}\Sh_P$. In particular, for all
sufficiently small real $\varepsilon>0$, the quartic
\[
 P_\varepsilon(w)=w^3(w-1)+\varepsilon(1+i)(w-\tfrac34)^2(w-\tfrac12)
\]
has this property with critical point $b=3/4$.
\end{theorem}
\begin{proof}
At $(P_0,b)$ the reduced saddle equation is
\[
 (4-\alpha)w^2+(\alpha-6)w+9/4=0 .
\]
Its discriminant is $\alpha(\alpha-3)$. For $0<\alpha<3$ the only
ordinary saddles are a simple conjugate pair $w_+,w_-$, with
$\Imm w_+>0$. The connecting set is nonempty and invariant under
conjugation, so it contains both. Near $(P_0,b,3/2)$ the barrier is
the maximum of the two continued heights by
Proposition~\ref{prop:simple-selection}.

At the fixed observation $b$ let $g(\varepsilon,\alpha)=\psi_+-\psi_-$
be their difference. Then $g(0,\alpha)=0$. Put $u=1/w_+$, so
$\Ree u=2(6-\alpha)/9$ and $u(3/2)=1-i/3$. At either saddle
$P_0(w)=4w^2(w-b)^2/\alpha$. When a critical height is differentiated,
stationarity eliminates the term containing $\partial_\varepsilon w_\pm$. Hence
\[
 g_\varepsilon(0,\alpha)
  =-\frac{\alpha}{2}\Imm(u-u^2/2)
  =-\frac{\alpha}{2}\Imm u\,(1-\Ree u).
\]
This function vanishes at $3/2$ with derivative $1/18$. The quotient
$g(\varepsilon,\alpha)/\varepsilon$ extends real-analytically to
$\varepsilon=0$, with value $g_\varepsilon(0,\alpha)$. The implicit
function theorem gives a tie at $\alpha_\varepsilon\to3/2$, with
$g_\alpha(\varepsilon,\alpha_\varepsilon)\ne0$ for all sufficiently
small $\varepsilon>0$. At each such $\varepsilon$ the tie equation
can therefore also be solved for the ratio as the coefficients and
the observation point vary. Thus for every nearby polynomial $Q$ and
every $z$ in a fixed disk about $b$ the two heights tie at a ratio
$\alpha(Q,z)$. Their spatial gradients are distinct by
\eqref{eq:switching-derivatives}, so \eqref{eq:local-jump-density}
puts $z$ in $\FixSh_{\alpha(Q,z),Q}$. The disk lies in $\Sh_Q$.

Finally,
\[
 P_\varepsilon'(w)=(w-b)
     \bigl(4w^2+\varepsilon(1+i)(3w-7/4)\bigr),
\]
so all three critical points are simple for small positive
$\varepsilon$. One root of $P_\varepsilon$ is $1+O(\varepsilon)$.
After division by $\varepsilon^{1/3}$ the other three tend to the
three cube roots of $-9(1+i)/32$, with arguments $-\pi/4$, $5\pi/12$
and $13\pi/12$. These three roots attain, respectively, the unique
minimum imaginary part, maximum imaginary part and minimum real part.
The fourth attains the maximum real part. All four are therefore
vertices of their convex hull. These strict inequalities and simplicity
persist under perturbation, and the critical point continuing $b$
stays in the disk just obtained.
\end{proof}

\section{Cubic containment and two exact quartic boundaries}
\label{rev:caustic-rigidity}
The closure in \eqref{eq:essential-caustic-intro} has a natural
parametrization on the Riemann sphere. We first establish that
parametrization, then use a reflection identity to prove caustic
containment in degree three.

\subsection{The compactified essential caustic}
\label{nb:subsec:compactification}

On the Riemann sphere introduce the rational functions
\begin{equation}\label{nb:eq:rational-caustic}
 \mathfrak a_P(w):=\frac1{h'(w)},\qquad
 \mathfrak c_P(w):=w-\frac{h(w)}{h'(w)}.
\end{equation}
The second expression has a removable value at every pole of $h$
and at infinity. The following proposition identifies the endpoint
completion of the ordinary caustic.

\begin{proposition}[Endpoint completion without discriminant artifacts]
\label{nb:prop:compact-caustic}
The essential caustic is compact and semialgebraic and satisfies
\begin{equation}\label{nb:eq:essential-caustic}
 \mathcal E_P=\mathfrak c_P\bigl(\mathfrak a_P^{-1}([0,d])\bigr),
\end{equation}
where the inverse image is taken on the Riemann sphere. Equivalently,
\begin{equation}\label{nb:eq:closure-caustic}
 \mathcal E_P=
 \overline{\left\{\mathfrak c_P(w):P(w)P'(w)\ne0,
                         \ \mathfrak a_P(w)\in(0,d)\right\}}.
\end{equation}
It contains every root, every critical point, and the centroid:
\begin{equation}\label{nb:eq:exceptional-in-caustic}
 \mathscr D_P=Z(P)\cup Z(P')\cup\{\centroid_P\}
       \subseteq\mathcal E_P.
\end{equation}
Consequently the global boundary alternatives can be written as
\begin{equation}\label{nb:eq:boundary-union}
 \partial\Sh_P\subseteq
 \mathcal E_P\cup\overline{\mathscr G_P^{\mathrm{bal}}},
 \qquad
 \partial\AllSh_P=\partial\Sh_P\cup T_P.
\end{equation}
The balanced candidate set $\mathscr G_P^{\mathrm{bal}}$ was defined
in Section~\ref{subsec:switching-definitions}.
\end{proposition}
\begin{proof}
The rational function $\mathfrak a_P$ is nonconstant. Otherwise $h'$ would be
constant and $h$ affine, whereas the reduced $h$ has a simple zero at
each distinct root of $P$.

At a root $b$ of multiplicity $r<d$, writing $v=w-b$ gives
\[
 h(b+v)=v/r+O(v^2),\qquad \mathfrak a_P(b)=r,\qquad \mathfrak c_P(b)=b.
\]
If $b$ is a non-root zero of $P'$ of multiplicity $r_c$, then for some
$A\ne0$,
\begin{align}
 h(b+v)&=Av^{-r_c}(1+O(v)),\notag\\
 \mathfrak a_P(b+v)&=-\frac{v^{r_c+1}}{r_c A}(1+O(v)),\label{nb:eq:critical-germ}\\
 \mathfrak c_P(b+v)&=b+\frac{r_c+1}{r_c}v+O(v^2).\notag
\end{align}
Thus $\mathfrak a_P(b)=0$ and $\mathfrak c_P(b)=b$ at that pole. At infinity,
\[
 h(w)=\frac{w-\centroid_P}{d}+O(w^{-1}),\quad
 \mathfrak a_P(\infty)=d,\quad \mathfrak c_P(\infty)=\centroid_P.
\]
Every possible pole of $\mathfrak c_P$ not removed by these computations is a
zero of $h'$, at which $\mathfrak a_P=\infty$. Such a point is absent from
$\mathfrak a_P^{-1}([0,d])$. Hence $\mathfrak c_P$ is finite and continuous on that
compact set. This proves compactness and
\eqref{nb:eq:exceptional-in-caustic}. Rational equations, real
inequalities, and projection prove semialgebraicity.

Every point of $\mathfrak a_P^{-1}([0,d])$ is a limit of points with
$\mathfrak a_P(w)\in(0,d)$ avoiding the finitely many zeros and poles of $h$.
Indeed, the local form of a nonconstant rational map supplies inverse
branches, possibly ramified, for real parameter values approaching
its value from inside the interval. Continuity of $\mathfrak c_P$ then gives
\eqref{nb:eq:closure-caustic}. Finally apply
Propositions~\ref{prop:boundary-alternative} and~\ref{prop:complete-limits}.
\end{proof}

Formula~\eqref{nb:eq:closure-caustic} describes the endpoint values
intrinsically, including when an unreduced polynomial equation drops
degree or has a fixed factor.

\subsection{Balanced pairs and reflection}
\label{nb:subsec:reflection}

The equal-modulus conditions for a balanced pair impose a
fourth-degree divisibility relation. In low degree this relation
forces reflection symmetry.

\begin{theorem}[The reflection identity]
\label{nb:thm:reflection-defect}
Suppose two distinct ordinary saddles $w_1,w_2$ have the same image
$b$ at a real ratio $0<\alpha<d$ and satisfy
\[
 |P(w_1)|=|P(w_2)|,\qquad |P'(w_1)|=|P'(w_2)|.
\]
Let $L$ be their perpendicular bisector. Then $b\in L$. Choose an
affine coordinate $u$ in which $b=0$ and $L=\R$, and normalize the
transformed polynomial $\widetilde P$ to be monic. The saddle coordinates are
$u_1=u$ and $u_2=\overline u$, with $u\notin\R$. Put
$\widetilde P^\#(v)=\overline{\widetilde P(\overline v)}$. There is a number $\lambda_{\mathrm r}$ with
$|\lambda_{\mathrm r}|=1$ such that either
\begin{equation}\label{nb:eq:reflection-identity}
 \widetilde P=\lambda_{\mathrm r} \widetilde P^\#,
\end{equation}
or the nonzero polynomial $\widetilde P-\lambda_{\mathrm r} \widetilde P^\#$ is divisible by
\begin{equation}\label{nb:eq:hermite-divisor}
 (v-u)^2(v-\overline u)^2.
\end{equation}
In particular, if $d\le3$, the root multiset of $P$ is invariant under
reflection in $L$.
\end{theorem}
\begin{proof}
The saddle equations and the two modulus equalities give
\[
 |w_1-b|=\alpha\frac{|P(w_1)|}{|P'(w_1)|}
        =\alpha\frac{|P(w_2)|}{|P'(w_2)|}=|w_2-b|.
\]
Thus $b\in L$, and reflection in $L$ interchanges the two saddles.
In the chosen coordinate the equations read
\[
 u \widetilde P'(u)=\alpha \widetilde P(u),\qquad
 \overline u\,\widetilde P'(\overline u)=\alpha \widetilde P(\overline u).
\]
Set $\lambda_{\mathrm r}=\widetilde P(u)/\overline{\widetilde P(\overline u)}$. The values are nonzero
and have equal modulus, so $|\lambda_{\mathrm r}|=1$. The reflected equation gives
$u(\widetilde P^\#)'(u)=\alpha \widetilde P^\#(u)$. Hence the polynomial
$\mathcal R=\widetilde P-\lambda_{\mathrm r} \widetilde P^\#$ satisfies $\mathcal R(u)=\mathcal R'(u)=0$, where division by $u$
is legitimate because the saddle is ordinary. Moreover
\[
 \mathcal R^\#=-\overline\lambda_{\mathrm r}\,\mathcal R.
\]
Consequently $\mathcal R(\overline u)=\mathcal R'(\overline u)=0$ as well. The two
points are distinct, proving the divisibility alternative. A nonzero
polynomial of degree at most three cannot have these four zeros
counted with multiplicity. Identity~\eqref{nb:eq:reflection-identity}
then gives reflection invariance of the root multiset. For the monic
normalization it also forces $\lambda_{\mathrm r}=1$.
\end{proof}

\begin{corollary}[The quartic reflection defect]
\label{nb:cor:quartic-defect}
For a monic quartic in the coordinates of
Theorem~\ref{nb:thm:reflection-defect}, a balanced pair which does not
come from reflection symmetry satisfies the exact identity
\begin{equation}\label{nb:eq:quartic-defect}
 \widetilde P(v)-\lambda_{\mathrm r} \widetilde P^\#(v)
   =(1-\lambda_{\mathrm r})\bigl(v^2-2\Ree(u)v+|u|^2\bigr)^2,
 \qquad \lambda_{\mathrm r}\ne1.
\end{equation}
Thus a non-reflection balanced pair first becomes possible in degree
four, and its failure of reflection is a square of a real quadratic.
\end{corollary}
\begin{proof}
Divisibility and comparison of leading coefficients give the formula.
If $\lambda_{\mathrm r}=1$, the difference has degree at most three, so it must
vanish, contrary to the assumed absence of reflection symmetry.
\end{proof}

\begin{proposition}[The envelope of the perpendicular bisectors]
\label{prop:bisector-envelope}
Along a differentiable family of distinct simple ordinary balanced
saddles, the velocity of their common observation point is parallel
to their perpendicular bisector. Fix $c=c_x+ic_y$ and suppose the
bisectors in a direction chart have equations
\[
          y-c_y+q(x-c_x)=H(q).
\]
Then the observation point on a differentiable balanced branch is
\begin{equation}\label{eq:bisector-dual-image}
        x=c_x+H'(q),\qquad y=c_y+H(q)-qH'(q).
\end{equation}
In particular, if the admissible offsets are simple real roots
$H(q)$ of an offset polynomial $R(q,H)$, substitute
$H'=-R_q/R_H$. When the substituted polynomial has generic degree
at least two in $q$, the corresponding projected arcs lie in
\[
   \operatorname{Disc}_q R\bigl(q,y-c_y+q(x-c_x)\bigr)=0.
\]
The rational parametrization on the offset curve retains its real
root and admissibility conditions. Spatial exposure still requires
the face labels. Fixed bisector directions and singular offsets
can be treated in the original balanced equations.
\end{proposition}
\begin{proof}
Write $b$ for the observation point, $w_1,w_2$ for its saddles
and $r=|w_1-b|=|w_2-b|$. Their critical heights agree. On
differentiation the saddle derivatives drop out by stationarity,
and the ratio derivative multiplies $\log(r/r)=0$. Hence
\[
 0=\Ree\left[\alpha\left(\frac1{w_1-b}-\frac1{w_2-b}\right)b'\right]
  =\frac{\alpha}{r^2}\Ree\bigl(\overline{w_1-w_2}\,b'\bigr).
\]
Thus $y'+qx'=0$ along the moving line. Differentiating its equation
gives $x-c_x=H'$, proving \eqref{eq:bisector-dual-image}.
For a fixed point of the envelope both the substituted polynomial
and its $q$ derivative vanish at the corresponding direction.
\end{proof}

Example~\ref{ex:asymmetric-envelope} uses this envelope to compute
which portions of a quartic balance curve are exposed.

\subsection{Continuity on the simple-root locus}
\label{nb:subsec:stability}

The passage from asymmetric to symmetric cubics uses continuity of
both the core and the essential caustic.

\begin{proposition}[Stability on the simple-root, simple-critical locus]
\label{nb:prop:caustic-continuity}
Fix $d\ge2$. On the coefficient locus where both $P$ and $P'$ have
only simple roots, the compact set $\mathcal E_P$ depends continuously
on $P$ in Hausdorff distance.
\end{proposition}
\begin{proof}
Let $P_n\to P$ in this locus. For upper convergence, write a point
of $\mathcal E_{P_n}$ as $\mathfrak c_{P_n}(w_n)$ with
$\mathfrak a_{P_n}(w_n)\in[0,d]$, and pass to a subsequence on which
$w_n\to w$ on the sphere and $\mathfrak a_{P_n}(w_n)\to\alpha$.

If $w$ is finite and $P'(w)\ne0$, then $h_{P_n}$ and its derivatives
converge locally. A zero of $h_P'$ is impossible as a limit with
bounded $\mathfrak a_{P_n}$, so the two rational expressions converge to
$\mathfrak a_P(w)$ and $\mathfrak c_P(w)$.

If $w$ is a critical point, simplicity gives a unique nearby critical
point $b_n$ and a uniform Laurent expansion
\[
 h_{P_n}(b_n+v)=A_n/v+B_n+O(v),\qquad A_n\to A\ne0.
\]
It follows that
\[
 \mathfrak c_{P_n}(b_n+v)=b_n+2v+O(v^2),\qquad
 \mathfrak a_{P_n}(b_n+v)=O(v^2)
\]
uniformly. Thus the image tends to $w=\mathfrak c_P(w)\in\mathcal E_P$.
Finally, for $w_n\to\infty$, the uniform expansion
\[
 h_{P_n}(w)=\frac{w-\centroid_{P_n}}d+O(w^{-1}),\qquad
 \mathfrak c_{P_n}(w)=\centroid_{P_n}+O(w^{-1})
\]
gives the centroid limit. These arguments also prove local uniform
boundedness of all the images and hence upper Hausdorff convergence.

For lower convergence, first take an ordinary point $w$ with
$\mathfrak a_P(w)=\alpha\in(0,d)$. The nonconstant holomorphic function
$h_P'-1/\alpha$ has an isolated zero there. Rouch\'e's theorem supplies
zeros $w_n\to w$ of $h_{P_n}'-1/\alpha$, avoiding roots and poles.
Their images converge to $\mathfrak c_P(w)$. Such images are dense in
$\mathcal E_P$ by Proposition~\ref{nb:prop:compact-caustic}; compactness
then gives lower Hausdorff convergence for the whole set.
\end{proof}

\subsection{Caustic containment for cubics}
\label{nb:subsec:cubic}

\begin{lemma}[Approximating boundary points]
\label{nb:lem:lower-boundary}
If nonempty compact plane sets $K_n$ converge to $K$ in Hausdorff
distance, then $\dist(b,\partial K_n)\to0$ for each $b\in\partial K$.
\end{lemma}
\begin{proof}
Given a small disk about $b$, choose in it a point $q\notin K$.
Its distance from the closed set $K$ is positive, so $q\notin K_n$
for large $n$. There are points $p_n\in K_n$ tending to $b$. For
large $n$ the segment from $p_n$ to $q$ stays in the disk and meets
$\partial K_n$. The disk radius is arbitrary.
\end{proof}

\begin{lemma}[The collinear core is contained in the caustic]
\label{nb:lem:real-caustic}
If $P$ has at least two distinct collinear roots, then
$\Sh_P=\AllSh_P\subseteq\mathcal E_P$.
\end{lemma}
\begin{proof}
By affine covariance assume the roots $b_j$ are real, of
multiplicities $r_j$. For real $w$ away from them put
\[
 S_1(w)=\sum_j\frac{r_j}{w-b_j},\qquad
 S_2(w)=\sum_j\frac{r_j}{(w-b_j)^2}.
\]
Where $S_1\ne0$, direct substitution gives
\begin{equation}\label{nb:eq:real-caustic}
 \mathfrak a_P(w)=\frac{S_1(w)^2}{S_2(w)},\qquad
 \mathfrak c_P(w)=w-\frac{S_1(w)}{S_2(w)}
       =\frac{\displaystyle\sum_j r_jb_j/(w-b_j)^2}
                    {\displaystyle\sum_j r_j/(w-b_j)^2}.
\end{equation}
These formulas extend through the zeros of $S_1$ and through the
roots, with $\mathfrak c_P(b_j)=b_j$. Weighted Cauchy--Schwarz gives
$0\le \mathfrak a_P(w)<d$ away from the roots: equality in its upper bound
would force all the distinct $b_j$ to coincide. At a root the ratio
is $r_j<d$. Thus the continuous function $\mathfrak c_P$ on the interval
between the extreme roots has image in $\mathcal E_P$ and takes both
extreme values. It covers that interval. Proposition~\ref{prop:core-geometry}
identifies the interval with both shadows.
\end{proof}

\begin{theorem}[Every cubic core boundary lies on its essential caustic]
\label{nb:thm:cubic}
Let $P$ be cubic with at least two distinct roots. Then
\begin{equation}\label{nb:eq:cubic-containment}
                  \partial\Sh_P\subseteq\mathcal E_P.
\end{equation}
If its root triangle has no reflection axis, there are no ordinary
balanced pairs. The full boundary satisfies
\[
 \partial\AllSh_P\subseteq\mathcal E_P\cup T_P.
\]
\end{theorem}
\begin{proof}
First suppose the root multiset has no reflection symmetry.
Theorem~\ref{nb:thm:reflection-defect} excludes every ordinary
balanced pair. Equation~\eqref{nb:eq:boundary-union} proves
\eqref{nb:eq:cubic-containment}.

Next suppose $P$ and $P'$ both have simple roots, allowing reflection
symmetry. Approximate $P$ by monic cubics $P_n$ with nonsymmetric
root triangles. The cores converge by
Proposition~\ref{prop:complete-limits}. For $b\in\partial\Sh_P$,
Lemma~\ref{nb:lem:lower-boundary} supplies
$b_n\in\partial\Sh_{P_n}$ with $b_n\to b$. The first case gives
$b_n\in\mathcal E_{P_n}$, and
Proposition~\ref{nb:prop:caustic-continuity} implies
$b\in\mathcal E_P$.

If $P$ has a repeated root but at least two distinct roots, its roots
are collinear, and Lemma~\ref{nb:lem:real-caustic} applies. The only
remaining case has $P$ square-free and $P'$ with a double root. Up
to affine change and nonzero scalar multiplication it is $w^3-1$.
Here
\begin{equation}\label{nb:eq:equilateral-caustic}
 \mathfrak a_P(w)=\frac{3w^3}{w^3+2},\qquad
 \mathfrak c_P(w)=\frac{3w}{w^3+2}.
\end{equation}
For $0<\alpha<3$, its preimages have the form $w=t\omega^j$ with
$t>0$ and $\omega^3=1$. The radial image is
$3t/(t^3+2)$, whose range is $(0,1]$. The compactified caustic is
therefore exactly the three closed spokes from the centroid to the
roots. Proposition~\ref{prop:core-geometry} identifies these spokes
with the core, proving the assertion also in this case. Finally use
Proposition~\ref{prop:complete-limits} for the full boundary.
\end{proof}

\subsection{A complete boundary with a filament}
\label{subsec:rectangular-quartic-core}

\begin{corollary}[Balanced pairs for rectangular quartics]
\label{cor:rectangular-quartic-balance}
For $P(w)=w^4+aw^2+b$ with $a>0$ and $4b>a^2$, every ordinary
balanced pair has its common image on the real or imaginary axis.
\end{corollary}
\begin{proof}
Let $L$ be the perpendicular bisector of the pair. In a coordinate
taking $L$ to the real line, Theorem~\ref{nb:thm:reflection-defect}
gives a real linear combination of the real and imaginary coefficient
polynomials with double zeros at the two conjugate saddles. An
identically zero combination makes $L$ a reflection axis of the
nonsquare root rectangle. If $L$ passes through the center, choose
that center as origin. A nonzero combination is even, so the two
double zeros must be antipodal. Their common image is then zero by
oddness of $w-\alpha P/P'$.

For a line missing the center, write $w=e^{i\phi}(v+i\delta)$,
$S=\delta^2>0$. The monic transformed polynomial is
$(v+i\delta)^4+c(v+i\delta)^2+e$, where
$c=C+iD=ae^{-2i\phi}$ and $e=(b/a^2)c^2$. Its imaginary coefficient
polynomial $I$ is cubic since $\delta\ne0$. The combination with
two double zeros is therefore $R+kI$, made monic, where $R$ is the
real coefficient polynomial and $k\in\R$. Its cubic coefficient
forces $R+kI=(v^2+2k\delta v+q)^2$. Comparing the other coefficients gives
\[
 D=4kS,\qquad q=(C-6S)/2,\qquad
 \Ree e+k\Imm e=a^2/4-2CS+8S^2 .
\]
The quadratic has nonreal zeros, so $q>k^2S$ and $C>6S$. The last
right-hand side is less than $a^2/4$, whereas its left-hand side is
$(b/a^2)(C^2-D^2+CD^2/(2S))\ge b$. This contradicts $4b>a^2$.
\end{proof}

\begin{example}[Two lobes joined by a filament]
\label{ex:rectangular-quartic-core}
Take $P(w)=w^4+w^2+1$. Write
$F(z^2,t)=\operatorname{Disc}_w((w-z)P'(w)-tP(w))$ up to a constant,
normalizing the coefficient of $Z^3$ in $F(Z,t)$ to $128$.
Let $T$ be the unique root in $(0,4)$ of
$367t^3-1500t^2+300t-128$, and let $h>0$ satisfy
\[
 269378h^6-51861h^4+96000h^2-4096=0 .
\]
For each $0<t<T$, let $Z(t)$ be the unique root of $F(\cdot,t)$
in the upper half-plane. The whole boundary is the closure of the
principal arc $\sqrt{Z(t)}$ and its three reflections in the axes,
together with $i[-h,h]$. Here $h=0.2084624\ldots$.
\end{example}
\begin{figure}[!htb]
\centering
\includegraphics[width=.64\linewidth]{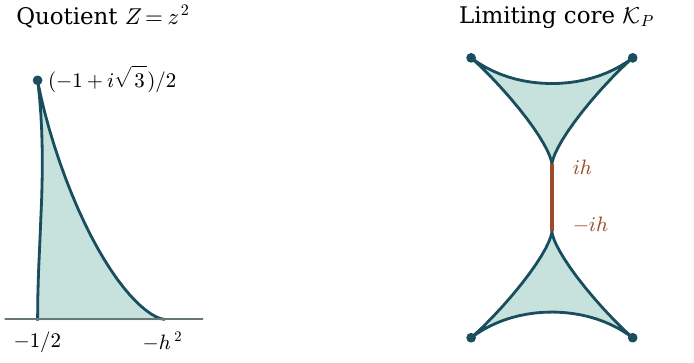}
\caption{For $P(w)=w^4+w^2+1$, the square of a root selects the shaded quotient face.
The lifted open chord lies inside the planar body. The axial gap
$i[-h,h]$ is a boundary filament.}
\label{fig:rectangular-quartic-core}
\end{figure}
\begin{proof}
Set $c(t)=367t^3-1500t^2+300t-128$. Direct discriminants give
\[
 \operatorname{Disc}_Z F=3t(3t+4)^2c(t)^3,\qquad
 F(Z,0)=32Z(2Z+1)^2,\qquad F(Z,1)=(128Z+507)(Z^2+Z+1).
\]
The discriminant gives one upper root on $(0,T)$ and none on $(T,4)$.
It starts at $-1/2$. At $T$ the linear subresultant of $F,F_Z$ has
nonzero leading coefficient. Eliminating $t$ against $c(t)=0$ gives
the displayed polynomial in $h^2=-Z$, with a unique real root
in $(1/25,1/20)$.

Form $A,B$ by \eqref{eq:unordered-ratio-remainder} with $D=F$.
For the two coefficients $X,Y$ of the linear subresultant of $B,A$
in $Z$, $\operatorname{Res}_p(X,Y)$ factors into $s-2$, $23s+16$ and
a degree-$20$ irreducible factor, up to scalar. Isolating every
possible sum in $[0,8]$ and its product gives
\[
 \begin{array}{c|cccc}
 s\in[0,8] &(3/5,2/3)&\{2\}&(4,9/2)&(9/2,5)\\
 p            &(3/20,4/25)&\{1\}&(-2,-1)&(-3,-2).
 \end{array}
\]
A Sturm count on the degree-$20$ factor and interval evaluation of
the linear product lift verify the three open columns. At $s=2$ the
specialized monic gcd is $p-1$. The first column has $s^2<4p$, the
second has equal ratios, and the last two have $p<0$. Thus the
upper arc is injective.

The arc and its chord bound a Jordan region. Pull back by $Z=z^2$
to the first quadrant. Its only distinguished point is the original
root $(1+i\sqrt3)/2$, on the arc at $t=1$. By
Corollary~\ref{cor:rectangular-quartic-balance} and
Proposition~\ref{prop:boundary-alternative} the boundary there lies
on the arc. At the root, Lemma~\ref{lem:marked-face-labels} forces
the bounded face. Reflect its closure to obtain the two lobes of
Figure~\ref{fig:rectangular-quartic-core}. Each meets the imaginary
axis between its two contacts. The centroid is the only other
component of $M$ in Proposition~\ref{prop:forced-filament-gaps},
and both gaps joining it to the lobes are bridges.
\end{proof}

\subsection{A complete boundary without reflection symmetry}
\begin{example}[Exposed and interior balances for the same quartic]
\label{ex:asymmetric-envelope}
Consider
\[
 P(w)=(1-3i)w^4-(2+6i)w^3+3w^2+(-2+6i)w+1+3i .
\]
Its core is a closed topological disk. Three maximal portions of
its boundary on the collision curve $A=0$ alternate with three on
the balance curve $B=0$ (Figure~\ref{fig:asymmetric-quartic-core}).
At $z=0$ the saddles $(1\pm i\sqrt3)/2$ form a selected pair at
$\alpha=2$. Their bisector is the real axis. The boundary near zero
is $y=-9x^2/104+O(x^3)$, with the core above it. This branch continues
to the collision at $v_4\simeq0.999129-0.041540i$. A bisector of slope $1/2$ gives an ordinary
balanced pair strictly inside the core, near $-0.2827187131+0.0062167724i$.
\end{example}

Write $P_m=P/(1-3i)$ and $c=-2/5+3i/10$. The centered monic
quartic has quadratic and linear coefficients $a,b$ with
$b^2/a^3=(-140604+158040i)/226981$, which excludes a reflection axis.
In the direction chart $\xi=1+iq$, the bisector has equation
$y-\Imm c+q(x-\Ree c)=h$. Form the real coefficient polynomials $U,V$ given by
\[
 U(v)+iV(v)=\xi^4 P_m\bigl(c+(v+ih)/\xi\bigr).
\]
Corollary~\ref{nb:cor:quartic-defect} gives the square
$U+kV=((v-m)^2+n)^2$, with $n>0$ for a distinct saddle pair.
The cubic and quadratic coefficients determine $m,n$ successively.
The $k$-resultant of the two remaining
coefficient equations, up to a nonzero constant, is
$h^8(1+q^2)^3R(q,h)$ with $R$ irreducible of degree ten. Put
$D(z,\alpha)=\operatorname{Disc}_w((w-z)P'(w)-\alpha P(w))$.
The collision polynomial $A$ is the primitive part of
$\operatorname{Res}_\alpha(\Ree D,\Imm D)$ at $z=x+iy$, of degree $36$.
By Proposition~\ref{prop:bisector-envelope} the envelope of the regular offsets lies on the
discriminant of $R(q,y-\Imm c+q(x-\Ree c))$ in $q$. Its unique
degree-$54$ factor is $B$. Its identification follows by pulling the
other factors back to the regular offset fiber $q=1/32$, where each
is coprime to $R(1/32,h)$.

For each column of the table, $x_j=\Ree v_j$ is the unique real zero in
$(m/10^4,(m+1)/10^4)$ of the indicated irreducible factor $F_j$ of
$\operatorname{Res}_y(A,B)$. The ordinate of $v_j$ is the unique
common root of $A(x_j,y)$ and $B(x_j,y)$. The last row gives the
curve followed to $v_{j+1}$, with $v_7=v_1$.
\[
\begin{array}{c|rrrrrr}
j&1&2&3&4&5&6\\ \hline
m&-17578&-2792&-2433&9991&-5544&-2742\\
\deg F_j&16&16&1784&16&16&1784\\
\text{outgoing curve}&A&B&A&B&A&B
\end{array}
\]
The four degree-$16$ junctions are coalescences. At $v_3$ and $v_6$
the curves meet transversely. Thus two abscissas have degree exactly
$1784$ over $\mathbb Q$ in these coordinates.

Since there is no reflection axis, $\Sh_P=\overline{\operatorname{int}\Sh_P}$
by \cite{HS3}. Its boundary on each regular vertical slab of $AB=0$
consists of the branches separating unlike face labels.
The discriminants of $A,B$ in $y$ and their resultant have 155 distinct
real zeros altogether in $[-2,2]$, which contains the projection of the
root hull. Horizontal segments disjoint from both curves propagate labels
across slabs. Joining cells across edges with no admissible saddle lift
leaves 39 groups. The root hull, the section at $x=0$, and 36 rational
test points label 31 groups inside and eight outside.
The companion calculation \emph{The complete limiting-core boundary of
an asymmetric quartic} gives the witnesses and checks that the selected
branches join in the cyclic order above. The file
\path{exact_boundary/examples/asymmetric_quartic.json} records the
branches by increasing real-root rank. At exceptional abscissas take
the limits from both adjacent slabs.

\smallskip
\noindent\begin{minipage}{\linewidth}
To recompute the equations and verify the supplied face witnesses,
run the following command from the source directory.
\begin{center}\small
\verb|uv run exact_boundary/boundary.py --example asymmetric-quartic|
\end{center}
The option \verb|--slice-x=-71/256| queries the stored certificate
and returns isolating intervals for the six ordinates in Figure~\ref{fig:asymmetric-quartic-core}.
\end{minipage}

\section{A quartic with boundary arcs in a collision-free disk}\label{sec:quartic-geometry}
Consider the reciprocal quartics
\begin{equation}\label{eq:quartic-family}
 \Pi_a(z)=z^4+az^3-(a-a^2/8)z^2+az+1,\qquad 0<a<4.
\end{equation}
Set
\[
 \mathcal V_a=\frac{(a+4)^2}{8},\qquad
 \theta_a=\arccos(-a/4),\qquad
 \varpi_a=\frac{\sqrt{16-a^2}}2,\qquad
 \mathfrak D_a(r)=\frac{r\Pi_a'(r)}{\Pi_a(r)}.
\]
The modulus and contour statements below are proved in \cite{HS1}.
They determine the saddles used in the local boundary calculation.

\begin{lemma}[Selected saddles for the reciprocal quartic]
\label{lem:quartic-data}
For every $r>0$,
\[
 \Pi_a(r)>0,\quad \Pi_a'(r)>0,\quad \mathfrak D_a'(r)>0,
 \qquad |\Pi_a(re^{i\theta})|\le\Pi_a(r).
\]
Apart from $\theta\in2\pi\mathbb Z$, equality holds precisely when
$r=1$ and $\theta\equiv\pm\theta_a\pmod{2\pi}$.
The function $\mathfrak D_a$ increases from $0$ to $4$ and
$\mathfrak D_a(1)=2$.
At $(z,\alpha)=(0,2)$ the barrier is $\log \mathcal V_a$, and its connecting
saddles are exactly $1,e^{i\theta_a},e^{-i\theta_a}$; all are simple.
If $\theta_0=0$ and $\theta_\pm=\pm\theta_a$, define
$\varsigma_j$ by
\[
 \log|\Pi_a(e^{i(\theta_j+t)})|
       =\log \mathcal V_a-\tfrac12\varsigma_jt^2+O(t^3).
\]
Then
\begin{equation}\label{eq:quartic-angular-curvatures}
 \varsigma_0=\frac{16}{a+4},\qquad
 \varsigma_+=\varsigma_-=\frac{4(4-a)}{a+4}.
\end{equation}
Moreover, $\Sh_{\Pi_a}\cap(0,\infty)=\varnothing$ and
$0\in\FixSh_{2,\Pi_a}$.
\end{lemma}

\subsection{The local corner}
\begin{theorem}[An explicit corner bounded by exposed balance folds]
\label{thm:infinite-corner}
For every $0<a<4$, there are $\epsilon>0$ and a real-analytic function
$\mathfrak f_a$ on a neighborhood of zero such that, whenever
$|x|,|y|<\epsilon$,
\begin{equation}\label{eq:infinite-local-shape}
 x+iy\in\Sh_{\Pi_a}\quad\Longleftrightarrow\quad x\le \mathfrak f_a(|y|).
\end{equation}
Its expansion is
\begin{equation}\label{eq:infinite-corner-expansion}
 \mathfrak f_a(y)=\sqrt{\frac{4-a}{a+4}}\,y
            +\frac{a}{4(4-a)}y^2+O(y^3).
\end{equation}
In particular $0\in\partial\Sh_{\Pi_a}$ and every neighborhood of
zero contains planar interior. The two boundary arcs with $y\ne0$
are exposed regular balance folds involving distinct simple saddles.
No other derivative ratio fills their exterior side.
\end{theorem}
\begin{proof}
At $z=0$, every ratio except $2$ has a unique nondegenerate maximum
on its separating circle, by Lemma~\ref{lem:quartic-data} and
strict increase of $\mathfrak D_a(r)$. The endpoints stay away from zero because
$\Pi_a(0)=1$, $\Pi_a'(0)=a$, and the centroid is $-a/4$.
Consequently, for any sufficiently small fixed $\delta>0$, a
neighborhood of zero meets no fixed-ratio support with
$|\alpha-2|\ge\delta$. Here one uses contour persistence on the
compact intermediate ratio set and the endpoint support limits.

Near $(0,2)$, Lemma~\ref{lem:quartic-data} and
Proposition~\ref{prop:simple-selection} give the barrier
$\max(\psi_0,\psi_+,\psi_-)$, with saddles continuing
$1,e^{i\theta_a},e^{-i\theta_a}$. Write
$\Psi_j(z,\alpha)=\Phi_{\Pi_a,z,\alpha}(w_j(z,\alpha))$ for local
complex critical values and $\psi_j=\Ree\Psi_j$ for their real
heights. Put $\eta=\alpha-2$ and
$g=\psi_0-\psi_+$. At the base point,
\begin{equation}\label{eq:infinite-fold-derivatives}
 g_x=\frac{a+4}{2}=:A_a,\qquad g_y=-\varpi_a,\qquad
 g_\eta=0,\qquad
 g_{\eta\eta}=\frac{a(a+4)}{16(4-a)}=:D_a>0.
\end{equation}
These follow from \eqref{eq:critical-phase-derivatives} and the
angular curvatures in \eqref{eq:quartic-angular-curvatures}.
Reality of $\Pi_a$ interchanges $\psi_+$ and $\psi_-$ under complex
conjugation. Their difference has positive $y$ derivative at the
base point and vanishes when $y=0$. After shrinking the neighborhood,
$\psi_+>\psi_-$ exactly when $y>0$.

The function $\eta\mapsto g(z,\eta)$ is strictly convex on a small
fixed interval about zero. Its unique minimizer is
$\eta=\eta_*(z)$, a real-analytic function with $\eta_*(0)=0$.
The endpoint values of that interval are positive for $z$ near zero.
Thus, for $y>0$, the selected support meets some ratio precisely when
\[
 H(z):=g(z,\eta_*(z))\le0.
\]
Indeed this inequality is equivalent to a zero of $g$ in that
interval; at such a zero the third height is strictly lower.
For $y=0$ the same criterion holds, because $g\le0$ makes the two
conjugate branches jointly maximal. Distinct spatial derivatives
ensure that each such tie is in the support of the Riesz measure. Since $H_x(0)=A_a>0$,
the implicit-function theorem gives $H(x+iy)\le0$ exactly when
$x\le \mathfrak f_a(y)$. Conjugation proves \eqref{eq:infinite-local-shape}.
The exclusion of the remaining ratios makes this a description of
the entire local core.

For the second-order coefficient, put
$w=e^{i\theta_a}$ and $k=\varpi_a/A_a$.
The complex derivatives of the difference of critical phases are
\[
 \mathsf U_a:=\partial_z\partial_\eta(\Psi_0-\Psi_+)
       =\frac{4-a}{8}-\frac{4-3a}{2(4-a)}w^{-1},\qquad
 \mathsf V_a:=\partial_z^2(\Psi_0-\Psi_+)
       =\frac{4-a}{4}-\frac{4-3a}{4-a}w^{-2}
\]
at $(0,2)$. Eliminating the minimizing variable $\eta$ gives
\[
 H(z)=A_a x-\varpi_a y+\tfrac12\Ree(\mathsf V_a z^2)
             -\frac{(\Ree(\mathsf U_a z))^2}{2D_a}+O(|z|^3).
\]
Using $w^{-1}=(-a-i\sqrt{16-a^2})/4$, one obtains
\[
 \Ree(\mathsf U_a(k+i))=\frac{a\sqrt{16-a^2}}{8(4-a)},\qquad
 \Ree(\mathsf V_a(k+i)^2)=-\frac{a^2}{2(4-a)}.
\]
Substitution of $x=ky+c y^2$ in $H=0$ yields
$c=a/[4(4-a)]$, proving \eqref{eq:infinite-corner-expansion}.

At a boundary point with $y>0$, the minimizing ratio satisfies
$g=g_\alpha=0$, $g_{\alpha\alpha}>0$, and $\nabla_zg\ne0$.
Only the branches $0,+$ are selected there, and both saddles remain
simple and distinct. Equation~\eqref{eq:infinite-local-shape} proves
exposure. The lower arc follows by conjugation.
\end{proof}

\subsection{Persistence of the exposed geometry}
\begin{lemma}[Persistence of the exposed quartic fold arcs]
\label{lem:quartic-fold-persistence}
Fix $0<a<4$. On either smooth boundary branch of
Theorem~\ref{thm:infinite-corner}, choose a sufficiently small compact
nonconstant subarc near, but not containing, the origin. After shrinking
the subarc, there are an open coefficient neighborhood $\mathcal U$ of
$\Pi_a$ and real-analytic continued arcs $b_P(\ell_{\mathrm{arc}})$, $P\in\mathcal U$,
on a common compact parameter interval, with the following properties.
Each point $b_P(\ell_{\mathrm{arc}})$ has a unique support ratio $\alpha_P(\ell_{\mathrm{arc}})$ and
exactly two simple connecting saddles. Their continued selected phases
have difference with real part $g_P$ satisfying
\[
 g_P=(g_P)_\alpha=0,\qquad (g_P)_{\alpha\alpha}>0,
 \qquad |\nabla_z g_P|>0
\]
on the arc. In a spatial neighborhood the entire pooled core is
$\{H_P\le0\}$, where $H_P(z)=\min_\alpha g_P(z,\alpha)$ over the
continued ratio chart. Every other derivative ratio is uniformly
excluded there. These properties and the strict lower bounds are
uniform on a smaller coefficient neighborhood and a smaller compact
arc interval.
\end{lemma}
\begin{proof}
For $P=\Pi_a$, Theorem~\ref{thm:infinite-corner} supplies the selected
two-saddle chart, the unique supporting ratio, and the exact local
core description. On a compact subarc avoiding the origin, the third
saddle has a uniform strict height gap; the two selected saddles are
simple, and $g_{\alpha\alpha}$ and $|\nabla_zg|$ have positive lower
bounds. Solve $g=g_\alpha=0$ for the spatial normal coordinate and
$\alpha$, using the tangential coordinate and the coefficients of $P$
as parameters. The relevant Jacobian is triangular at the fold, with
nonzero diagonal entries given by the normal derivative of $g$ and
$g_{\alpha\alpha}$. The real-analytic implicit-function theorem gives
the continued arcs and ratios.

The selected single-saddle contours at the original arc persist on
the compact set of other interior ratios. The low- and high-ratio
exclusions persist as well by Proposition~\ref{prop:complete-limits}, since
the subarc avoids the roots, critical points, and centroid.
The joint separating-contour estimates preserve these exclusions
under sufficiently small coefficient perturbations. Thus no new
support ratio enters the spatial neighborhood. Strict convexity in
$\alpha$ preserves the analytic minimizing ratio and the exact
local description $\Sh_P=\{H_P\le0\}$. This proves persistence of the exposed arc. Shrinking the coefficient
and arc parameter sets gives the asserted uniformity.
\end{proof}

\subsection{The collision-free disk}

\begin{corollary}[A collision-free quartic boundary]
\label{cor:collision-free-quartic}
Let
\[
 P_*(w)=\Pi_{1/2}(w)
       =w^4+\frac12w^3-\frac{15}{32}w^2+\frac12w+1.
\]
Both $P_*$ and $P_*'$ have simple roots. Its four roots are in strictly convex position and do not form a
regular polygon. For the explicit
disk $D=\{z:|z|<2^{-14}\}$, one has
\[
 \partial\Sh_{P_*}\cap D\ne\varnothing,
 \qquad
 D\cap\overline{\bigcup_{0<\alpha<4}
    \{F_{P_*,\alpha}(w):F_{P_*,\alpha}'(w)=0,\
      P_*(w)P_*'(w)\ne0\}}=\varnothing.
\]
In fact $D$ contains no finite critical value of
$F_{P_*,\alpha}$ for any $\alpha\in[0,4]$.
In a sufficiently small neighborhood of zero inside $D$, the
boundary has a corner and two smooth exposed balance arcs. In particular, the collision-only boundary assertion
in \cite[Conjecture~7.2(ii)]{BHS} is false for the pooled limiting
shadow and also for the full shadow. Having an exposed boundary
arc disjoint from all these critical values persists on a nonempty open set of strongly generic
quartics with roots in strictly convex position.
\end{corollary}
\begin{proof}
The substitution $u=w+w^{-1}$ gives
\[
 w^{-2}P_*(w)=u^2+\frac12u-\frac{79}{32},
 \qquad u_\pm=-\frac14\pm\frac{9\sqrt2}{8}.
\]
Both $u_\pm$ belong to $(-2,2)$ and are distinct. They give four
distinct points of the unit circle, all vertices of their convex hull. They
cannot form a regular quadrilateral: such a quadrilateral on the
unit circle has center zero, whereas their sum is $-1/2$.
Direct discriminant calculation also gives
\[
 \operatorname{Disc}(P_*)=\frac{9034497}{65536},\qquad
 \operatorname{Disc}(P_*')=-\frac{153819}{1024}.
\]
Thus $P_*$ is strongly generic.

The exact discriminant estimate of
Lemma~\ref{lem:quartic-discriminant} gives
\[
 \operatorname{Disc}_w\bigl((w-z)P_*'(w)-\alpha P_*(w)\bigr)\ne0
 \qquad(|z|\le2^{-14},\ 0\le\alpha\le4).
\]
An ordinary critical value of $F_{P_*,\alpha}$ would give a multiple
root of $S(w;z,\alpha):=(w-z)P_*'(w)-\alpha P_*(w)$ and hence a zero of this discriminant. The poles of
$F_{P_*,\alpha}$ are simple for $\alpha\ne0$, because $P_*'$ has
simple roots, so they give no further critical points. Infinity is
unramified for $0<\alpha<4$; at $\alpha=4$ its image is the centroid
$-1/8$, which lies outside the explicit disk $D$. At $\alpha=0$ the
map is the identity. Equivalently, the cubic coefficient of
$S(w;z,4)$ is $-1/2-4z$, nonzero on this disk; its homogenization
has only a simple root at infinity. This verifies the endpoint
qualification as well as exclusion of the closure of ordinary
collision values.

Theorem~\ref{thm:infinite-corner} gives the actual local shape
\[
 x+iy\in\Sh_{P_*}
 \quad\Longleftrightarrow\quad
 x\le\frac{\sqrt7}{3}|y|+\frac1{28}|y|^2+O(|y|^3).
\]
In particular zero is a boundary point, and the two smooth arcs
through its punctured neighborhood are exposed balance arcs.
By \eqref{bd:boundary-split}, these arcs also belong to
$\partial\AllSh_{P_*}$. This proves the failure of
\cite[Conjecture~7.2(ii)]{BHS}.

Finally choose a compact subarc inside $D\setminus\{0\}$.
The strict discriminant bound persists under small coefficient
perturbations, uniformly on a smaller disk and on $[0,4]$.
The exposed-fold and contour persistence proved in
Lemma~\ref{lem:quartic-fold-persistence} supplies a nearby boundary arc
inside that disk. Simplicity and strictly convex position persist as well.
This proves the open-family assertion.
\end{proof}

\begin{figure}[!htb]
\centering
\includegraphics[width=440bp]{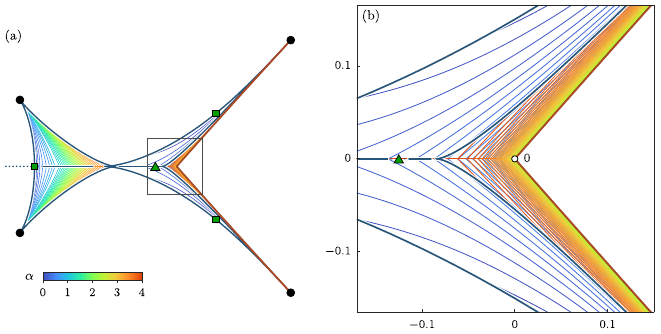}
\caption{The corner of Corollary~\ref{cor:collision-free-quartic}.
(a)~The supports $\FixSh_{\alpha,P_*}$, coloured by $\alpha$, fill the core
of $P_*$. Blue: the critical values of $F_{P_*,\alpha}$, $0<\alpha<4$,
solid where they are endpoints of supports and dotted elsewhere. Rust: the
two balance folds through the corner $0$, continued numerically to two roots. On each fold the two saddles collide at $\alpha\simeq1.1498$, at distance less than $0.0036$ from the root; beyond this point the curve is only the analytic continuation of the balance fold.
(b)~Near $0$ the supports with $\alpha$ near $2$ crowd onto their envelope,
the corner $x=\mathfrak f_{1/2}(|y|)$ of Theorem~\ref{thm:infinite-corner}.
No critical value lies in $|z|<2^{-14}$; numerically the nearest one is at
distance $0.042$.}
\label{fig:pstar-corner}
\end{figure}

Figure~\ref{fig:pstar-corner} shows the corner together with all critical
values of $F_{P_*,\alpha}$.

\subsection{Completion of the degree threshold}
\begin{corollary}[Degree four is the first noncaustic boundary degree]
\label{nb:cor:sharp-degree}
Among polynomials with at least two distinct roots, degree four is the
smallest degree for which the core boundary can contain an open
real-analytic arc disjoint from the compactified essential caustic.
Such quartic arcs occur on an open set of coefficients.
\end{corollary}
\begin{proof}[Proof of the corollary and Theorem~\ref{thm:p4-threshold-summary}]
Lemma~\ref{nb:lem:real-caustic} covers degree two, and
Theorem~\ref{nb:thm:cubic} covers degree three. In degree four
Theorem~\ref{thm:infinite-corner} gives the two exposed arcs at
the origin for $P_*$. Corollary~\ref{cor:collision-free-quartic}
gives the disk and persistence under coefficient perturbations.
Proposition~\ref{nb:prop:compact-caustic} identifies the compactified
essential caustic with the closure of the ordinary one.
\end{proof}

\section{Supporting ratios on the planar boundary}\label{sec:support-fibers}
The geometry of a boundary point limits the number of derivative
ratios that can support it. The bound below depends only on the
number of distinct roots and permits multiple connecting saddles.

\begin{definition}[Regular planar boundary point]
\label{def:regular-planar-boundary}
A point $b\in\partial\Sh_P$ is a \emph{regular planar boundary point}
if, in a neighborhood of $b$, the boundary is an embedded $C^1$ arc
and $\Sh_P$ is exactly one of its two closed sides. Its outward
unit normal is denoted by $\mathbf n_b$. In orthonormal coordinates
$(x,y)$ centered at $b$, with $x$ pointing outward, the boundary can
be written $x=f(y)$, where $f(0)=f'(0)=0$, and the exterior is
$x>f(y)$. A boundary of class $C^{1,\eta_{\mathrm H}}$, $0<\eta_{\mathrm H}\le1$, means
that $f'$ is locally H\"older continuous with exponent $\eta_{\mathrm H}$:
$|f'(u)-f'(v)|\le C|u-v|^\eta_{\mathrm H}$. In particular
$|f(y)|\le C'|y|^{1+\eta_{\mathrm H}}$. A $C^2$ boundary has this property
with $\eta_{\mathrm H}=1$.
\end{definition}

\subsection{Simple supporting incidences}
\label{sec:regular-transients}

\begin{lemma}[Two connecting saddles are forced by the boundary]
\label{lem:automatic-two-saddles}
Let $b\notin\mathscr D_P$ be a regular planar boundary point, and let
$\alpha_*\in \Fib_P(b)$.  If the connecting saddles at
$(b,\alpha_*)$ are simple, then there are exactly two.  They can be
labeled so that, for $g=\Ree(\Psi_1-\Psi_2)$,
\begin{equation}\label{eq:boundary-normal-identities}
 g(b,\alpha_*)=g_\alpha(b,\alpha_*)=0,\qquad
 \nabla_zg(b,\alpha_*)=G\mathbf n_b,\qquad G>0,
\end{equation}
and $g(z,\alpha_*)>0$ on the exterior side near $b$.
The same exterior labeling works for all nearby ratios and exterior
observation points in the corresponding switching chart.
\end{lemma}
\begin{proof}
Let $w_1,\ldots,w_k$ be all the connecting saddles.  There are at
least two, since one simple connecting saddle would make the barrier
harmonic near $b$.  Proposition~\ref{prop:simple-selection} expresses the local
barrier as the maximum of their harmonic height functions $\psi_j$.
Proposition~\ref{prop:boundary-alternative}, applied to this
supporting ratio, shows that
$|w_j-b|=r$ is independent of $j$.  Thus the distinct real gradients
$v_j:=\nabla_z\psi_j(b,\alpha_*)$ lie on the circle of radius
$\alpha_*/r$ centered at the origin.

The exterior half-neighborhood contains no fixed-ratio support.
There its unique maximizing branch has one constant index, say $1$:
uniqueness follows from the distinct spatial gradients, and the index
is locally constant on a connected set.  Since all heights agree at
$b$, differentiation in every direction $v$ with
$v\cdot\mathbf n_b>0$ gives
\[
 (v_1-v_j)\cdot v\ge0.
\]
A vector nonnegative on this open half-plane is a nonnegative
multiple of $\mathbf n_b$.  Consequently all $v_j$ lie on one line.
A line meets a circle in at most two points, and different saddles
give different gradients.  Hence $k=2$.  The nonzero gradient
difference points outward.  The equal-distance conclusion also gives
$g_\alpha=-\log|(w_1-b)/(w_2-b)|=0$.
Finally, throughout a smaller product of a connected exterior
half-neighborhood and a ratio interval, the maximizing branch is
unique.  Its index is therefore constant on that product, proving
the last assertion.
\end{proof}

\subsection{A bound independent of saddle multiplicities}
\label{subsec:all-regular-ratios}

We use the contingent tangent cone
\[
 \operatorname{Tan}_b E=
 \left\{v:\ \frac{z_\nu-b}{t_\nu}\longrightarrow v
       \text{ for some }z_\nu\in E,\ z_\nu\to b,
                                      \ t_\nu\downarrow0\right\}.
\]
For a regular planar boundary point this is the closed half-plane
pointing into the core. The same half-plane condition suffices for
the following two rational-function counts.

\begin{theorem}[Supporting ratios without a simplicity assumption]
\label{thm:bounded-support-ratios}
Let $P$ have $s\ge2$ distinct roots, and let
$b\in\partial\Sh_P\setminus\mathscr D_P$. Suppose that
$\operatorname{Tan}_b\Sh_P$ is a closed half-plane. This includes
every regular planar boundary point. Then
\begin{equation}\label{eq:support-ratio-bound}
 1\le\#\Fib_P(b)\le3s-3.
\end{equation}
At most $s-1$ of these ratios have all connecting saddles simple;
at every such ratio there are exactly two connecting saddles.
At most $2s-2$ of the ratios have a multiple connecting saddle.
\end{theorem}
\begin{proof}
The endpoint exclusions in Proposition~\ref{prop:complete-limits}
and closedness of support incidence make $\Fib_P(b)$ nonempty and compact in $(0,d)$, without
assuming its finiteness. Write
$\operatorname{Tan}_b\Sh_P=\{v:v\cdot\mathbf n\le0\}$ with
$|\mathbf n|=1$, and choose a complex unit tangent $\tau$
perpendicular to $\mathbf n$.

Fix first a supporting ratio at which the connecting saddles are
simple. Proposition~\ref{prop:boundary-alternative} shows that all connecting saddles have the same
distance from $b$. Hence their distinct spatial height gradients
lie on one circle centered at zero.
For every $\varepsilon>0$, a sufficiently small truncated cone
\[
 \{b+v:0<|v|<r_\varepsilon,
                  v\cdot\mathbf n>\varepsilon|v|\}
\]
is outside the core. Otherwise a sequence approaching $b$ in a
closed smaller outward cone would give an outward vector in its
tangent cone. On this connected cone the local maximum of the
connecting height branches has one fixed maximizing index, since
the fixed-ratio potential is harmonic there. The indices agree
as the cones widen, by their nonempty overlaps. As in the proof of
Lemma~\ref{lem:automatic-two-saddles}, the gradient difference
between that branch and every other branch is a nonnegative
multiple of $\mathbf n$. A line meets the gradient circle in at
most two points. There are therefore exactly two connecting
saddles, and reflection in the tangent line interchanges them.

Denote this reflection by
$\mathfrak r(w)=b+\tau^2\overline{w-b}$ and form the holomorphic
rational function
\[
 h^{\mathfrak r}(w)=\tau^2\overline{h_P(\mathfrak r(w))}.
\]
Both $h_P$ and $h^{\mathfrak r}$ have numerator degree $s$,
denominator degree $s-1$, and leading expansion $w/d+O(1)$ at
infinity. The numerator of their difference, over the product of
their denominators, consequently has degree at most $2s-2$.
It is not the zero polynomial. If it were, reflection would
preserve the zeros of $h_P$ and their slopes $1/r_j$, and thus the
root multiset of $P$. The core and its tangent cone would be
reflection-invariant. Reflection in the tangent line exchanges
the two half-planes, a contradiction.

For a simple connecting pair, the saddle equations and
$w_2=\mathfrak r(w_1)$ give
$h_P(w_2)=\tau^2\overline{h_P(w_1)}$. Thus both saddles are
zeros of $h_P-h^{\mathfrak r}$. They are distinct and are not
poles. A saddle location determines its ratio uniquely through
\begin{equation}\label{eq:fixed-observation-ratio-map}
 \alpha=\mathscr R_b(w),\qquad
 \mathscr R_b(w):=(w-b)\frac{N_P(w)}{Q_P(w)}.
\end{equation}
Different ratios therefore use disjoint pairs of zeros of that
numerator. There are at most $(2s-2)/2=s-1$ such ratios.

Finally $\mathscr R_b$ is a nonconstant rational map of degree
$s$: its numerator and denominator are coprime since
$b\notin Z(P)$. An ordinary multiple saddle is a critical point
of this map, because differentiating the saddle equation gives
$\mathscr R_b'(w)=0$. The derivative numerator is
\[
 [N_P+(w-b)N_P']Q_P-(w-b)N_PQ_P',
\]
a nonzero polynomial of degree at most $2s-2$. Its finite zeros
supply at most $2s-2$ distinct ratios, including all ratios with
a multiple connecting saddle. These two counts exhaust $\Fib_P(b)$
and prove \eqref{eq:support-ratio-bound}.
\end{proof}

\begin{corollary}[Automatic regularity along the planar boundary]
\label{cor:automatic-boundary-arcs}
For every polynomial whose core has nonempty interior, there is a
finite set $V_P\subset\partial\overline{\operatorname{int}\Sh_P}$
such that every point of the remaining part of $\partial\overline{\operatorname{int}\Sh_P}$ is a
regular real-analytic boundary point of $\Sh_P$ outside
$\mathscr D_P$. At every such point
$1\le\#\Fib_P(b)\le3s-3$, with the two refined counts of
Theorem~\ref{thm:bounded-support-ratios}.
\end{corollary}
\begin{proof}
Take a semialgebraic stratification compatible with the core, its
interior closure, their boundaries, and the distinguished finite
set. Split the one-dimensional strata at their finitely many
singularities and attachment points. Along each remaining
arc of that boundary the set is one closed side; an additional
one-dimensional part can attach only at a removed vertex or
coincide with the boundary arc. The arcs are real-analytic.
The preceding theorem applies at every point of these arcs.
\end{proof}

\section{Curvature and exposure of balance folds}\label{sec:boundary}
A fold of one switching sheet may be covered by another support
family. We first express the complete local core as a union of
projected sheets. A curvature identity then reduces exposure to a
finite condition on their normals.

\subsection{The local union of projected sheets}
\label{bd:exposure}

\begin{theorem}[The core near a finite family of folds]
\label{bd:finite-folds}
Let $b\notin\mathscr D_P$, and suppose that its support-ratio set is
finite and nonempty,
\[
 \Fib_P(b)=\{\alpha_1,\ldots,\alpha_r\}\subset(0,d).
\]
At every $(b,\alpha_j)$ assume a regular two-saddle switching chart
with a nondegenerate balance fold. Interchange its two labels when
necessary so that
\[
 g_j(b,\alpha_j)=(g_j)_\alpha(b,\alpha_j)=0,
 \qquad (g_j)_{\alpha\alpha}(b,\alpha_j)>0.
\]
There are a neighborhood $U$ of $b$, disjoint compact ratio intervals
$I_j$ with $\alpha_j\in\operatorname{int}I_j$, and real-analytic
functions $\beta_j,H_j$ on $U$ such that
\begin{align}
 &(g_j)_\alpha(z,\beta_j(z))=0,
 \qquad H_j(z)=g_j(z,\beta_j(z)),\label{bd:min-functions}\\
 &\Sh_P\cap U=\bigcup_{j=1}^r\{z\in U:H_j(z)\le0\},\label{bd:boolean-core}\\
 &U\setminus\Sh_P=\bigcap_{j=1}^r\{z\in U:H_j(z)>0\}.
 \label{bd:boolean-exterior}
\end{align}
No support ratio outside $\bigcup_j\operatorname{int}I_j$ contributes
in $U$. In particular, $b$ is a boundary point if and only if the
strict inequalities in \eqref{bd:boolean-exterior} have solutions
arbitrarily close to $b$.
\end{theorem}

\begin{proof}
Shrink each switching chart so that $(g_j)_{\alpha\alpha}$ has a
positive lower bound. The implicit-function theorem gives its unique
critical ratio $\beta_j(z)$, a strict minimum. At $z=b$ the values at
the two endpoints of a sufficiently small $I_j$ are positive, and this
remains true for $z\in U$. There is a zero of $g_j(z,\cdot)$ in $I_j$
exactly when $H_j(z)\le0$. The local fixed-ratio support is precisely
the tie $g_j=0$, because the two branches are selected and have
distinct spatial gradients. This proves the contribution asserted
for the $j$th interval.

It remains to justify that the union is the whole local core. The
endpoint support exclusions of Proposition~\ref{prop:complete-limits}
apply uniformly near $b\notin\mathscr D_P$. On the remaining compact
ratio interval, closedness of support incidence and the assumption
on $\Fib_P(b)$ exclude the complement of the chosen open intervals on a
common spatial neighborhood. Equivalently, a sequence of omitted
support incidences tending to $b$ would have an interior limiting
ratio in $\Fib_P(b)$ outside those intervals, a contradiction. Closure in
the definition of the core creates no further point in this root-free
neighborhood. Equations~\eqref{bd:boolean-core} and
\eqref{bd:boolean-exterior} follow. Since $H_j(b)=0$, the last
assertion is exactly the definition of a boundary point of a closed
set.
\end{proof}

At a regular planar boundary point, the finiteness hypothesis follows
from Theorem~\ref{thm:bounded-support-ratios}. Here it is assumed at
$b$, so the result can also be used to establish exposure.

\subsection{Strict curvature of balanced folds}
\label{subsec:boundary-fold-curvature}

Let $g=\Ree(\Psi_1-\Psi_2)$ be a regular switching chart as in
Definition~\ref{def:switching-chart}. At a nondegenerate balance fold $(b,\alpha)$,
interchange the labels so that
\begin{equation}\label{eq:boundary-fold-data}
 g=g_\alpha=0,\qquad \sigma:=g_{\alpha\alpha}>0,\qquad
 G:=|\nabla_zg|>0.
\end{equation}
All quantities without indicated arguments in this subsection are
evaluated at this incidence. Define
\begin{equation}\label{eq:boundary-fold-rational}
 h_j=h(w_j),\qquad D_j=1-\alpha h'(w_j),\qquad
 \mathfrak q_j=\frac{h'(w_j)}{D_j},\qquad
 c_{\mathrm{im}}=\Imm(\mathfrak q_1+\mathfrak q_2).
\end{equation}
In particular $\sigma=\Ree(\mathfrak q_2-\mathfrak q_1)$.

The stationary ratio is a real-analytic function $\alpha_*(z)$,
defined by $g_\alpha(z,\alpha_*(z))=0$. Set
\begin{equation}\label{eq:boundary-fold-height}
 H(z)=g(z,\alpha_*(z)),\qquad
 \mathbf n=\frac{\nabla_zg}{G},\qquad \mathbf n=i\tau,
\end{equation}
where $\tau$ is the indicated unit tangent. Locally the projected
switching sheet is $\{H\le0\}$. We call $\mathbf n$ the \emph{vacant normal}:
it points toward the side $H>0$ that this particular sheet does not
occupy. At an exposed smooth fold with no other local contribution it
is the outward normal of the core.

\begin{theorem}[Positive vacant-side curvature]
\label{thm:boundary-fold-curvature}\label{bd:fold-curvature}
In the coordinates $z=b+x\tau+y\mathbf n$, write the fold image as
$y=\mathfrak b(x)$, with $\mathfrak b(0)=\mathfrak b'(0)=0$. Then
\begin{equation}\label{eq:boundary-fold-curvature}
 \kappa_{\rm vac}:=\mathfrak b''(0)
   =\frac{G}{4\sigma}\,|\mathfrak q_2-\overline{\mathfrak q_1}|^2
   =\frac{G}{4\sigma}(\sigma^2+c_{\mathrm{im}}^2)>0.
\end{equation}
The locally vacant side is $y>\mathfrak b(x)$ and is strictly convex after
shrinking the chart. In particular no nondegenerate balance-fold
image has an inflection point or a straight subarc. The curvature formula holds for the projected sheet whether or not
it is exposed in the full core.
\end{theorem}
\begin{proof}
Because $\sigma>0$, the ratio stationary point is a strict minimum, and
the endpoints of a small fixed ratio interval have positive $g$ at
$b$. They remain positive nearby. The equation $g(z,\alpha)=0$
has a solution in that interval exactly when $H(z)\le0$. This proves the local projected-set description.

At balance, $|h_1|=|h_2|$. The first derivative identity gives
\[
 \partial_z(\Psi_1-\Psi_2)=\frac1{h_1}-\frac1{h_2},\qquad
 \tau\left(\frac1{h_1}-\frac1{h_2}\right)=-iG.
\]
Equal moduli and this purely imaginary difference imply that, for a
real number $a_{\mathrm{tan}}$ and $\gamma_{\mathrm{nor}}=G/2>0$,
\begin{equation}\label{eq:boundary-reflection-coordinates}
 \frac{\tau}{h_1}=a_{\mathrm{tan}}-i\gamma_{\mathrm{nor}},\qquad
 \frac{\tau}{h_2}=a_{\mathrm{tan}}+i\gamma_{\mathrm{nor}}.
\end{equation}
This also proves reflection of the two saddles across the tangent
line through $b$: the two numbers $h_j/\tau$ are conjugate, and
$w_j-b=\alpha h_j$.

Implicit differentiation of $F_{P,\alpha}(w_j)=z$ gives
\[
 (w_j)_z=D_j^{-1},\qquad (w_j)_\alpha=h_jD_j^{-1},
\]
and hence
\begin{equation}\label{eq:boundary-phase-hessians}
 (\Psi_j)_{zz}=-\frac{\mathfrak q_j}{h_j^2},\qquad
 (\Psi_j)_{z\alpha}=-\frac{\mathfrak q_j}{h_j}.
\end{equation}
Taking real parts along $\tau$, using
\eqref{eq:boundary-reflection-coordinates}, yields
\begin{align}
 g_{\tau\tau}&=(a_{\mathrm{tan}}^2-\gamma_{\mathrm{nor}}^2)\sigma-2a_{\mathrm{tan}}\gamma_{\mathrm{nor}} c_{\mathrm{im}},
       \label{eq:boundary-hessian-tangent}\\
 g_{\tau\alpha}&=a_{\mathrm{tan}}\sigma-\gamma_{\mathrm{nor}} c_{\mathrm{im}}.
       \label{eq:boundary-hessian-mixed}
\end{align}
Elimination of the minimizing variable is a Schur complement:
\begin{equation}\label{eq:boundary-schur}
 H_{\tau\tau}=g_{\tau\tau}-\frac{g_{\tau\alpha}^2}{\sigma}
             =-\frac{\gamma_{\mathrm{nor}}^2}{\sigma}(\sigma^2+c_{\mathrm{im}}^2).
\end{equation}
Since $H_{\mathbf n}=G$, implicit differentiation of $H(b+x\tau+\mathfrak b(x)\mathbf n)=0$
gives $\mathfrak b''(0)=-H_{\tau\tau}/G$, which is
\eqref{eq:boundary-fold-curvature}. The same calculation holds at
every nearby fold point. Continuity keeps the graph's second
derivative positive on a smaller interval; its epigraph, intersected
with a small convex disk, is strictly convex.
\end{proof}

The curvature is oriented toward the vacant side. It therefore
allows the fold to bound a hole in the core.

\begin{proposition}[The local balance-fold density]\label{prop:fold-density-local}
For the fold above, let $f_P^{\mathrm{fold}}$ denote the planar density
of the pooled contribution of its two nearby preimages. Along the inward normal,
at distance $t>0$ from the fold image,
\begin{equation}\label{eq:fold-density-local}
 f_P^{\mathrm{fold}}(b-t\mathbf n)
    =c_{\mathrm{fold}}t^{-1/2}(1+o(1)),\qquad
 c_{\mathrm{fold}}=\frac{\sqrt2G^{3/2}}{\pi d^2\sqrt\sigma}.
\end{equation}
This contribution is zero on the vacant side. The expansion is uniform
on compact regular subarcs.
\end{proposition}
The formula is the balance-fold density theorem of \cite{HS3}.
It also follows from \eqref{eq:local-projection-density} by solving
$g=0$ near its nondegenerate minimum in $\alpha$.

\begin{corollary}[Ratio drift and density--curvature constraint]
\label{cor:boundary-curvature-density}
With arclength orientation $\tau$ along the fold,
\begin{equation}\label{eq:boundary-ratio-drift}
 \frac{\dd\alpha_*}{\dd\ell_{\mathrm{arc}}}=-a_{\mathrm{tan}}+\frac{G c_{\mathrm{im}}}{2\sigma}.
\end{equation}
For the coefficient $c_{\mathrm{fold}}$ in
\eqref{eq:fold-density-local}, one has
\begin{equation}\label{eq:boundary-curvature-density}
 c_{\mathrm{fold}}\sqrt{\kappa_{\rm vac}}
 =\frac{G^2}{\sqrt2\,\pi d^2}
       \sqrt{1+(c_{\mathrm{im}}/\sigma)^2}
 \ \ge\ \frac{G^2}{\sqrt2\,\pi d^2}.
\end{equation}
Equality holds exactly when $\Imm(\mathfrak q_1+\mathfrak q_2)=0$.
\end{corollary}
\begin{proof}
Differentiate $g_\alpha(z,\alpha_*(z))=0$ in direction $\tau$ and
use \eqref{eq:boundary-hessian-mixed}. Multiply
$c_{\mathrm{fold}}=\sqrt2G^{3/2}/(\pi d^2\sqrt \sigma)$ by the square
root of \eqref{eq:boundary-fold-curvature}.
\end{proof}

\begin{example}[The reciprocal quartic curvature]
\label{ex:boundary-quartic-curvature}
For $\Pi_a$ in Theorem~\ref{thm:infinite-corner}, the upper boundary
has $x=ky+cy^2+O(y^3)$ at the junction, where
\[
 k=\sqrt{\frac{4-a}{4+a}},\qquad c=\frac{a}{4(4-a)}.
\]
Its one-sided vacant curvature limit is therefore
\begin{equation}\label{eq:boundary-quartic-curvature}
 \frac{2c}{(1+k^2)^{3/2}}
 =\frac{a}{2(4-a)}\left(\frac{4+a}{8}\right)^{3/2}.
\end{equation}
Substitution of the two saddles $1,e^{i\theta_a}$, with
$\cos\theta_a=-a/4$, in \eqref{eq:boundary-fold-curvature} gives
this same expression. At the junction a third height is selected,
so the theorem is applied on the adjacent two-saddle arc and the
limit is then taken; the junction itself is not a regular switching
chart.
\end{example}

\subsection{The finite-normal criterion}
\label{subsec:boundary-exposure-test}

\begin{theorem}[Exposure for an exhausted family of balance folds]
\label{thm:boundary-normal-test}\label{thm:p4-exposure-summary}\label{bd:normal-certificates}
Let $b\in\Sh_P\setminus\mathscr D_P$. Suppose its complete support
fiber is $\Fib_P(b)=\{\alpha_1,\ldots,\alpha_k\}$, and
about every $(b,\alpha_j)$ the entire selected support is a regular
switching chart with a nondegenerate balance fold. Orient each chart
as above, with $(g_j)_{\alpha\alpha}>0$, and let $\mathbf n_j$ be its vacant unit normal.
Then
\begin{equation}\label{eq:boundary-normal-test}
 b\in\partial\Sh_P
 \quad\Longleftrightarrow\quad
 \text{there is }v\in\C\text{ such that }
       \Ree(\overline{\mathbf n_j}v)>0\text{ for every }j.
\end{equation}
Equivalently, the normals lie in a common open semicircle, or
$0\notin\conv\{\mathbf n_1,\ldots,\mathbf n_k\}$. If this fails, $b$ is an
interior point of the core. In particular two exactly opposite
vacant normals cannot leave even a thin local gap in this class.
When exposure holds, the local complementary region is convex.
\end{theorem}
\begin{proof}
Theorem~\ref{bd:finite-folds} excludes all other
ratios. Theorem~\ref{thm:boundary-fold-curvature} gives a disk $U$
and analytic functions $H_j$ for which
\begin{equation}\label{eq:boundary-exposure-intersection}
 \Sh_P\cap U=U\cap\bigcup_{j=1}^k\{H_j\le0\},\qquad
 U\setminus\Sh_P=U\cap\bigcap_{j=1}^k\{H_j>0\}.
\end{equation}
Each set $\{H_j>0\}$ is locally strictly convex. In its tangent--normal
coordinates, its graph has $\mathfrak b_j(0)=\mathfrak b_j'(0)=0$ and $\mathfrak b_j''>0$.
After shrinking $U$ this implies
\begin{equation}\label{eq:boundary-supporting-halfplanes}
 z\in U,\ H_j(z)>0
 \quad\Longrightarrow\quad
 \Ree(\overline{\mathbf n_j}(z-b))>0.
\end{equation}
If a vector $v$ has all the stated strict inequalities, the first
order Taylor expansions show that $b+tv$ belongs to every vacant
side for sufficiently small $t>0$. Thus complementary points
approach $b$, which lies in the core, proving exposure.
Conversely any complementary point in $U$ would, by
\eqref{eq:boundary-supporting-halfplanes}, provide such a vector
$v=z-b$. In its absence $U\subset\Sh_P$. The equivalence with the
convex-hull criterion is elementary strict separation of a point
from a compact convex set. Finally the last set in
\eqref{eq:boundary-exposure-intersection} is an intersection of
convex sets, and hence is convex.
\end{proof}

Strict curvature is needed for the converse. For arbitrary tangent
folds, a quadratic gap can remain even when the linearized vacant
half-planes have empty intersection. The identity
\eqref{eq:boundary-fold-curvature} excludes that possibility here.

\begin{corollary}[Holes bounded entirely by regular balance folds]
\label{cor:boundary-convex-hole}
Let $\Omega$ be a bounded complementary component of $\Sh_P$.
Suppose every point of $\partial\Omega$ lies outside
$\mathscr D_P$ and satisfies all hypotheses of
Theorem~\ref{thm:boundary-normal-test}. Then $\Omega$ is a strictly
convex domain. Corners arising from several support ratios are
allowed. In particular a nonconvex hole must have some boundary
incidence outside this exhausted nondegenerate-fold class.
\end{corollary}
\begin{proof}
Near every boundary point, the complement described by
\eqref{eq:boundary-exposure-intersection} is nonempty and convex,
and belongs to $\Omega$. Its closure is locally convex and has no
straight boundary interval, because it is an intersection of finitely
many strictly convex local vacant sides. Thus $\overline\Omega$ is
compact, connected, and locally convex; at its interior points the
last property is automatic.

A compact connected locally convex subset of a
Euclidean space is convex. Local convexity makes it locally path
connected and therefore path connected. A path can be replaced,
using finitely many convex neighborhoods, by a rectifiable polygonal
path in the set. Among paths between fixed endpoints a shortest one
exists by constant-speed parametrization and compactness. In a convex
neighborhood every short part of a shortest path must be a straight
segment. The shortest path is therefore locally, and hence globally,
straight. This proves convexity. Applied here, it gives convexity of
$\overline\Omega$. Its interior is $\Omega$, by the same local
complementary description at each boundary point. The absence of
any local straight boundary interval makes this convex domain
strictly convex.
\end{proof}

\subsection{Higher-order simple degeneracies are isolated on the planar boundary}
\label{subsec:automatic-nondegenerate-folds}

The nondegeneracy assumption in the preceding local theorems can fail
at special points. It cannot, however, fail along a regular planar
boundary arc. The following argument uses the algebraicity established
in \cite{HS3}, but does not assume generic coefficients or the absence
of root symmetries.

\begin{theorem}[Automatic nondegeneracy away from finitely many points]
\label{thm:automatic-nondegenerate-folds}
There is a finite set $V_P^{\mathrm{deg}}$ of regular planar boundary
points outside $\mathscr D_P$ with the following property. If
$b\notin V_P^{\mathrm{deg}}\cup\mathscr D_P$ is a regular planar
boundary point and all connecting saddles at a supporting ratio
$\alpha_*$ are simple, then their two-saddle chart, labeled by
Lemma~\ref{lem:automatic-two-saddles}, satisfies
\begin{equation}\label{eq:automatic-fold-positivity}
 g(b,\alpha_*)=g_\alpha(b,\alpha_*)=0,\qquad
 \nabla_zg(b,\alpha_*)=G\mathbf n_b,\qquad
 g_{\alpha\alpha}(b,\alpha_*)>0.
\end{equation}
Thus it is a nondegenerate balance fold with its vacant side facing
out of the core.
\end{theorem}
\begin{proof}
Decompose the set of regular planar boundary points outside
$\mathscr D_P$ into finitely many embedded real-analytic semialgebraic
arcs and finitely many additional points,
as in Corollary~\ref{cor:automatic-boundary-arcs}. Fix one such arc
$\Gamma$, with real-analytic outward normal $\mathbf n_b$.

Consider an enlarged incidence over $\Gamma$: impose the ordinary
common-image and balance equations on two distinct simple saddles,
and also impose
\begin{equation}\label{eq:aligned-degenerate-incidence}
 \overline{h(w_1)^{-1}-h(w_2)^{-1}}=G\mathbf n_b,\quad G>0,
 \qquad \sigma:=\Ree(\mathfrak q_2-\mathfrak q_1)=0,
 \qquad
 \mathfrak q_j=\frac{h'(w_j)}{1-\alpha h'(w_j)}.
\end{equation}
No contour selection is required for this enlarged incidence.
It is real semialgebraic: all its equations are rational real
identities with nonzero denominators, and the normal along $\Gamma$
is semialgebraic. Every actual degenerate simple supporting incidence
over $\Gamma$ belongs to it, by
Lemma~\ref{lem:automatic-two-saddles}.

Suppose its spatial projection is infinite. A semialgebraic subset
of an arc is a finite union of points and intervals. After restriction
to an open subarc, semialgebraic selection and stratification therefore
give a $C^1$ lift
\[
 b=b(\ell),\qquad \alpha=\alpha(\ell),\qquad
 w_1=w_1(\ell),\quad w_2=w_2(\ell),
\]
where $\ell$ is arclength. Use the corresponding simple inverse
branches locally, and set $g=\psi_1-\psi_2$. The balance conditions
give $g=g_\alpha=0$ along the lift, independently of whether the
branches are selected. Write $\tau=b'(\ell)$ and orient arclength
so that $\mathbf n_b=i\tau$. The alignment in
\eqref{eq:aligned-degenerate-incidence} and the equality
$|h(w_1)|=|h(w_2)|$ give
\[
 \frac{\tau}{h(w_1)}=a-i\gamma,\qquad
 \frac{\tau}{h(w_2)}=a+i\gamma,\qquad
 a\in\R,\quad \gamma=G/2>0.
\]
The phase Hessian identities
\eqref{eq:boundary-hessian-tangent}--\eqref{eq:boundary-hessian-mixed}
were obtained before dividing by $\sigma$, and remain valid when
$\sigma=0$. With $c=\Imm(\mathfrak q_1+\mathfrak q_2)$ they read
\[
 g_{\tau\alpha}=a\sigma-\gamma c,\qquad
 g_{\tau\tau}=(a^2-\gamma^2)\sigma-2a\gamma c.
\]
Differentiating $g_\alpha(b(\ell),\alpha(\ell))=0$ gives
$g_{\tau\alpha}+\sigma\alpha'=0$. Since $\sigma=0$, it follows
that $c=0$ and hence $g_{\tau\tau}=g_{\tau\alpha}=0$.
Tangency gives $\nabla_zg\cdot b'=0$. Differentiating this identity
along the lifted arc yields
\[
 0=g_{\tau\tau}+g_{\tau\alpha}\alpha'
                     +\nabla_zg\cdot b''
   =G\mathbf n_b\cdot b''.
\]
Thus $\Gamma$ has zero curvature on this subarc and lies on a fixed
straight line $L$.

Let $\mathfrak r$ be reflection in $L$. The displayed conjugacy of
$\tau/h(w_j)$ shows that $w_2=\mathfrak r(w_1)$; the common-image
saddle equations then imply that both saddle locations are zeros of
\[
 h-h^{\mathfrak r},\qquad
 h^{\mathfrak r}(w)=\tau^2\overline{h(\mathfrak r(w))}.
\]
If this rational difference is not identically zero, its zero set
is finite. Continuity of the lifted saddles forces both locations
to be constant on a smaller connected subarc. Their distinctness
and the common-image equations determine $\alpha$ and $b$ uniquely
by \eqref{eq:explicit-secant-ratio}--\eqref{eq:explicit-secant-image},
contradicting the nonconstant spatial arc.

If $h=h^{\mathfrak r}$ identically, reflection preserves the root
multiset, including its multiplicities, as in the proof of
Theorem~\ref{thm:bounded-support-ratios}. The core is then invariant
under reflection in $L$. This is impossible along a regular planar
boundary segment on $L$, because reflection interchanges its locally
occupied and unoccupied sides. Both alternatives give contradictions.
The enlarged incidence consequently projects to a finite set on
$\Gamma$. Taking the finite union over all arcs, and adding the
finitely many subdivision points, proves finiteness of the actual
degenerate locus.

Finally, for the exterior labeling of
Lemma~\ref{lem:automatic-two-saddles}, $g(z,\alpha)>0$ at exterior
points for every nearby ratio. Letting $z$ approach $b$ gives
$g(b,\alpha)\ge0$ near $\alpha_*$. Thus
$g_{\alpha\alpha}(b,\alpha_*)\ge0$. Away from the finite degenerate
set it is nonzero, and therefore positive.
\end{proof}

\subsection{Completeness of the boundary-arc mechanisms}
\label{subsec:complete-boundary-arcs}

\begin{theorem}[All boundary arcs, with a finite exceptional set]
\label{thm:complete-boundary-arcs}
For $s\ge2$ there is a finite set $V_P\subset\partial\Sh_P$ such
that the remaining boundary is a finite union of real-analytic arcs
of the following kinds.
\begin{enumerate}[label=\textup{(\roman*)},leftmargin=2.2em]
\item \emph{Filaments.} These are straight segments on reflection
axes of the root multiset, with no planar core on either local side.
\item \emph{Selected collision arcs.} These are regular planar
boundary arcs with a supporting ordinary simple collision
$h'(w)=1/\alpha$, $h''(w)\ne0$. They lie on $\mathcal E_P$.
They may also have supporting balance folds at other ratios.
\item \emph{Exposed balance-fold arcs.} At every supporting ratio
all connecting saddles are simple. There are at most $s-1$ supporting
ratios; each has exactly two connecting saddles and is a nondegenerate
balance fold. The whole local core is the union in
\eqref{eq:boundary-exposure-intersection}. The boundary is locally
assembled from the corresponding fold images and has strictly
positive curvature toward its complementary side.
\end{enumerate}
Every point removed in this subdivision, including a higher
degeneracy or a mixed junction, belongs to the closure of a selected
boundary edge by \eqref{eq:exact-boundary-edges}. In particular, every noncaustic
regular planar boundary arc is a balance-fold arc after deletion
of finitely many points. There is no further one-dimensional
boundary mechanism.
\end{theorem}
\begin{proof}
The finite graph and the body--filament decomposition give finitely
many straight filament pieces and regular real-analytic planar
boundary arcs after finitely many vertices are removed. Include
$\mathscr D_P\cap\partial\Sh_P$ and the exceptional set of
Theorem~\ref{thm:automatic-nondegenerate-folds} among those vertices.

The connecting-saddle relation is definable in the real exponential
field: it is the barrier-level connectivity relation for the
logarithmic landscape, as in the selection construction of
\cite{HS2,HS3}. Consequently the set of boundary points having a
selected multiple saddle is definable. Its restriction to each
real-analytic semialgebraic boundary arc is a finite union of
intervals and points. Refine the arc decomposition accordingly.
The rational function $h''$ is not identically zero for $s\ge2$;
otherwise $h$ would be affine, with at most one zero. Its finitely
many ordinary zeros determine finitely many possible higher-collision
images, since $\alpha=1/h'(w)$ is fixed by $w$. Remove these images.
Along a remaining selected-collision arc the collision is simple.
Local analytic continuation gives its ratio parametrization, and
$z_c'(\alpha)=-h(w_c)\ne0$ makes it an immersed caustic arc.
Definable selection permits a finite subdivision when several
collision branches are available. This gives (ii).

On every other regular planar arc all supporting connecting saddles
are simple. Theorem~\ref{thm:bounded-support-ratios} and
Lemma~\ref{lem:automatic-two-saddles} give at most $s-1$ ratios,
with exactly two saddles at each. Theorem~\ref{thm:automatic-nondegenerate-folds}
gives nondegenerate folds at all of them. Theorem~\ref{bd:finite-folds}
exhausts the whole local core by these finitely many sheets, not just
by a chosen contribution. Their vacant normals all agree with the
actual outward boundary normal. In tangent--normal coordinates the
boundary is the maximum of their finitely many analytic fold graphs.
On a real-analytic boundary subarc it agrees with one of these graphs
on a subinterval, and hence, by analyticity, throughout a smaller
subarc. At switching endpoints use a finite definable subdivision.
The curvature formula \eqref{eq:boundary-fold-curvature} is strictly
positive on every retained subarc. This proves (iii). The exact
edge theorem retains all removed vertices and completes the proof.
\end{proof}

The classification concerns \emph{selected} collisions. A point can
lie on the algebraic caustic because of an unselected collision and
still have only balance folds in its supporting fiber. Conversely,
a selected fold may be covered by another ratio and lie in the
interior of the core. The graph labels, or the exhausted local
selection tests, are indispensable in both cases.

\section{Geometry and reconstruction of caustic arcs}\label{sec:caustic-geometry}
We now study the ordinary caustic independently of whether it is
selected. Its ratio derivative determines the saddle position and the
polynomial; its behavior at the centroid is governed by root moments.

\subsection{Reconstruction from a ratio-parametrized arc}
\label{bd:caustic-reconstruction}

An ordinary collision is called \emph{simple} when $h''(w_c)\ne0$,
equivalently $F_\alpha''(w_c)\ne0$. Its phase order is three.
The ratio parameter gives a caustic arc more information than its
spatial image alone. Differentiating the collision equations recovers
both the saddle and the rational function $h=P/P'$ along the arc.

\begin{theorem}[Caustic reconstruction and tangent geometry]
\label{bd:reconstruction}
Let $w_c(\alpha)$ be an ordinary collision branch on an open real
interval $I\subset(0,d)$, with
\[
 h'(w_c)=1/\alpha,\qquad h''(w_c)\ne0,
 \qquad z_c(\alpha)=w_c(\alpha)-\alpha h(w_c(\alpha)).
\]
Then
\begin{align}
 w_c'&=-\frac1{\alpha^2h''(w_c)},&
 z_c'&=-h(w_c)\ne0,&
 z_c''&=\frac1{\alpha^3h''(w_c)},\label{bd:caustic-derivatives}\\
 w_c&=z_c-\alpha z_c',& h(w_c)&=-z_c'.
 \label{bd:recovery}
\end{align}
In particular the tangent line to the caustic at $z_c$ contains the
colliding saddle $w_c$. The ratio-parametrized arc $\alpha\mapsto
z_c(\alpha)$ determines $P$ up to multiplication by a nonzero
constant. Its signed curvature in the orientation of increasing
$\alpha$ is
\begin{equation}\label{bd:caustic-curvature}
 \kappa_c
  =-\frac{\Imm\bigl(\overline{h(w_c)}/h''(w_c)\bigr)}
          {\alpha^3|h(w_c)|^3}.
\end{equation}
These are identities for ordinary caustic branches, without a
selection hypothesis.
\end{theorem}
\begin{proof}
Differentiate $h'(w_c)=1/\alpha$ and then
$z_c=w_c-\alpha h(w_c)$. The terms containing $w_c'$ cancel in
$z_c'$, giving \eqref{bd:caustic-derivatives} and
\eqref{bd:recovery}. An ordinary saddle has $h(w_c)\ne0$.
Also $w_c'\ne0$, so a subarc supplies infinitely many distinct
values of $w_c$ with a finite accumulation point avoiding the poles
of $h$. Formula~\eqref{bd:recovery} specifies $h$ on those values.
Two rational functions agreeing there agree identically. Thus
$P'/P=1/h$ is determined; two polynomials with this logarithmic
derivative have constant quotient. Finally use
$\kappa_c=\Imm(\overline{z_c'}z_c'')/|z_c'|^3$.
\end{proof}

\begin{remark}[Why the ratio marking matters]\label{bd:ratio-marking}
For an integer $k\ge1$, replacing $P$ by $P^k$ changes $h$ to $h/k$ and replaces the ratio
$\alpha$ by $k\alpha$, without changing the corresponding spatial
caustic. In particular an unmarked arc does not determine all root
multiplicities. Even marking only the normalized ratio $\alpha/d$
does not distinguish $P$ from $P^k$. The reconstruction theorem uses
the actual ratio $m/n$, with its scale specified.
\end{remark}

\begin{corollary}[Straight caustic arcs force reflection symmetry]
\label{bd:straight-caustic}
If an arc satisfying Theorem~\ref{bd:reconstruction} lies in a
straight line $L$, then $L$ is a reflection axis of the root multiset
of $P$, including multiplicities. Hence a polynomial with no
reflection axis has no such straight ordinary caustic arc.
\end{corollary}
\begin{proof}
Both $z_c$ and $z_c-\alpha z_c'$ lie on $L$, and $-z_c'=h(w_c)$
is parallel to $L$. Translate and rotate so that $L=\R$. The
transformed rational function $h$ is real on a nonconstant real
interval. The identity theorem gives
$h(\bar w)=\overline{h(w)}$ as a rational identity. The poles of
$1/h=P'/P$ are the distinct roots of $P$, with residues their
multiplicities. Conjugation therefore preserves the root multiset.
Undo the affine change of coordinates.
\end{proof}

\subsection{The centroid germ and root moments}
\label{nb:subsec:moment-germs}

The caustic behavior at the centroid records the first nonvanishing
centered complex moment of the root distribution. Let
\begin{equation}\label{nb:eq:centered-moments}
 M_k=\int(\xi-\centroid_P)^k\dd\rootmu_P(\xi),\qquad
 q=\min\{k\ge2:M_k\ne0\}.
\end{equation}
Here $M_0=1$ and $M_1=0$. These are complex moments, not absolute
moments; cancellation can make $q$ larger than two.

\begin{theorem}[The centroid caustic exponent]
\label{nb:thm:centroid-germ}
The integer $q$ in \eqref{nb:eq:centered-moments} exists and satisfies
$2\le q\le d$. Put $v=w-\centroid_P$. As $w\to\infty$,
\begin{align}
 h(w)&=\frac vd-\frac{M_q}{d}v^{1-q}+O(v^{-q}),\notag\\
 \mathfrak a_P(w)&=d-d(q-1)M_qv^{-q}+O(v^{-q-1}),
                                              \label{nb:eq:moment-caustic}\\
 \mathfrak c_P(w)&=\centroid_P+qM_qv^{1-q}+O(v^{-q}).\notag
\end{align}
For $\eps=d-\alpha\downarrow0$, there are exactly $q$ local inverse
branches issued from $w=\infty$. Each corresponding caustic image $z_c(\alpha)$ satisfies
\begin{equation}\label{nb:eq:centroid-puiseux}
 (z_c-\centroid_P)^q=
 \frac{q^qM_q}{d^{q-1}(q-1)^{q-1}}
 \eps^{q-1}\bigl(1+O(\eps^{1/q})\bigr).
\end{equation}
In particular their approach exponent is $(q-1)/q$ and their limiting
directions are $q$ distinct equally spaced rays. These are the branches issued from infinity; finite-saddle branches
may also pass through the centroid.
\end{theorem}
\begin{proof}
If all centered power sums through order $d$ vanished, Newton's
identities would make the centered monic polynomial equal to $v^d$.
This contradicts the existence of two distinct roots. Thus $q$ exists
and is at most $d$.

Expanding the logarithmic derivative gives
\[
 \frac{P'(w)}{P(w)}
 =\frac d v\left(1+\frac{M_q}{v^q}+O(v^{-q-1})\right).
\]
Inversion, differentiation, and substitution into
\eqref{nb:eq:rational-caustic} prove
\eqref{nb:eq:moment-caustic}. In the local coordinate $\upsilon=1/v$, the
function $d-\mathfrak a_P$ has a zero of exact order $q$, so the real parameter
$\eps>0$ has $q$ small complex inverse branches, with
\[
 v^q=\frac{d(q-1)M_q}{\eps}
                      \bigl(1+O(\eps^{1/q})\bigr).
\]
Substitute this relation into the last line of
\eqref{nb:eq:moment-caustic} to obtain
\eqref{nb:eq:centroid-puiseux}. The distinct $q$th-root phases of
$v$ give distinct image phases because $q$ and $q-1$ are coprime.
\end{proof}

The complex moments satisfy the chord identity \cite{HS3}:
\begin{equation}\label{eq:chord-moments-local}
 \int(z-\centroid_P)^k\dd\rho_P(z)
      =\frac1{k+1}\sum_{j=0}^kM_jM_{k-j},\qquad k\ge0.
\end{equation}
Equivalently, these are the moments of $(1-U)X+UY$, where $X,Y$
are independent with law $\rootmu_P$ and $U$ is independent and
uniform on $[0,1]$. The next consequence connects the pooled measure
to the caustic germ.

\begin{corollary}[The pooled measure detects the caustic exponent]
\label{nb:cor:shadow-moment-germ}
The first nonzero centered complex moment of the averaged shadow
measure $\rho_P$ has the same order $q$ as that of $\rootmu_P$, and
\begin{equation}\label{nb:eq:pooled-centroid-moment}
 \int(z-\centroid_P)^k\dd\rho_P(z)=0\quad(1\le k<q),\qquad
 \int(z-\centroid_P)^q\dd\rho_P(z)=\frac{2M_q}{q+1}.
\end{equation}
Consequently the exponent and the leading complex coefficient in
\eqref{nb:eq:centroid-puiseux} can be recovered from the degree and
these moments of $\rho_P$.
\end{corollary}
\begin{proof}
In \eqref{eq:chord-moments-local}, for $k<q$ every term vanishes, while for $k=q$ only the two endpoint
terms survive.
\end{proof}

Thus the familiar square-root approach is only the case $q=2$.
When $M_2=0$ but $M_3\ne0$, three caustic branches approach at rate
$(d-\alpha)^{2/3}$. For $P(w)=w^d-1$, the first nonzero moment is
$M_d=1$, and \eqref{nb:eq:centroid-puiseux} gives $d$ directions with
exponent $(d-1)/d$, in agreement with the spoke geometry. 

\subsection{Confluence of balanced pairs}
The unconstrained secant formulas approach a tangent formula on the
diagonal. The equal-modulus constraints impose an additional necessary
condition; not every caustic is a limit of balanced secants.

\begin{theorem}[Balanced confluence requires zero caustic curvature]
\label{nb:thm:confluence}
Let $(w_{1,n},w_{2,n})$ be ordinary balanced pairs at real ratios
$\alpha_n\to\alpha_0\in(0,d)$, each pair having a common image
under $F_{P,\alpha_n}$, with
$w_{1,n}\ne w_{2,n}$ and $w_{1,n},w_{2,n}\to w_0$.
Assume $P(w_0)P'(w_0)\ne0$. Then
\begin{equation}\label{nb:eq:confluence-condition}
 h'(w_0)=1/\alpha_0,
 \qquad \Imm\bigl(h(w_0)h''(w_0)\bigr)=0.
\end{equation}
If $h''(w_0)\ne0$, the associated regular caustic branch has zero
signed curvature at its image. In particular, a nonzero-curvature
ordinary caustic incidence cannot be approached by balanced pairs
whose two saddles coalesce there.
\end{theorem}
\begin{proof}
Work in a fixed small disk about $w_0$ on which $P$ and $P'$ are
nonzero, and choose holomorphic logarithms $\varphi=\log P$ and
$\varphi_1=\log P'$. Write, for one of the pairs,
\[
 u=\tfrac12(w_1+w_2),\qquad \delta=\tfrac12(w_1-w_2),
 \qquad \Delta \varphi=\varphi(u+\delta)-\varphi(u-\delta),
\]
and similarly define $\Delta\varphi_1$. Both differences are purely
imaginary, because the pair is balanced. Also $\Delta \varphi\ne0$ for
small $\delta\ne0$, since $\varphi'=1/h$ is nonzero near $w_0$. Thus
\[
 S_{\log}:=\frac{\Delta\varphi_1}{\Delta \varphi}\in\R,
 \qquad
 S_h:=\frac{h(u+\delta)-h(u-\delta)}{2\delta}
          =\frac1\alpha\in\R.
\]
Taylor expansion at the moving midpoint, uniform in a smaller disk,
gives
\begin{align}
 S_{\log}&=1-h'(u)
   +\frac{\delta^2}{6}
      \left(\frac{2h'(u)h''(u)}{h(u)}-h'''(u)\right)
   +O(|\delta|^4),\label{nb:eq:confluence-R}\\
 S_h&=h'(u)+\frac{\delta^2}{6}h'''(u)+O(|\delta|^4).
                                                        \notag
\end{align}
Indeed $\varphi_1'=(1-h')\varphi'$. In the quotient of the central
differences the second-order correction is
\[
 \frac16\left(\frac{\varphi_1'''}{\varphi'}
       -\frac{\varphi_1'\varphi'''}{(\varphi')^2}\right)
 =\frac16\left(\frac{2h'h''}{h}-h'''\right),
\]
which proves the first expansion. Adding the two real quantities
cancels $h'''$ and yields
\begin{equation}\label{nb:eq:confluence-real}
 \Imm\left(\delta^2\frac{h'(u)h''(u)}{h(u)}\right)
                    =O(|\delta|^4).
\end{equation}
The other real equation, $\Ree\Delta \varphi=0$, gives
\[
 \Ree\frac{\delta}{h(u)}=O(|\delta|^3).
\]
Along any subsequence on which $\delta/|\delta|$ converges, its limit
is therefore one of $\pm i h(w_0)/|h(w_0)|$. The secant equation
already gives $h'(w_0)=1/\alpha_0>0$. Divide
\eqref{nb:eq:confluence-real} by $|\delta|^2$ and pass to the limit.
Its limiting imaginary part is a nonzero real multiple of
$\Imm(h(w_0)h''(w_0))$, proving
\eqref{nb:eq:confluence-condition}. The curvature assertion follows
from Theorem~\ref{bd:reconstruction}.
\end{proof}

The condition concerns coalescence of the two saddles in the pair.
It does not restrict an intersection with a caustic generated by
other saddles, and is a necessary rather than a sufficient condition
for balanced confluence.

\begin{example}[A formal diagonal point inaccessible to balanced pairs]
\label{nb:ex:confluence-obstruction}
For
\[
 P(w)=1+w+\tfrac14w^2+\tfrac i6w^3
\]
(scalar normalization to monic form is immaterial), one has at zero
\[
 h=1,\qquad h'=\tfrac12,\qquad h''=-i.
\]
Thus $\alpha_0=2$, $\mathfrak c_P(0)=-2$, and
$\kappa_c=-1/8$. This is an ordinary simple collision
and a formal diagonal secant limit, but not a limit of actual
balanced pairs coalescing at zero. 
\end{example}

\section{Density near selected caustic endpoints}
\label{bd:soft-edge}

How much zero mass reaches a moving support endpoint? At an ordinary
selected endpoint the fixed-ratio density vanishes as a square root.
When the endpoint motion is transverse to the support arc, its local
contribution to the pooled density has the same exponent. The
corresponding exponent at a projected balance fold is $-1/2$.

\begin{definition}[Selected endpoint family]
\label{bd:endpoint-family}
On a ratio interval $I\Subset(0,d)$, choose a root-free spatial
neighborhood and let $w_c(\alpha),z_c(\alpha)$
satisfy Theorem~\ref{bd:reconstruction}. Assume that, in a joint
neighborhood of these endpoints, the fixed-ratio support
is exactly one selected arc issuing from $z_c(\alpha)$, formed by the
two inverse branches that coalesce at $w_c(\alpha)$. Its parametrization
by spatial arclength has, for small $r\ge0$, the form
\begin{equation}\label{bd:endpoint-param}
 z(\alpha,r)=z_c(\alpha)+r v(\alpha)+O(r^2),\qquad |v(\alpha)|=1,
\end{equation}
with the remainder differentiable uniformly in $\alpha$ and $r$.
The family is transverse if
\begin{equation}\label{bd:endpoint-J}
 J_0(\alpha)=\left|\Imm\bigl(\overline{z_c'(\alpha)}v(\alpha)\bigr)\right|>0.
\end{equation}
The local contribution means the part of the pooled measure obtained
by integrating these selected arcs over $I$.
\end{definition}

An endpoint family with the same selection properties is called
\emph{glancing} at a parameter where $J_0=0$.
At a transverse parameter, $r=0$ parametrizes the boundary of the
local sweep. The Puiseux calculation below determines its density.

\begin{theorem}[Soft-edge law for a selected caustic sweep]
\label{bd:soft-edge-theorem}
Suppose the family in Definition~\ref{bd:endpoint-family} is transverse.
Put
\begin{align}
 D_c(\alpha)&=F_\alpha''(w_c)=-\alpha h''(w_c),\notag\\
 \mathcal M_{\mathrm e}(\alpha)&=\frac{2}{\alpha|h(w_c)|^2}
                              \sqrt{\frac{2}{|D_c(\alpha)|}}.
 \label{bd:soft-M}
\end{align}
The fixed-ratio arclength density near the endpoint is
\begin{equation}\label{bd:fixed-soft-density}
 \frac{\dd\mu_{\alpha,P}}{\dd r}
    =\frac{\mathcal M_{\mathrm e}(\alpha)}{2\pi(d-\alpha)}\sqrt r\,(1+O(r)).
\end{equation}
For every $\alpha_0\in\operatorname{int}I$, after restricting $I$
about $\alpha_0$, the swept family occupies one closed side of the
caustic arc near $z_c(\alpha_0)$. Let $\mathbf n_{\mathrm{in}}$ be the
unit normal into that side. At inward normal distance $t>0$, the
family's contribution to the pooled planar density is
\begin{equation}\label{bd:soft-density}
 f^{\mathrm{edge}}_P(z_c(\alpha_0)+t\mathbf n_{\mathrm{in}})
  =\frac{\mathcal M_{\mathrm e}(\alpha_0)\sqrt{|h(w_c(\alpha_0))|}}
         {\pi d^2J_0(\alpha_0)^{3/2}}
       \sqrt t\,(1+o(1)).
\end{equation}
It is zero on the other side. If, on a spatial neighborhood, no
support ratios outside this endpoint family contribute, then the
caustic arc is exposed in $\partial\Sh_P$ and
\eqref{bd:soft-density} is the density of the whole planar measure
there. 
\end{theorem}

\begin{proof}
Fix the ratio temporarily and set $\delta=z-z_c$. Since
$F_\alpha'(w_c)=0$ and $D_c\ne0$, its inverse branches have convergent
Puiseux expansions
\[
 w_\pm=w_c\pm\sqrt{2\delta/D_c}+O(\delta).
\]
The branches are interchanged by $\sqrt\delta\mapsto-\sqrt\delta$.
Write $\phi=\Psi_+-\Psi_-$. The saddle derivative identity gives
\begin{equation}\label{bd:puiseux-phase}
 \phi_z=b_{\mathrm e}\delta^{1/2}(1+O(\delta)),\qquad
 b_{\mathrm e}=-\frac{2}{\alpha h(w_c)^2}\sqrt{\frac2{D_c}},
 \qquad |b_{\mathrm e}|=\mathcal M_{\mathrm e}.
\end{equation}
Indeed $w_c-z_c=\alpha h(w_c)$, and subtracting
$\alpha/(w_\pm-z)$ gives the displayed leading coefficient. Terms
of integral order cancel between the two branches. Their critical
phases agree at the collision, so
\[
 \phi=\frac23b_{\mathrm e}\delta^{3/2}(1+O(\delta)).
\]
A selected tie direction $v$ therefore satisfies
$\Ree(b_{\mathrm e}v^{3/2})=0$. Changing the square-root branch changes only the
sign. Solving the tie in the local square-root coordinate also gives
the analytic arc expansion \eqref{bd:endpoint-param}.

For $r>0$ the two saddles are distinct and simple, so the fixed-ratio
jump formula of Proposition~\ref{prop:switching-density} applies. Since
$|\nabla\Ree\phi|=|\phi_z|=\mathcal M_{\mathrm e}\sqrt r(1+O(r))$, it proves
\eqref{bd:fixed-soft-density}.

The real Jacobian of $(\alpha,r)\mapsto z(\alpha,r)$ is
$J_0(\alpha)+O(r)$ in absolute value. Transversality and the inverse-
function theorem make it a local parametrization of a half-neighborhood,
with boundary $r=0$. The weight of $\mu_{\alpha,P}$ in $\rho_P$ is
$2(d-\alpha)/d^2$. Dividing the resulting density
$\mathcal M_{\mathrm e}\sqrt r/(\pi d^2)$ in $(\alpha,r)$ by the Jacobian gives
\[
 f_P^{\mathrm{edge}}(z(\alpha,r))
    =\frac{\mathcal M_{\mathrm e}(\alpha)}{\pi d^2J_0(\alpha)}\sqrt r\,(1+O(r)).
\]
Along the inward normal at $z_c(\alpha_0)$, inversion of the linear
part of \eqref{bd:endpoint-param} yields
\[
 r=\frac{|z_c'(\alpha_0)|}{J_0(\alpha_0)}t+O(t^2),
 \qquad \alpha=\alpha_0+O(t).
\]
Use $|z_c'|=|h(w_c)|$. When the stated exclusion holds, this contribution is the entire
local measure and its boundary is exposed.
\end{proof}

\begin{corollary}[Fold and endpoint exponents]\label{bd:edge-exponents}
The local contribution of a nondegenerate balance fold has density
$c_{\mathrm{fold}}t^{-1/2}(1+o(1))$ in inward normal distance,
whereas that of a selected transverse endpoint family has density
$c_{\mathrm{edge}}t^{1/2}(1+o(1))$, with the positive coefficients
in \eqref{eq:fold-density-local} and \eqref{bd:soft-density}.
Over a compact regular subarc, the masses assigned by these respective
local contributions to an interior collar of width $\varepsilon$
are therefore asymptotic to
\[
 2\varepsilon^{1/2}\int c_{\mathrm{fold}}\dd\ell_{\mathrm{arc}}
 \quad\hbox{and}\quad
 \frac23\varepsilon^{3/2}\int c_{\mathrm{edge}}\dd\ell_{\mathrm{arc}},
\]
respectively. Neither local contribution places line mass on its
boundary arc. If the stated family exhausts all contributing support
pieces on a spatial neighborhood, the same density and collar laws
hold there for the total measure $\rho_P$.
\end{corollary}
\begin{proof}
Use tubular arclength--distance coordinates, whose Jacobian is
$1+O(t)$, and integrate the uniform local density expansions.
The exponents are greater than $-1$, and the fixed-ratio measures
assign zero mass to the fold or endpoint itself. Hence their local
pooled contributions place no mass on the boundary. Under exhaustion,
these contributions are the whole local measure.
\end{proof}

\section{Airy asymptotics at a cubic saddle}
\label{subsec:boundary-airy}

A single ordinary double solution of the saddle equation has phase
order three. Its spatial scale is $n^{-2/3}$. The barrier contour
fixes the incoming and outgoing decreasing rays and hence the Airy
function appearing in the limit.

We use the normalization
\[
 \Ai(\zeta)=\frac1{2\pi i}\int_{\Gamma_{\mathrm{Ai}}}
                   e^{u^3/3-\zeta u}\dd u,
\]
where $\Gamma_{\mathrm{Ai}}$ enters from infinity with argument $-\pi/3$ and
leaves with argument $\pi/3$. This defines an entire function whose
zeros are negative real and simple \cite[\S\S9.5(ii), 9.9(i)]{DLMF}.

\begin{theorem}[A normalized Airy limit for Rodrigues descendants]
\label{thm:boundary-airy-limit}
Let $b\notin Z(P)$ and $\alpha\in(0,d)$. Suppose the barrier at
$(b,\alpha)$ has exactly one connecting saddle $w_0$, and that
\begin{equation}\label{eq:boundary-airy-hypotheses}
 P(w_0)P'(w_0)\ne0,\qquad
 w_0-b=\alpha h(w_0),\qquad
 \alpha h'(w_0)=1,\qquad h''(w_0)\ne0.
\end{equation}
Put $s_0=w_0-b$, $h_0=h(w_0)$, $h_{0,2}=h''(w_0)$, and
$\lambda_0=1/h_0$. For integers $m=m_n$ with $|m-n\alpha|\le M_{\mathrm{rnd}}$,
define the entire function
\begin{equation}\label{eq:boundary-airy-normalization}
 \mathcal A_n(\xi)
  =n^{1/3}\frac{s_0^{m}}{P(w_0)^n}
       e^{-n^{1/3}\lambda_0\xi}
       \frac{(P^n)^{(m)}(b+n^{-2/3}\xi)}{m!}.
\end{equation}
Then, uniformly on each compact $\xi$-set and uniformly over the
bounded rounding $|m-n\alpha|\le M_{\mathrm{rnd}}$,
\begin{equation}\label{eq:boundary-airy-limit}
 \mathcal A_n(\xi)\longrightarrow
 \mathcal A_{\mathrm{sel}}(\xi)
 =\frac1{2\pi i s_0}
   \int_{\Gamma_{\mathrm{sel}}}
   \exp\!\left(-\frac{h_{0,2}}{6h_0^2}t^3
                -\frac{\xi}{\alpha h_0^2}t\right)\dd t.
\end{equation}
Here $\Gamma_{\mathrm{sel}}$ enters from infinity along the incoming cubic decay
ray and leaves along the outgoing decay ray prescribed by the
selected contour; those rays are distinct. With any choice
\begin{equation}\label{eq:boundary-airy-linearization}
 c_3^3=-\frac{h_{0,2}}{2h_0^2},\qquad
 \lambda_{\mathrm A}=\frac1{\alpha h_0^2c_3},
\end{equation}
there are a cube root of unity $\omega$ and a nonzero constant
$C_{\mathrm A}$ such that
\begin{equation}\label{eq:boundary-rotated-airy}
 \mathcal A_{\mathrm{sel}}(\xi)=C_{\mathrm A}\Ai(\omega\lambda_{\mathrm A}\xi).
\end{equation}
Every zero of this limit is simple and lies on the one ray
\begin{equation}\label{eq:boundary-airy-zero-ray}
 \{\xi:\omega\lambda_{\mathrm A}\xi\in(-\infty,0)\}.
\end{equation}
The normalized convergence has error $O(n^{-1/3})$ on compact sets.
In particular, each fixed zero $\xi_k$ of the limit gives a unique
simple descendant zero
\begin{equation}\label{eq:boundary-airy-zero-location}
 z_{k,n}=b+n^{-2/3}\xi_k+O(n^{-1}),
\end{equation}
and any bounded sequence of scaled descendant zeros has a limit
among the zeros of $\mathcal A_{\mathrm{sel}}$ after passage to a
subsequence.
\end{theorem}
\begin{proof}
Choose local logarithms and write
$\Phi(w,z)=\log P(w)-\alpha\log(w-z)$. At $(w_0,b)$,
\begin{equation}\label{eq:boundary-airy-phase-jets}
 \Phi_w=\Phi_{ww}=0,\quad
 \Phi_{www}=-\frac{h_{0,2}}{h_0^2},\quad
 \Phi_{wz}=-\frac1{\alpha h_0^2},\quad
 \Phi_z=\lambda_0.
\end{equation}
The first two equalities follow from the saddle and collision
conditions. To check the cubic derivative directly, differentiate
$1/h(w)-\alpha/(w-z)$ twice; at the collision the two terms
$2(h')^2/h^3$ and $-2\alpha/(w-z)^3$ cancel.

Cauchy's formula writes the descendant divided by $m!$ as
\[
 \frac1{2\pi i}\int_\gamma
      e^{n\Phi(w,z)}(w-z)^{-1-\delta_n}\dd w,
 \qquad \delta_n=m-n\alpha.
\]
By Proposition~\ref{prop:contour-variation}, $\gamma$ has only the one
connecting saddle, uses two distinct cubic decreasing rays there,
and its compact remainder has a strict height gap. For $z$ in the
shrinking disk of \eqref{eq:boundary-airy-normalization}, the
same contour winds once around $z$. Its remainder remains
exponentially negligible after normalization, uniformly for bounded
$\xi$ and $\delta_n$.

Set $w=w_0+n^{-1/3}t$ and $z=b+n^{-2/3}\xi$. Taylor expansion of
\eqref{eq:boundary-airy-phase-jets} gives, on bounded $t$-sets,
\begin{align*}
 n\bigl(\Phi(w,z)-\Phi(w_0,b)\bigr)
 &=n^{1/3}\lambda_0\xi
   -\frac{h_{0,2}}{6h_0^2}t^3-\frac{\xi}{\alpha h_0^2}t
   +O(n^{-1/3}),\\
 (w-z)^{-1-\delta_n}s_0^{\delta_n}&\longrightarrow s_0^{-1}.
\end{align*}
The logarithm-dependent expression
$e^{-n\Phi(w_0,b)}s_0^{\delta_n}$ equals the single-valued
integer-power factor $s_0^m/P(w_0)^n$ in
\eqref{eq:boundary-airy-normalization}.

Here the limiting integration contour consists of the two tangent
decay rays. To justify integration, use the exact local coordinate
$v$ of Proposition~\ref{prop:contour-variation}, in which
$\Phi(w,b)=\Phi(w_0,b)-v^3$ and the two contour pieces are straight
decreasing $v$-rays. After scaling $v$ by $n^{-1/3}$, the normalized
integrand, for $\xi$ in a fixed compact set, is dominated by
\[
 C\exp(-c|t|^3+C_K|t|).
\]
Indeed the parameter perturbation after removal of its constant
linear term is bounded by
$C|z-b||w-w_0|+C|z-b|^2$. This yields the displayed majorant after
multiplication by $n$. The amplitude and the coordinate derivative
are uniformly bounded. Dominated convergence gives
\eqref{eq:boundary-airy-limit}; Taylor expansion under this majorant,
with the exponentially small tails removed, gives the stated
$O(n^{-1/3})$ error.

The change of variable $u=c_3t$ transforms the cubic exponent to
$u^3/3-\lambda_{\mathrm A}\xi u$. Each oriented pair of distinct decay rays
is a rotated Airy contour. The integral representation of
$\Ai$ therefore gives
\eqref{eq:boundary-rotated-airy}; see \cite[\S9.5(ii)]{DLMF}.
The Airy function has only negative real zeros, all simple
\cite[\S9.9(i)]{DLMF}; simplicity also follows immediately from
its second-order differential equation and uniqueness for its initial
value problem. This proves the zero-ray assertion.
Rouch\'e's theorem around a fixed simple limit zero gives
\eqref{eq:boundary-airy-zero-location} and uniqueness. Uniform
nonvanishing on compact sets avoiding the limit zeros gives the
last assertion.
\end{proof}

\begin{example}[A quadratic collision on two scales]
\label{ex:quadratic-multiple-micro}\label{ex:boundary-quadratic-airy}
Take $P(w)=w^2-1$, $\alpha=1/2$, and $b=\sqrt3/2$. The reduced
saddle polynomial is
\[
 (w-b)P'(w)-\tfrac12P(w)
       =\tfrac32(w-1/\sqrt3)^2.
\]
There is only one ordinary saddle, so the barrier theorem makes it
connecting. At $w_0=1/\sqrt3$ one has
$\Phi'(w_0)=\Phi''(w_0)=0$ and
$\Phi'''(w_0)=9\sqrt3\ne0$. The phase order is $\ell=3$.
With $n$ divisible by four and $m=n/2$, the contour calculation gives
\begin{equation}\label{eq:quadratic-multiple-limit}
 n^{1/3}(27/64)^{n/4}
       \frac{(P^n)^{(n/2)}(b+\xi/n)}{(n/2)!}
 \longrightarrow
 \frac{2^{1/3}\Gamma(1/3)}{\pi\sqrt3}
                 e^{-\sqrt3\xi}.
\end{equation}
Here $e^{4\Blev_P(b,\alpha)}=64/27$ and $\lambda_0=-\sqrt3$. A local coordinate
with $v'(w_0)=-\sqrt3/2^{1/3}$ has incoming and outgoing rays
$e^{4\pi i/3}\R_+$ and $e^{2\pi i/3}\R_+$, respectively,
where $\R_+=[0,\infty)$. The two cubic ray integrals give
\[
 \frac{2^{4/3}}{2\pi i}\frac{\Gamma(1/3)}3
       \bigl(e^{2\pi i/3}-e^{4\pi i/3}\bigr)
   =\frac{2^{1/3}\Gamma(1/3)}{\pi\sqrt3},
\]
which is the positive constant in
\eqref{eq:quadratic-multiple-limit}; the phase factor is one for
these $n$. The nonzero exponential excludes zeros on every fixed $1/n$
observation scale.

At the Airy scale, $h_0=-1/\sqrt3$ and $h_{0,2}=-3\sqrt3$. The selected contour
gives the explicit limit
\[
 \mathcal A_{\mathrm{sel}}(\xi)
   =\frac{2^{4/3}}{3^{1/3}}
       \Ai\bigl(2^{4/3}3^{1/6}\xi\bigr).
\]
For $n$ divisible by four and $m=n/2$, the scalar prefactor in
\eqref{eq:boundary-airy-normalization} is
$n^{1/3}(27/64)^{n/4}$, and its exponential factor is
$e^{\sqrt3 n^{1/3}\xi}$. At zero the limit equals
$2^{1/3}\Gamma(1/3)/(\pi\sqrt3)$, exactly the constant in
\eqref{eq:quadratic-multiple-limit}. Each fixed negative Airy zero $\zeta_k^{\mathrm{Ai}}$ produces a descendant zero at
\[
 b+\frac{\zeta_k^{\mathrm{Ai}}}{2^{4/3}3^{1/6}}n^{-2/3}+O(n^{-1}).
\]
Both the caustic and the support lie on the real line, so $J_0=0$:
this endpoint is glancing.
\end{example}

\begin{lemma}[The contour-selected support direction]
\label{lem:boundary-airy-direction}
For a transverse family in Definition~\ref{bd:endpoint-family},
assume in addition that the
coalesced saddle is the only connecting saddle at the endpoint. Then
the outgoing support tangent is the ray in \eqref{eq:boundary-airy-zero-ray}. The cubic phase relation in \eqref{bd:puiseux-phase} has three
formal switching rays; the choice of this one is fixed by the
separating contour, not by an arbitrary choice of a cube root.
\end{lemma}
\begin{proof}
A holomorphic cubic saddle unfolding, whose linear unfolding
coefficient $\Phi_{wz}$ is nonzero, has local normal form
\[
 \Phi(w,z)=\Theta(z)+\frac{u^3}{3}-\mathfrak l(z)u,
 \qquad \mathfrak l(b)=0,\quad \mathfrak l'(b)=\lambda_{\mathrm A},
\]
after a holomorphic change of saddle coordinate and a compatible
choice of $c_3$. One way to obtain this normal form is to map the
two critical points to $\pm\sqrt{\mathfrak l}$ and match their critical
values; their difference is a nonzero multiple of $(z-b)^{3/2}$,
so its $2/3$ power defines the holomorphic coordinate $\mathfrak l$. Matching
the remaining holomorphic nonvanishing factor gives the saddle
coordinate. This is the usual analytic cubic reduction for two
coalescing saddles; see \cite[\S2.4(v)]{DLMF}.

The selected passage connects two particular decreasing sectors.
For this passage the two critical points both contribute on the
negative-real cut of $\omega\mathfrak l$; on the other two formal equal-height
rays only one of them is selected. This can be read directly from
the Airy contour: its two-saddle oscillatory asymptotic is on the
negative real axis, whereas its continuation off that cut has a
single selected exponential; see \cite[\S9.7(ii)]{DLMF}.
The strict height gap on the rest of the original contour keeps
this local passage responsible for the barrier. Thus the selected
support arc is the pullback of that cut, with outgoing tangent
$\omega\lambda_{\mathrm A}\xi<0$. Changing $c_3$ changes $\omega$ oppositely
and leaves the resulting ray unchanged.
\end{proof}

\begin{corollary}[No transient zeros in a bounded transverse Airy window]
\label{cor:boundary-airy-interior}
Let $b_0=z_c(\alpha_0)$ be an endpoint at an interior parameter of a
transverse family in
Definition~\ref{bd:endpoint-family}, and suppose that its coalesced
saddle is the only connecting saddle at $(b_0,\alpha_0)$.
For every fixed $M_{\mathrm{rnd}},R<\infty$ and all sufficiently large
$n$, every zero of
$(P^n)^{(m)}$ satisfying
\begin{equation}\label{eq:boundary-airy-window}
 |m-n\alpha_0|\le M_{\mathrm{rnd}},\qquad |z-b_0|\le Rn^{-2/3}
\end{equation}
belongs to $\operatorname{int}\Sh_P$. Thus none of these zeros
is transient. At an exposed smooth edge the fixed zeros in
\eqref{eq:boundary-airy-zero-location} have inward signed distance
\begin{equation}\label{eq:boundary-airy-depth}
 n^{-2/3}\Ree(\overline{\mathbf n_{\mathrm{in}}}\xi_k)+O(n^{-1}),
 \qquad \Ree(\overline{\mathbf n_{\mathrm{in}}}\xi_k)>0.
\end{equation}
\end{corollary}
\begin{proof}
The transverse chart contains an open spatial side of the caustic.
Its outgoing support tangent $\xi$ points strictly into that side,
with normal component $\eta>0$. By
Lemma~\ref{lem:boundary-airy-direction} every Airy zero is a
positive multiple of this vector. The Airy function is nonzero at
zero, so the finitely many limit zeros in a fixed bounded window
are a positive distance from both zero and the boundary line of
this open tangent halfplane.

If an exterior zero satisfying \eqref{eq:boundary-airy-window}
existed along a sequence, compactness of its scaled position and
uniformity in bounded rounding would give a limit Airy zero. A
small cone about that limit direction lies in the spatial side
covered by the edge chart. The sequence would therefore be in the
interior of the core, a contradiction. Formula
\eqref{eq:boundary-airy-depth} follows from the $O(n^{-1})$ zero
location and the $C^2$ boundary graph.
\end{proof}

\begin{figure}[!htb]
\centering
\includegraphics[width=444bp]{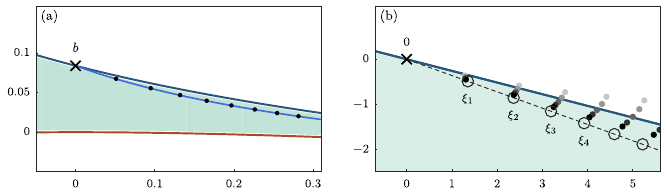}
\caption{Airy asymptotics at the collision point $b=iY$ of
Figure~\ref{fig:saddle-geometry}(a), whose only connecting saddle at
$\alpha_c=0.2812180\ldots$ is the collision $w_c$
(Theorem~\ref{thm:boundary-airy-limit}).
(a)~For $n=128$ and $m=36$ the zeros of $(P^n)^{(m)}$ nearest to $b$ lie close to
the support $\FixSh_{\alpha_c,P}$ (light blue), which issues from $b$ into
the core.
(b)~The scaled zeros $n^{2/3}(z-b)$ for $n=32,64,128,256,512$ (light to
dark), with $m$ the integer nearest to $n\alpha_c$, approach the zeros
$\xi_k$ of $\mathcal A_{\mathrm{sel}}$ (circles) on the ray
\eqref{eq:boundary-airy-zero-ray}, on the core side of the boundary tangent
(shaded). The ray was identified numerically: of the three candidate rays,
only this one attracts the computed zeros. The errors decrease at a rate
consistent with $n^{-1/3}$.}
\label{fig:airy-zeros}
\end{figure}

Figure~\ref{fig:airy-zeros} illustrates these statements at the collision
point $b=iY$ of Figure~\ref{fig:saddle-geometry}.

\section{Further questions}\label{sec:exposure-questions}
\begin{problem}[Complexity and direct selection certificates]
\label{prob:exposure}
Obtain quantitative bounds for the certificate lengths and running
time in Theorem~\ref{thm:effective-boundary}, in terms of the degree
and the algebraic coefficient encoding. Can the searches be replaced
by a practical direct procedure using the reduced collision and
balanced-secant incidences and a controlled number of algebraic
connectivity tests?
\end{problem}

The effective construction in Section~\ref{sec:effective-boundary}
proves termination in every degree. Example~\ref{ex:asymmetric-envelope}
separates two quantities a complexity estimate would have to track.
Its boundary has six maximal portions on the two curves, while the
minimal polynomial of a transverse junction abscissa has degree $1784$.
The example uses a supplied list of face witnesses. A direct bound on
the work needed to find such witnesses from the coefficients would
address the search cost in addition to the size of the exact output.

A second question is to classify the finitely many exceptional planar
boundary germs: higher stationary orders, higher saddle collisions,
and mixed collision--fold junctions. The strict-dominance formula
already decides exposure in terms of selected heights when all
connecting saddles are simple, and the graph rule covers the other
cases. A finite-jet criterion comparable to the open-semicircle test
would give more explicit local geometry at these exceptional points.
Examples with several distinct supporting ratios and exposed
transverse endpoint families would further illustrate the density
and curvature laws.

Finally, the transient set is separate from the boundary mechanisms
of the core. Describe its accumulation when selected saddles coalesce
or leading contributions have equal amplitude. Does the accumulation
set of all transient zeros always admit a finite geometric description?

\appendix
\section{The quartic discriminant certificate}\label{app:quartic-certificate}
The following calculation supplies the uniform collision exclusion
used in Corollary~\ref{cor:collision-free-quartic}.

\begin{lemma}[Uniform quartic discriminant bound]\label{lem:quartic-discriminant}
For $P_*(w)=w^4+w^3/2-15w^2/32+w/2+1$, the degree-four
discriminant polynomial of
$S(w;z,\alpha)=(w-z)P_*'(w)-\alpha P_*(w)$ is nonzero whenever
$|z|\le2^{-14}$ and $0\le\alpha\le4$. At the endpoint ratios the
discriminant polynomial is evaluated by continuity in the coefficients.
\end{lemma}
\begin{proof}
Put
\[
 S(w;z,\alpha)=(w-z)P_*'(w)-\alpha P_*(w).
\]
At $z=0$ it equals
\[
 (4-\alpha)w^4+\frac{3-\alpha}{2}w^3
 -\frac{15(2-\alpha)}{32}w^2
 +\frac{1-\alpha}{2}w-\alpha.
\]
Its degree-four discriminant polynomial, evaluated at the endpoints
by continuity, is
\begin{equation}\label{eq:collision-free-discriminant}
 \operatorname{Disc}_w S(w;0,\alpha)
 =-\frac{729}{65536}
   \bigl(12393v^3+43092v^2-20268v+3376\bigr),
 \qquad v=\alpha(4-\alpha).
\end{equation}
For $0\le\alpha\le4$ one has $v\ge0$, and the bracket has the exact
positive certificate
\[
 12393v^3+
 43092\left(v-\frac{563}{2394}\right)^2+
 \frac{132039}{133}>0.
\]
For an explicit neighborhood, write the degree-four discriminant
polynomial as
\[
 \mathscr D_{\mathrm{disc}}(z,\alpha):=65536\operatorname{Disc}_wS(w;z,\alpha)
       =\sum_{j=0}^6 d_j(\alpha)z^j.
\]
Equation~\eqref{eq:collision-free-discriminant} and the positivity
certificate give
$|d_0(\alpha)|\ge96256431/133$ for $0\le\alpha\le4$.
The following finite coefficient check bounds the other terms.
For a polynomial of degree $r$, the \emph{Bernstein basis} on
$[0,1]$ consists of
$\binom r\ell t^\ell(1-t)^{r-\ell}$, $0\le\ell\le r$.
These functions are nonnegative and sum to one, so the modulus of
the polynomial is bounded by the largest modulus of its coefficients
in that basis. Expanding $d_j(4t)$ gives the exact maxima
\[
\begin{array}{c|r|r}
 j & \deg d_j & \text{largest absolute Bernstein coefficient}\\\hline
 1&4&3772233828\\
 2&4&9022505679/4\\
 3&3&3965847480\\
 4&2&7208981856\\
 5&1&2310031872\\
 6&0&157510656
\end{array}
\]
In particular $|d_j(\alpha)|\le8\cdot10^9$ for every $j\ge1$
and $\alpha\in[0,4]$. For $|z|\le2^{-14}$ it follows that
\begin{equation}\label{eq:explicit-collision-disk}
 |\mathscr D_{\mathrm{disc}}(z,\alpha)-d_0(\alpha)|
 \le\frac{8\cdot10^9}{16383}
 <\frac{96256431}{133}\le|d_0(\alpha)|.
\end{equation}
This proves the asserted nonvanishing on the closed disk.

\end{proof}

\section{Three features of unselected caustics}\label{app:caustic-examples}
The following examples describe location, instability, and branching of
the essential caustic, independently of selection.

\begin{example}[An essential caustic point outside the root disk]
\label{nb:ex:outside-disk}
Let
\[
 P(w)=(w^2-1)(w-4i/7).
\]
Every root lies in the closed unit disk. Nevertheless, at $w=0$,
\[
 h(0)=-4i/7,\qquad h'(0)=17/49,\qquad
 \mathfrak a_P(0)=49/17\in(0,3),\qquad \mathfrak c_P(0)=28i/17.
\]
Thus an ordinary essential caustic point lies outside that disk and
outside $K_P$. Gauss--Lucas excludes it from both shadows, so
$\partial\Sh_P\subsetneq\mathcal E_P$ in this example.
\end{example}

\begin{example}[Instability at a multiple critical point]
\label{nb:ex:unstable-caustic}
Fix $A\in\C\setminus\{0\}$ and, for positive $\eps$, set
\begin{equation}\label{nb:eq:unstable-family}
 P_{\eps,A}(w)=w^3-\frac{A^2\eps}{2}w^2+A\eps w+1.
\end{equation}
At $w=0$ one has
\begin{equation}\label{nb:eq:unstable-image}
 \mathfrak a_{P_{\eps,A}}(0)=\frac{\eps}{1+\eps},\qquad
 \mathfrak c_{P_{\eps,A}}(0)=-\frac1{A(1+\eps)}.
\end{equation}
For small $\eps$, both $P_{\eps,A}$ and its derivative have simple
roots, whereas the limit $w^3+1$ has a double critical point.
Choosing $A=-1/z_0$ produces caustic points tending to any prescribed
$z_0\ne0$. The origin already belongs to the caustic of the limit. Thus the fiber over $w^3+1$ in the closure of the graph
$\{(P,z):z\in\mathcal E_P\}$ contains the entire plane.

There is even escape to infinity: put $A=\eps$ in
\eqref{nb:eq:unstable-family}. The polynomials still converge to
$w^3+1$, whereas the indicated caustic values are
$-1/[\eps(1+\eps)]$. In contrast, the cores converge in Hausdorff
distance by Proposition~\ref{prop:complete-limits} and remain inside their
nearby root hulls. This instability concerns unselected candidates,
not an instability of the limiting shadow.
\end{example}
\begin{proof}
At zero, $P=1$, $P'=A\eps$, and $P''=-A^2\eps$, so
$h'=1-PP''/(P')^2=1+1/\eps$. This proves
\eqref{nb:eq:unstable-image}. Simplicity of $P$ follows from its
square-free limit, and the discriminant of
$P'=3w^2-A^2\eps w+A\eps$ is
$A^4\eps^2-12A\eps$, which is nonzero for small positive $\eps$.
For $A=\eps$ the same conclusions follow directly. The other
assertions now follow from the displayed formulas.
\end{proof}

\begin{example}[Branching with simple roots and critical points]
\label{bd:branched-lift}
Let
\[
 P(w)=w^3-w^2+2w+2.
\]
Its discriminant is $-200$, and that of $P'$ is $-20$, so both are
square-free. At $w=0$,
\[
 h=1,\qquad h'=2,\qquad h''=0,\qquad h'''=-15.
\]
The rational parametrization has the expansions
\begin{align*}
 \alpha(w)=\frac1{h'(w)}
  &=\frac12+\frac{15}{8}w^2+\frac52w^3+O(w^4),\\
 z(w)=w-\frac{h(w)}{h'(w)}
  &=-\frac12-\frac{15}{8}w^2-5w^3+O(w^4).
\end{align*}
Thus the inverse $w(\alpha)$ has square-root branching at
$\alpha=1/2$: for nearby real $\alpha>1/2$ there are two real
branches, and for $\alpha<1/2$ there are two conjugate nonreal
branches. A branch reaching zero has either continuous continuation
across $\alpha=1/2$. Locally $\alpha$ is a holomorphic function of
$w$, but $w$ is not a single-valued function of $\alpha$.

This branching occurs on a branch issued from a root of $P$.
Since $P'>0$ on $\R$, the polynomial has a unique real root
$a\in(-1,0)$, and
\[
 h''(w)=\frac{20w(w^2+6w-6)}{(3w^2-2w+2)^3}>0
          \qquad(a<w<0).
\]
Together with $h'(a)=1$ and $h'(0)=2$, this shows that the negative
real lift runs from $(\alpha,w)=(1,a)$ to $(1/2,0)$ as $\alpha$
decreases. It then admits either conjugate continuation.
Square-freeness of $P$ and $P'$ therefore does not ensure unique
continuation through $h''=0$. The differential identities
\eqref{bd:caustic-derivatives} and their length integrals hold on
regular chosen lifts; at ramification a branch must be specified.
\end{example}


\begin{thebibliography}{99}
\bibitem{BPR}
S.~Basu, R.~Pollack, and M.-F.~Roy,
\emph{Algorithms in Real Algebraic Geometry}, second edition,
Algorithms and Computation in Mathematics, vol.~10,
Springer-Verlag, Berlin, 2006.
\href{https://doi.org/10.1007/3-540-33099-2}{doi:10.1007/3-540-33099-2}.

\bibitem{BHS}
R.~B\o gvad, Ch.~H\"agg, and B.~Shapiro,
\emph{Rodrigues' descendants of a polynomial and Boutroux curves},
Constructive Approximation \textbf{59} (2024), 737--798.
\href{https://doi.org/10.1007/s00365-023-09657-x}{doi:10.1007/s00365-023-09657-x}.

\bibitem{CheungNg}
W.-S.~Cheung and T.-W.~Ng,
\emph{Relationship between the zeros of two polynomials},
Linear Algebra Appl. \textbf{432} (2010), no.~1, 107--115.
\href{https://doi.org/10.1016/j.laa.2009.07.028}{doi:10.1016/j.laa.2009.07.028}.

\bibitem{HS1}
Ch.~H\"agg and B.~Shapiro,
\emph{The full shadow of a polynomial I. The limiting core and the transient set},
\href{https://arxiv.org/abs/2610.09602}{arXiv:2610.09602}, 2026.

\bibitem{HS2}
Ch.~H\"agg and B.~Shapiro,
\emph{The full shadow of a polynomial II. Vanishing root masses and holes},
\href{https://arxiv.org/abs/2610.40842}{arXiv:2610.40842}, 2026.

\bibitem{HS3}
Ch.~H\"agg and B.~Shapiro,
\emph{The full shadow of a polynomial III. Semialgebraicity and reflection rigidity},
\href{https://arxiv.org/abs/2611.36494}{arXiv:2611.36494}, 2026.

\bibitem{HSS}
Ch.~H\"agg, B.~Shapiro, and M.~Shapiro,
\emph{Introducing isodynamic points for binary forms and their ratios},
Complex Analysis and its Synergies \textbf{9} (2023), article~2.
\href{https://doi.org/10.1007/s40627-022-00112-4}{doi:10.1007/s40627-022-00112-4}.

\bibitem{Hardt}
R.~M.~Hardt,
\emph{Semi-algebraic local-triviality in semi-algebraic mappings},
American Journal of Mathematics \textbf{102} (1980), 291--302.
\href{https://doi.org/10.2307/2374240}{doi:10.2307/2374240}.

\bibitem{DLMF}
F.~W.~J.~Olver et al., eds.,
\emph{NIST Digital Library of Mathematical Functions},
\S2.4(v), \S9.5(ii), \S9.7(ii), and \S9.9(i),
accessed September 19, 2026.
\href{https://dlmf.nist.gov/2.4}{dlmf.nist.gov/2.4};
\href{https://dlmf.nist.gov/9}{dlmf.nist.gov/9}.
\end{thebibliography}
\end{document}